\documentclass[12pt,a4paper,fleqn]{article}

\usepackage{lscape,exscale,amsthm}
\usepackage[intlimits]{amsmath}
\usepackage{rawfonts,amssymb}
\usepackage{latexsym}
\usepackage[utf8]{inputenc}
\usepackage{epsfig}
\usepackage{bbm,enumerate}

\RequirePackage[OT1]{fontenc}
\RequirePackage{amsthm,amsmath}
\usepackage{natbib}
\RequirePackage[colorlinks,citecolor=blue,urlcolor=blue]{hyperref}

\usepackage{tikz}
\usetikzlibrary{shapes,arrows,positioning,fit}

\newtheorem{theorem}{Theorem}[section]
\newtheorem{proposition}{Proposition}[section]
\newtheorem{lemma}{Lemma}[section]
\newtheorem{corollary}{Corollary}[section]

\usepackage{float}

\theoremstyle{definition}

\theoremstyle{remark}
\newtheorem{remark}[theorem]{Remark}

\usepackage[dvipsnames]{xcolor}
\usepackage{natbib}
\setcitestyle{square}

\definecolor{green}{rgb}{0.0, 0.5, 0.0}

\usepackage{graphicx}

\newcommand{\ba}{\mathbf{a}}
\newcommand{\bol}[1]{\mbox{\boldmath$#1$}}

\newcommand{\bSigma}{\mathbf{\Sigma}}
\newcommand{\bPi}{\mathbf{\Pi}}
\newcommand{\balpha}{\bol{\alpha}}

\newcommand{\bmu}{\bol{\mu}}
\newcommand{\bm}{\mathbf{m}}

\newcommand{\bx}{\mathbf{x}}

\newcommand{\by}{\mathbf{y}}
\newcommand{\bby}{\bar{\mathbf{y}}}

\newcommand{\bM}{\mathbf{M}}

\newcommand{\bd}{\mathbf{d}}
\newcommand{\bB}{\mathbf{B}}

\newcommand{\bX}{\mathbf{X}}
\newcommand{\bY}{\mathbf{Y}}
\newcommand{\bv}{\mathbf{v}}

\newcommand{\bzero}{\mathbf{0}}
\newcommand{\bI}{\mathbf{I}}

\newcommand{\tr}{\operatorname{tr}}

\newcommand{\bA}{\bol{A}}

\newcommand{\bD}{\mathbf{D}}
\newcommand{\bLambda}{\boldsymbol{\Lambda}}

\newcommand{\bV}{\mathbf{V}}

\newcommand{\bS}{\mathbf{S}}

\newcommand{\bu}{\mathbf{u}}
\newcommand{\bU}{\mathbf{U}}

\newcommand{\bT}{\mathbf{T}}

\newcommand{\bi}{\mathbf{1} }

\usepackage{calrsfs}
\DeclareMathAlphabet{\pazocal}{OMS}{zplm}{m}{n}
\usepackage{dutchcal} 

\begin{document}

\begin{center}
\vspace*{2cm} \noindent {\bf \large Higher-order nonlinear shrinkage estimation of large-dimensional covariance and precision matrices\footnote{Dedicated to the memory of Professor Arjun K. Gupta}}\\
\vspace{1cm} \noindent {\sc  Taras Bodnar$^{a}$, Alexis Derumigny  {$^{b}$ } and Nestor Parolya$^{b,}$\footnote{ Corresponding author. E-mail address: N.Parolya@tudelft.nl}}\\
\vspace{1cm}
{\it \footnotesize  $^a$
Department of Management and Engineering, Link\"{o}ping University, SE-581 83 Link\"{o}ping, Sweden}\\
{\it \footnotesize  $^b$
Delft Institute of Applied Mathematics, Delft University of Technology, 2628CD Delft, The Netherlands} 
\end{center}

\date{\today}

\begin{abstract}
We develop higher-order nonlinear shrinkage estimators of
large-dimensional covariance and precision matrices by optimizing
matrix polynomials under quadratic loss functions tailored to the
respective estimation problems. The proposed framework accommodates
both nonsingular and singular sample covariance matrices. We derive
finite-sample optimal polynomial coefficients and recursive formulae
for their computation, and construct bona fide estimators using
consistent high-dimensional moment estimators expressed through
partial exponential Bell polynomials. Under uniformly bounded
population eigenvalues, bounded away from zero, and a
$4+\varepsilon$ moment condition, we establish asymptotic properties
when the dimension-to-sample size ratio converges to a positive constant, i.e., $p/n\to c\in(0,\infty)$. In particular, we show that suitably
slowly increasing polynomial orders yield convergence to the
corresponding oracle nonlinear shrinkage formulas for covariance
estimation and for several precision-matrix constructions.
Simulations under Gaussian and heavy-tailed distributions indicate
that low polynomial orders capture most of the achievable
finite-sample improvements. For covariance estimation, the proposed
estimators are competitive with established nonlinear shrinkage
methods, including quadratic-inverse shrinkage and analytical
nonlinear shrinkage. For precision estimation, the regularized
higher-order estimators substantially outperform the inverses of
these covariance shrinkage estimators under the precision loss.

  This paper extends the previous results on shrinkage approaches of covariance and precision matrices in \cite{BodnarGuptaParolya2014, BodnarGuptaParolya2016}, and it is dedicated to the memory of Professor Arjun K. Gupta, one of the co-authors of those papers.
\end{abstract}

\vspace{0.7cm}

\vspace{0.7cm}

\section{Introduction}\label{sec:intro}

Let $\by_1,\by_2,...,\by_n$ be an independent and identically distributed random sample from a $p$-dimensional distribution with $\mathbb{E}(\mathbf{y}_i)=\bmu$ and $\mathbb{C}ov(\mathbf{y}_i)=\bSigma$ for $i \in 1,...,n$ and let $\bY_n=(\by_1,\by_2,...,\by_n)$ be the $p \times n$ observation matrix. Using the observation matrix $\bY_n$, the sample estimator of the population covariance matrix $\bSigma$, which is widely used in the literature (see \cite{muirhead1990}), is defined by
\begin{equation}\label{bS}
\bS_n= \frac{1}{n}\bY_n\bY_n^\top -\bby_n\bby_n^\top
\quad \text{with} \quad \bby_n= \frac{1}{n}\bY_n \bi_n.
\end{equation}

The sample estimator $\bS_n$ of the covariance matrix has widely been studied in statistical literature. If a random sample is taken from a multivariate normal distribution, then $\bby_n$ and $\bS_n$ are independent with $\bby_n$ normally distributed and $(n-1)\bS_n$ Wishart distributed (\cite{muirhead1990}). Moreover, the sample mean vector and the sample covariance matrix are asymptotically normally distributed under weak assumptions (see, e.g., \cite{muirhead1990}) when the dimension of the data-generating model is fixed and the sample size tends to infinity, leading to the fact that both the estimators are consistent.  

However, when the dimension of the data-generating model is comparable to the sample size, then the sample covariance matrix is no  longer a consistent estimator of the population covariance matrix. The situation becomes even more challenging when the aim is to estimate the precision matrix, the inverse of the sample covariance matrix, especially when the sample size is smaller than the dimension of the data-generating model. In the latter case, the sample covariance matrix is singular while the population covariance matrix is positive definite. As such, several approaches are used in the literature which are based on the application of pseudo-inverses with the Moore-Penrose inverse (see \cite{ben2003generalized}, \cite{cook2011mean}, \cite{imori2020mean}) and the ridge-type inverse (see \cite{wang2015shrinkage}, \cite{bodnar2024two}) being the   most commonly used procedures. Recently, the Moore-Penrose ridge-type inverse was introduced and studied in \cite{bodnar2025reviving}.

Several improved estimators of both the covariance matrix and the precision matrix are derived in the literature under various distributional assumptions imposed on the data generating model. While the decision-theoretical approach is used in \cite{haff1979}, \cite{haff1979estimation}, \cite{dey1988simultaneous}, \cite{krishnamoorthy1989improved}, \cite{gupta1995improved}, \cite{kubokawa2008estimation}, \cite{sarr2009estimation}, while \cite{haff1980empirical} and \cite{yang1994estimation} opt for the Bayesian methods. 

Shrinkage estimators have gained considerable prominence in the statistical and financial literature, particularly in high-dimensional settings where the dimension of the data is comparable to, or even larger than, the sample size; see, among others, \cite{bodnar2018estimation}, \cite{BodnarDmytriv2019}, \cite{bodnar2021recent}, \cite{bodnar2020tests}, \cite{bodnarokhrinparolya2023}, \cite{bodnar2023dynamic} \cite{bodnar2024two} and the comprehensive review in \cite{bodnar2021recent}. The basic idea behind the shrinkage approach is to improve the stability and accuracy of a conventional sample estimator by shrinking it toward a suitably chosen structured target. Although this procedure generally introduces some bias, it can substantially reduce estimation variance and thereby improve the overall estimation accuracy. This bias-variance trade-off is especially important for the estimation of large-dimensional covariance and precision matrices, for which the traditional sample estimators may be poorly conditioned, unstable, or even singular.

Shrinkage methods can broadly be divided into linear and nonlinear approaches. A linear shrinkage estimator of the covariance (precision) matrix adjusts the eigenvalues of the sample covariance (precision) matrix according to the same linear rule. Seminal contributions to linear shrinkage estimation of large-dimensional covariance matrices include \cite{lw2004}, \cite{BodnarGuptaParolya2014}, among others. Linear shrinkage procedures have also been developed for the direct estimation of the precision matrix. In this context, \cite{BodnarGuptaParolya2016} proposed a direct linear shrinkage estimator, while more recent developments are presented by \cite{bodnar2025reviving}. Despite their computational simplicity and favorable theoretical properties, linear shrinkage estimators may be restrictive because a common shrinkage mechanism is applied across the entire spectrum of the sample covariance matrix.

Nonlinear shrinkage methods address this limitation by allowing different sample eigenvalues to be adjusted by different amounts. This greater flexibility allows the estimator to account for the heterogeneous distortions affecting different parts of the sample spectrum in high-dimensional models. Important contributions to nonlinear shrinkage estimation of covariance matrices are provided by \cite{lw12}, \cite{lw20}, \cite{lwQIS2020}. Nonlinear shrinkage methods for precision matrix estimation have been studied, among others, by \cite{kubokawa2008estimation} and \cite{wang2015shrinkage}. These developments demonstrate that nonlinear spectral regularization can provide a flexible and effective framework for estimating both covariance and precision matrices in large-dimensional settings.

The theoretical findings are obtained by imposing weak assumptions on the data-generating model, which are in line with common conditions considered in random matrix theory (see \cite{bai2010spectral}, \cite{wang2015shrinkage}, \cite{yao_zheng_bai_2015}, \cite{ledoit2021shrinkage}, among others). Namely, it is assumed that there exists a $p\times n$ random matrix $\bX_n=(\bx_1,\bx_2,...,\bx_n)$ consisting of independent and identically distributed random variables with zero mean and unit variance such that
\begin{equation}\label{obs}
\bY_n \stackrel{d}{=} \bmu \bi_n^\top + \bSigma^{{1}/{2}}\bX_n ,
\end{equation}
where $\bi_n$ is the $n$-dimensional vector of ones and the symbol $\stackrel{d}{=}$ denotes the equality in distribution. Furthermore, it is assumed that

\vspace{0.1cm}
\noindent \textbf{(A1)} $\bSigma$ is   nonrandom and there exist constants $0<\tau_-\leq\tau_+<\infty$, independent of $p$ , such that $\tau_-\leq\tau_j\leq\tau_+$ for $j=1,\ldots,p$
, where $\tau_1, \dots, \tau_p$ are the eigenvalues of $\Sigma$.

\noindent \textbf{(A2)} The elements of $\bX_n$ have bounded $4+\varepsilon$ moments for some $\varepsilon>0$.

\vspace{0.1cm}
  Assumption  \textbf{(A1)}   gives uniform upper and lower spectral bounds, while Assumption \textbf{(A2)} requires   a finite $4+\varepsilon$ moment without specifying a parametric distribution. The  partial exponential Bell polynomials are used in the presentation of  the new shrinkage estimators. These polynomials are defined by (see \cite{bell1927partition,bell1934exponential})
\begin{equation}\label{Bell-pol}
    B_{m,k}(v_{1},v_{2}, ... ,v_{m-k+1})=\sum \frac{m!}{j_{1}!j_{2}!... j_{m-k+1}!}     \left(\frac{v_{1}}{1!}\right)^{j_{1}}
\left(\frac{v_{2}}{2!}\right)^{j_{2}}
... \left(\frac{v_{m-k+1}}{(m-k+1)!}\right)^{j_{m-k+1}},
\end{equation} 
where the sum is taken over all sequences $j_1, ... , j_{m-k+1}$ of non-negative integers such that $\sum_{l=1}^{m-k+1}j_l=k$ and $\sum_{l=1}^{m-k+1} l j_l=m$. The practical computation of the Bell polynomials can be performed in the R package \textit{kStatistics}  (\cite{di2008unifying}) and in the R package \textit{UniversalShrink} (\cite{UniversalShrink}), which also implements all shrinkage estimators considered in this paper.

The remainder of the paper is organized as follows. Section \ref{sec:cov} develops the higher-order nonlinear shrinkage estimator of the covariance matrix. It derives the optimal shrinkage intensities under the quadratic loss, establishes recursive formulae for their   computation, and constructs a fully data-driven, bona fide estimator under high-dimensional asymptotics. Section \ref{sec:prec} extends the proposed methodology to precision-matrix estimation. Both regimes, $p<n$ and $n<p$, are considered. In the latter case, the higher-order nonlinear shrinkage estimators are constructed using the Moore-Penrose inverse, the ridge inverse, and the Moore-Penrose-ridge inverse of the sample covariance matrix. Section \ref{sec:sum} summarizes the main findings of the paper and discusses possible directions for future research. Appendix~\ref{sec:sim} reports the finite-sample simulation study and comparisons with established benchmark estimators.

\section{Higher-order nonlinear shrinkage estimation of the covariance matrix}\label{sec:cov}

In this section, we  derive a higher-order shrinkage estimator of the covariance matrix $\bSigma$.   Write $\bSigma=\bV\bT\bV^\top$ and   $\bS_n=\bU\bLambda\bU^\top$, where $\bT=\operatorname{diag}(\tau_1,\ldots,\tau_p)$ contains the population eigenvalues with $\bV=(\bv_1,\ldots,\bv_p)$ the corresponding eigenvectors, whereas $\bLambda=\operatorname{diag}(\lambda_1,\ldots,\lambda_p)$ contains the sample eigenvalues with $\bU=(\bu_1,\ldots,\bu_p)$ the corresponding eigenvectors. Then, for any  analytic function $f(\cdot)$ , we get
  \begin{equation}\label{f-Sn}
f(\bS_n)=\bU f(\bLambda)\bU^\top
=\bU\operatorname{diag}(f(\lambda_1),\ldots,f(\lambda_p))
\bU^\top.
\end{equation} 
Further, let
\[f(d)=\sum_{j=0}^\infty \frac{f^{(j)}(d_0)}{j!}(d-d_0)^j\]
be the Taylor series expansion of $f(\cdot)$ at some point $d_0 >0$, valid within its interval of convergence, where $f^{(j)}(d_0)$ denotes the $j$-th  derivative of $f(\cdot)$ computed at $d_0$ with $f^{(0)}(d_0)=f(d_0)$. Define by $f_m(d)$ the $m$-order approximation of $f(d)$ with
\[f_m(d)=\sum_{j=0}^m \frac{f^{(j)}(d_0)}{j!}(d-d_0)^j.\]
Then, it holds that
  \begin{eqnarray}\label{TS-f-Sn}
f(\bS_n)&\approx& \bU f_m(\bLambda)\bU^\top
=\bU\operatorname{diag}(f_m(\lambda_1),\ldots,f_m(\lambda_p))
\bU^\top\nonumber\\
&=&\sum_{j=0}^m \frac{f^{(j)}(d_0)}{j!}(\bS_n-d_0\bI_p)^j 
=\alpha_0\bI_p +\sum_{j=1}^m\alpha_j\bS_n^j=f_m(\bS_n),
\end{eqnarray} 
where $\alpha_j$, $j=0,1,\ldots,m$, depend on $d_0$ and $f^{(j)}(d_0)$, $j=0,1,\ldots,m$.

  We optimize over the entire space of polynomials of degree at most $m$. The Taylor expansion motivates this representation, but the loss-minimizing coefficients need not be Taylor coefficients of a prescribed analytic function. The coefficients  $\alpha_j$, $j=0,1,\ldots,m$ , are  obtained by minimizing the quadratic loss  \cite[see][]{haff1979, KrishGupta1989, yang1994estimation, wang2015shrinkage, BodnarGuptaParolya2014, lwQIS2020, bodnar2025reviving}
\begin{equation}\label{loss-Sn}
L_n(\balpha)= \frac{1}{p}\|f_m(\bS_n)-\bSigma\|^2_F
\end{equation}
where $\balpha=(\alpha_0,\alpha_1,\ldots, \alpha_m)^\top$ and the symbol $\|\cdot\|_F$ denotes the Frobenius norm defined by $\|\bA\|_F=\sqrt{\text{tr}(\bA^\top\bA)}$ for a matrix $\bA$.   The higher-order nonlinear shrinkage estimator $f_m(\bS_n)$ in \eqref{TS-f-Sn} includes two important special cases: (i) estimator defined by the diagonal matrix with equal element when $m=0$ and (ii) linear shrinkage estimator of \cite{BodnarGuptaParolya2014} with the identity target matrix when $m=1$.

Define
\begin{equation}\label{eq:mM-Sn}
\bm_n(m)=
\begin{pmatrix}
\frac{1}{p}\text{tr}[\bSigma]\\
\frac{1}{p}\text{tr}[\bS_n\bSigma]\\
\vdots\\
\frac{1}{p}\text{tr}[(\bS_n)^m\bSigma]
\end{pmatrix},~~ 
\bM_n(m)=\begin{pmatrix}
1& \frac{1}{p}\text{tr}[\bS_n]  & \ldots & \frac{1}{p}\text{tr}[(\bS_n)^m] \\
\frac{1}{p}\text{tr}[\bS_n]& \frac{1}{p}\text{tr}[(\bS_n)^2]  & \ldots & \frac{1}{p}\text{tr}[(\bS_n)^{m+1}] \\
\vdots&\vdots&\ddots&\vdots\\
\frac{1}{p}\text{tr}[(\bS_n)^m]& \frac{1}{p}\text{tr}[(\bS_n)^{m+1}]  & \ldots & \frac{1}{p}\text{tr}[(\bS_n)^{2m}] 
\end{pmatrix}.
\end{equation}
Then, it holds that
\begin{eqnarray}\label{eq: loss_decomp}
L_n(\balpha)&=& 
\frac{1}{p}\text{tr}\left[\left(\left(\alpha_0\bI_p +\sum_{j=1}^m\alpha_j(\bS_n)^j\right)-\bSigma\right)^\top\left(\left(\alpha_0\bI_p +\sum_{j=1}^m\alpha_j(\bS_n)^j\right)-\bSigma\right)\right]\\
&&\hspace{-2cm}= \balpha^\top \bM_n(m) \balpha-2\bm_n(m)^\top \balpha +\frac{1}{p}\text{tr}[\bSigma^2]\nonumber\\
&&\hspace{-2cm}=(\balpha- \bM_n(m)^{-1} \bm_n(m))^\top\bM_n(m)(\balpha- \bM_n(m)^{-1} \bm_n(m))+\frac{1}{p}\text{tr}[\bSigma^2]-\bm_n(m)^\top\bM_n(m)^{-1} \bm_n(m)\nonumber,
\end{eqnarray}
where   the inverse and the last equality are understood whenever $\bM_n(m)$ is   nonsingular (see Proposition \ref{th:PD-M-Sn}). 

\begin{proposition}\label{th:PD-M-Sn}
Let $m\geq 0$. If $\bS_n$ has at least $m+1$ distinct
eigenvalues, then the matrix $\bM_n(m)$ defined in
\eqref{eq:mM-Sn} is positive definite.
In particular, if the entries of $\bX_n$ have an
absolutely continuous distribution, then $\bM_n(m)$
is positive definite with probability one for
$m<\min(p,n)$.
\end{proposition}

\begin{proof}
To prove that $\bM_n(m)$ is positive definite,
we note that $\bM_n(m)$ is a Gram matrix with
entries
\[
\{\bM_n(m)\}_{ij}
=\frac{1}{p}\tr(\bS_n^{i+j-2})
=\frac{1}{p}\sum_{k=1}^p
\lambda_k^{i-1}\lambda_k^{j-1},
\]
for $i,j=1,\ldots,m+1$.
For any nonzero vector
$\mathbf{a}=(a_0,\ldots,a_m)^\top$, we obtain
\[
\mathbf{a}^\top\bM_n(m)\mathbf{a}
=\frac{1}{p}\sum_{k=1}^p
\left(\sum_{j=0}^m a_j\lambda_k^j\right)^2.
\]
Since a nonzero polynomial of degree at most $m$
has at most $m$ distinct roots, the right-hand side
is strictly positive whenever $\bS_n$ has at least
$m+1$ distinct eigenvalues.

Finally, under absolute continuity, the nonzero
eigenvalues of $\bS_n$ are distinct with probability
one, and $\operatorname{rank}(\bS_n)=\min(p,n-1)$.
Consequently, $\bS_n$ has $\min(p,n)$ distinct
eigenvalues with probability one, which completes
the proof.
\end{proof}

We note that under standard large-dimensional asymptotics for every fixed $m$
the matrix $\bM_n(m)$ is positive definite
asymptotically almost surely. Indeed, the empirical
spectral distribution of $\bS_n$ converges almost
surely to a limiting distribution $F$
(see \cite{bai2010spectral}), which possesses a
nontrivial absolutely continuous component
(see \cite{silverstein_choi_1995}).
Consequently,
\[
\bM_n(m)\xrightarrow{a.s.}
\left(\int x^{i+j-2}\,dF(x)\right)_{i,j=1}^{m+1},
\]
where the limiting matrix is positive definite (see, proof of Theorem \ref{prop:slow-order} for details). 
The vector of optimal shrinkage intensities which minimizes the loss function \eqref{loss-Sn} is given by

\vspace{-0.5cm}

\begin{equation}\label{alpha-opt-Sn}
\balpha^*_n(m)=\bM^{-1}_n(m)\bm_n(m),
\end{equation}
 while $\frac{1}{p}\text{tr}[\bSigma^2]- L_{n;2}(m)$ with
\begin{equation}\label{Ln2-Sn}
L_{n;2}(m)=\bm^\top_n(m) \bM^{-1}_n(m) \bm_n(m)
\end{equation}
evaluates the quality of the approximation $f_m(\bS_n)$ in which larger values of $L_{n;2}(m)$ indicate a better approximation. In Theorem \ref{th:shrinkage-recursion}, we prove that $L_{n;2}(m)$ is an increasing function. 


The Hankel moment  matrix $\bM_n(m)$   can become severely ill-conditioned as $m$
  increases (see, e.g., \cite{widom1966small}).   The recursive expressions in
Theorem \ref{th:shrinkage-recursion}   avoid repeated full matrix inversions,
but they do not guarantee numerical stability. For large  $m$ one can either increase the numerical precision or apply some stable QR-based inversion. This problem is left for future research.

Define the $m$-dimensional vector $\tilde{\bm}_n(m-1)=\left(\frac{1}{p}\text{\rm tr}[\bS_n^m],  \ldots,  \frac{1}{p}\text{\rm tr}[\bS_n^{2m-1}]\right)^\top$. Let $\bm_n(m-1)$ be constructed from $\bm_n(m)$ by deleting its last element and let the $m\times m$ matrix $\bM_n(m-1)$ be obtained from $\bM_n(m)$ by deleting its last row and last column. The next theorem provides the recursive formulae for $L_{n;2}(m)$ and $\balpha^*_n(m)$ and shows additionally that $L_{n;2}(m)$ is an increasing function with respect to $m$.

\begin{theorem}\label{th:shrinkage-recursion}
    For every $m\geq1$ such that $\bM_n(m)$ is positive definite, the following identities hold:
   \begin{eqnarray}\label{eq:loss-dif}
       L_{n;2}(m) - L_{n;2}(m-1)= \left(\psi (\balpha^*_n(m-1))\right)^2 \xi_{n,m} \geq 0
   \end{eqnarray}
  and 
    \begin{eqnarray}\label{eq:alp_m_recursive}
        \balpha^*_n(m) =
        \begin{pmatrix}
        \balpha^*_n(m-1)-  \psi \left(\balpha^*_n(m-1)\right)\bM^{-1}_n(m-1)\tilde{\bm}_n(m-1)\\  \psi \left(\balpha^*_n(m-1)\right)
                  \end{pmatrix},
    \end{eqnarray}  
with
\begin{equation}\label{eq:xi}
\xi_{n,m}=\frac{1}{p}\text{\rm tr} [\bS_n^{2m}]-\tilde{\bm}^\top_n(m-1)\bM^{-1}_n(m-1)\tilde{\bm}_n(m-1) =\frac{|\bM_n(m)|}{|\bM_n(m-1)|}
\end{equation}
  and
\begin{eqnarray}\label{eq:psi_m_recursive}
    \psi \left(\balpha^*_n(m-1)\right)= \frac{\frac{1}{p}\text{\rm tr}[\bS_n^m\bSigma]-\tilde{\bm}^\top_n(m-1)\balpha^*_n(m-1)}{\xi_{n,m}}.
\end{eqnarray}
The initial values are  given by $\bm_n(0)=\frac{1}{p}\text{\rm tr}(\bSigma)$, $\tilde{\bm}_n(0)=\frac{1}{p}\text{\rm tr}(\bS_n)$, $\bM_n(0)=1$, $ L_{n;2}(0)=\left( \frac{1}{p}\text{\rm tr}(\bSigma)\right)^2$, and $\balpha^*_n(0)=\frac{1}{p}\text{\rm tr}(\bSigma)$. 
\end{theorem}

\begin{proof}[Proof of Theorem \ref{th:shrinkage-recursion}:]
 The proof is based on the implementation of the block-inverse formula for a symmetric positive definite matrix $\bM_n(m)$. Let $\bM_n(m)$ be partitioned as
$$
    \bM_n(m) = 
\begin{pmatrix}
\bM_n(m-1) & \tilde{\bm}_n(m-1) \\
\tilde{\bm}^\top_n(m-1) &   \frac{1}{p}\text{\rm tr} [\bS_n^{2m}]
\end{pmatrix}
$$
and let 
$$\xi_{n,m}=\frac{1}{p}\text{\rm tr} [\bS_n^{2m}]-\tilde{\bm}^\top_n(m-1)\bM^{-1}_n(m-1)\tilde{\bm}_n(m-1)>0$$
be its Schur complement, which is positive   whenever $\bM_n(m)$ is positive definite by  Proposition \ref{th:PD-M-Sn}.

The application of the block-inversion formula to $\bM_n(m)$ yields
\begin{eqnarray}\label{Minvm}
    \bM^{-1}_n(m) = 
\begin{pmatrix}
\bM^{-1}_n(m-1)+ \frac{\bM^{-1}_n(m-1)\tilde{\bm}_n(m-1)\tilde{\bm}^\top_n(m-1)\bM^{-1}_n(m-1)}{\xi_{n,m}}  & -\frac{\bM^{-1}_n(m-1)\tilde{\bm}_n(m-1)}{\xi_{n,m}} \\
-\frac{\tilde{\bm}^\top_n(m-1)\bM^{-1}_n(m-1)}{\xi_{n,m}} &   \frac{1}{\xi_{n,m}}
\end{pmatrix}\,.
\end{eqnarray}
Hence,
  \begin{eqnarray*}
  L_{n;2}(m)&=&   \bm_n(m)^\top \bM_n(m)^{-1} \bm_n(m) = 
  \begin{pmatrix}
      \bm^\top_n(m-1) & \frac{1}{p}\text{\rm tr} [\bS_n^{m}\bSigma]
  \end{pmatrix} \times \bM^{-1}_n(m) \times 
   \begin{pmatrix}
      \bm_n(m-1)\\ 
       \frac{1}{p}\text{\rm tr} [\bS_n^{m}\bSigma]
  \end{pmatrix} \\
  &=& \bm^\top_n(m-1)\bM^{-1}_n(m-1)\bm_n(m-1) + \frac{1}{\xi_{n,m}}(  \tilde{\bm}^\top_n(m-1)\bM^{-1}_n(m-1)\bm_n(m-1))^2 \\
  &-& \frac{2}{\xi_{m,n}}\frac{1}{p}\text{\rm tr} [\bS_n^{m}\bSigma] \tilde{\bm}^\top_n(m-1)\bM^{-1}_n(m-1)\bm_n(m-1) + \frac{1}{\xi_{n,m}}\left( \frac{1}{p}\text{\rm tr} [\bS_n^{m}\bSigma] \right)^2\\
  &=&  L_{n;2}(m-1) + \frac{1}{\xi_{n,m}}\left(\tilde{\bm}^\top_n(m-1)\bM^{-1}_n(m-1)\bm_n(m-1)- \frac{1}{p}\text{\rm tr} [\bS_n^{m}\bSigma]\right)^2\\
  &=& L_{n;2}(m-1) + \frac{1}{\xi_{n,m}}\left(\tilde{\bm}^\top_n(m-1)\balpha^*_n(m-1)- \frac{1}{p}\text{\rm tr} [\bS_n^{m}\bSigma]\right)^2\\
  &=& L_{n;2}(m-1) + \left(\psi (\balpha^*_n(m-1))\right)^2 \xi_{n,m} \,.
\end{eqnarray*} 

 Similarly, using \eqref{Minvm}, we have
    \begin{eqnarray*}
        \balpha^*_n(m) &=&  \bM^{-1}_n(m)  \bm_n(m) \\
        &=&
        \begin{pmatrix}
\bM^{-1}_n(m-1)+ \frac{\bM^{-1}_n(m-1)\tilde{\bm}_n(m-1)\tilde{\bm}^\top_n(m-1)\bM^{-1}_n(m-1)}{\xi_{n,m}}  & -\frac{\bM^{-1}_n(m-1)\tilde{\bm}_n(m-1)}{\xi_{n,m}} \\
-\frac{\tilde{\bm}^\top_n(m-1)\bM^{-1}_n(m-1)}{\xi_{n,m}} &   \frac{1}{\xi_{n,m}}
                  \end{pmatrix}
               \begin{pmatrix}
                 \bm_n(m-1)\\
                 \frac{1}{p}\text{\rm tr}\left[ \bS^m_n\bSigma \right]
                \end{pmatrix}\\
                &=& \begin{pmatrix} \bM^{-1}_n(m-1)\bm_n(m-1) + \left(\frac{ \tilde{\bm}^{\top}_n(m-1)\bM^{-1}_n(m-1)\bm_n(m-1) -\frac{1}{p}\operatorname{tr}\!\left[\bS_n^m\bSigma\right]}{ \xi_{n,m} }\right)\bM^{-1}_n(m-1)\tilde{\bm}_n(m-1) \\[1.4em] -\frac{ \tilde{\bm}^{\top}_n(m-1)\bM^{-1}_n(m-1)\bm_n(m-1) }{ \xi_{n,m} } + \frac{ \frac{1}{p}\operatorname{tr}\!\left[\bS_n^m\bSigma\right] }{ \xi_{n,m} } \end{pmatrix}\\
                &=& \begin{pmatrix}  \balpha^*_n(m-1) + \left(\frac{ \tilde{\bm}^{\top}_n(m-1)\balpha^*_n(m-1) -\frac{1}{p}\operatorname{tr}\!\left[\bS_n^m\bSigma\right]}{ \xi_{n,m} }\right)\bM^{-1}_n(m-1)\tilde{\bm}_n(m-1) \\[1.4em] - \frac{ \tilde{\bm}^{\top}_n(m-1)\balpha^*_n(m-1)-\frac{1}{p}\operatorname{tr}\!\left[\bS_n^m\bSigma\right] }{ \xi_{n,m} }  \end{pmatrix}.
    \end{eqnarray*}  
Defining 
$$\psi (\balpha^*_n(m-1))=\frac{\frac{1}{p}\operatorname{tr}\!\left[\bS_n^m\bSigma\right] - \tilde{\bm}^{\top}_n(m-1)\balpha^*_n(m-1)}{ \xi_{n,m} }$$
finishes the proof of the theorem.
\end{proof}

The results of Theorem \ref{th:shrinkage-recursion} possess several interesting interpretations. If $m=0$, then we get that $\balpha^*_n(0)=\frac{1}{p}\text{\rm tr}(\bSigma)$ and $ L_{n;2}(0)=\left( \frac{1}{p}\text{\rm tr}(\bSigma)\right)^2$ leading to 
\[L_n^*(0)=L_n(\balpha^*_n(0))=\frac{1}{p}\text{tr}[\bSigma^2]-\left(\frac{1}{p}\text{\rm tr}(\bSigma) \right)^2.\]
Consequently, $L_n^*(0)$ presents the universal upper bound of the loss for any higher-order nonlinear shrinkage estimator. If further the true population covariance matrix is proportional to the identity matrix, i.e. $\bSigma=\sigma^2 \bI_p$, then $L_n^*(0)=0$ and the optimal oracle shrinkage estimator of $\bSigma$ is proportional to the diagonal matrix with diagonal elements equal to $\balpha^*_n(0)=\frac{1}{p}\text{\rm tr}(\bSigma)$. In this case, the higher-order nonlinear shrinkage estimator is given by $\balpha^*_n(0) \bI_p$ and the order $m=0$ of the Taylor series approximation in \eqref{TS-f-Sn} is automatically selected:
\[
    \psi \left(\balpha^*_n(0)\right)= \frac{\frac{1}{p}\text{\rm tr}[\bS_n]\sigma^2-\frac{1}{p}\text{\rm tr}[\bS_n]\sigma^2}{\frac{1}{p}\text{\rm tr} [\bS_n^{2}]- \left(\frac{1}{p}\text{\rm tr}[\bS_n]\right)^2}=0 \; \Rightarrow \;
    \balpha^*_n(1)=\begin{pmatrix}
        \balpha^*_n(0) \\0
    \end{pmatrix}.
\]
It is also important to note that the decrease in the loss is proportional to the squared value of the $m$-th component of the optimal shrinkage intensities $\balpha^*_n(m)$ given by $\psi \left(\balpha^*_n(m-1)\right)$ and the Schur complement, $\xi_{n,m}$, computed for the $m$-th diagonal element of the matrix $\bM_n(m)$. As a corollary of Theorem \ref{th:shrinkage-recursion}, we get the additive decomposition of the optimal value of the loss function given by

\begin{corollary}\label{cor:los-ad}
For every $m\geq1$ such that $\bM_n(m)$ is positive definite, the following identities hold:
 \begin{equation}\label{eq:loss-ad}
       L_{n}^*(m) = L_{n}^*(m-1)- \left(\alpha^*_{n;m+1}(m)\right)^2  \frac{|\bM_n(m)|}{|\bM_n(m-1)|}=L_{n}^*(0)- \sum_{j=1}^m \left(\alpha^*_{n;j+1}(j)\right)^2  \frac{|\bM_n(j)|}{|\bM_n(j-1)|},
\end{equation}
where $\alpha^*_{n;j+1}(j)$ is the last element of $\balpha^*_{n}(j)$.
\end{corollary}

Finally, using that $\frac{1}{p}\text{\rm tr}(\bS_n)$ is a consistent estimator of $\balpha^*_n(0)=\frac{1}{p}\text{\rm tr}(\bSigma)$ (see, e.g., Corollary S.3.2 in \cite{bodnar2025reviving-S}), the bona fide optimal shrinkage estimator of $\bSigma$ is expressed as
\begin{equation}
\bS_{n;HOS}(0)=\frac{1}{p}\text{\rm tr}(\bS_n)\bI_p.
\end{equation}

The expression \eqref{alpha-opt-Sn} and the recursive formulae \eqref{eq:alp_m_recursive} and \eqref{eq:psi_m_recursive} provide the optimal shrinkage intensities which minimize the quadratic loss \eqref{loss-Sn}. However, they cannot directly be implemented in practice due to the dependence of $\bm(m)$ on the unknown population covariance matrix $\bSigma$. To derive a fully data-driven expression of the optimal shrinkage intensities, we proceed in two steps: (i) first, the double asymptotic limit of $\bm_n(m)$ is derived; (ii) second, this limit is estimated consistently under the high-dimensional asymptotic regime $p/n \rightarrow c \in (0,\infty)$ as $n \rightarrow \infty$. In Theorem \ref{th:Sn-oracle}, we derive the asymptotic deterministic equivalent to $\bm_n(m)$, while its estimation is discussed in Section \ref{sec:bona_fide_cov}.

\begin{theorem}\label{th:Sn-oracle}
Let $\bY_n$ fulfill the stochastic representation \eqref{obs}. Then, under Assumptions \textbf{(A1)}-\textbf{(A2)} for any  $m=1, 2, \ldots$, it holds that  
\begin{equation}\label{th:bm}
\left\|\bm_n(m)-\bm(m)\right\| \stackrel{a.s.}{\rightarrow} 0 
\quad \text{for} \quad p/n \rightarrow c \in (0,\infty)\quad \text{as} \quad n \rightarrow \infty
\end{equation}
where $\bm(m)=\left(f_0,f_1\ldots,f_m\right)^\top$ with $f_0=q_1$,
\begin{eqnarray}\label{eq:f-j}
    f_j&=&  \sum_{k=1}^j \frac{(-1)^{j+k} k!}{j!}q_{k+1}  B_{j,k}\left(u^{(1)},\ldots,u^{(j-k+1)}\right), \quad q_k=\frac{1}{p}\emph{tr}\left\{\bSigma^k\right\},
\end{eqnarray}
$u^{(1)}=1$ and $u^{(2)},\ldots,u^{(m)}$ are computed recursively by
\begin{equation}\label{eq:u-j}
u^{(j)}= j c_n  \sum_{k=1}^{j-1} (-1)^{k} k! q_k B_{j-1,k}\left(u^{(1)},\ldots,u^{(j-k)}\right).
\end{equation}
\end{theorem}

\begin{proof}[Proof of Theorem \ref{th:Sn-oracle}:]
Since the largest eigenvalue of $\frac{1}{p}\bSigma$ tends to zero as $p \rightarrow \infty$, the application of Theorem S.3.1 in \cite{bodnar2025reviving-S} yields the results of the theorem. 
\end{proof}

 The results of Theorem \ref{th:Sn-oracle} provide  a deterministic equivalent  of $\bm_n(m)$. Estimating this limit, namely $\bm(m)$, consistently gives us one possible way in which the optimal shrinkage intensities $\balpha^*_n(m)$ can be approximated in practice. The other way is based on the recursive formulae \eqref{eq:alp_m_recursive} and \eqref{eq:psi_m_recursive} derived in Theorem \ref{th:shrinkage-recursion}. In the latter case, an approximation of $\frac{1}{p}\text{\rm tr}[\bS_n^m\bSigma]$ is only needed to determine the $m$-th step of the recursion, which is the $m$-th element of $\bm_n(m)$ with the deterministic limit equal to $f_m$ in \eqref{eq:f-j}.

\subsection{Bona-fide shrinkage estimator of the covariance matrix}\label{sec:bona_fide_cov}

The application of Corollary S.3.2 in \cite{bodnar2025reviving-S} leads to a consistent estimator of $u^{(j)}$ expressed as
\begin{equation}\label{eq:hu-j}
\hat{u}^{(j)}=(-1)^{j-1} j! c_n \frac{1}{p}\text{tr}[(\bS_n)^{j-1}] \quad \text{for} \quad j=2,3,\ldots
\end{equation}
with $c_n=p/n$ and $\hat{u}^{(1)}=1$. Then, a consistent estimator for $q_j$ is deduced from \eqref{eq:u-j} and \eqref{eq:hu-j} and it is recursively computed by
\begin{eqnarray}\label{eq:hq-j}
\hat{q}_j&=&\frac{\hat{u}^{(j+1)}- (j+1) c_n  \sum_{k=1}^{j-1} (-1)^{k} k! \hat{q}_k B_{j,k}\left(\hat{u}^{(1)},\ldots,\hat{u}^{(j-k+1)}\right)}{(-1)^{j} (j+1)! c_n B_{j,j}\left(\hat{u}^{(1)}\right)}\nonumber\\
&=& \frac{1}{p}\text{tr}[(\bS_n)^{j}]- \sum_{k=1}^{j-1} \frac{(-1)^{k+j} k!}{j!} \hat{q}_k B_{j,k}\left(\hat{u}^{(1)},\ldots,\hat{u}^{(j-k+1)}\right)
\end{eqnarray}
for $j=2, 3, \ldots$ and $\hat{q}_1=\frac{1}{p}\text{\rm tr}[\bS_n]$. Consequently, a consistent estimator of  the deterministic equivalent $\bm(m)$ is given by $\hat{\bm}(m)=(\hat{f}_0,\hat{f}_1,\ldots,\hat{f}_m)^\top$ with
\begin{equation}\label{eq:hf-j}
\hat{f}_0=\hat{q}_1, \quad
\hat{f}_j=  \sum_{k=1}^j \frac{(-1)^{j+k} k!}{j!}\hat{q}_{k+1}  B_{j,k}\left(\hat{u}^{(1)},\hat{u}^{(2)},\ldots,\hat{u}^{(j-k+1)}\right).
\end{equation}

 Hence, the bona-fide nonlinear higher-order shrinkage estimator of the covariance matrix is deduced as
\begin{equation}\label{eq:Sn-HOS}
\bS_{n;HOS}(m)=\hat{\alpha}_0(m)\bI_p +\sum_{j=1}^m\hat{\alpha}_j(m)\bS_n^j, \, \hat{\balpha}(m)=(\hat{\alpha}_0(m),\hat{\alpha}_1(m),\ldots, \hat{\alpha}_m(m))^\top=\bM_n(m)^{-1}\hat{\bm}(m).
\end{equation}
Setting $m=1$ in \eqref{eq:Sn-HOS}, we get a special case of the linear shrinkage estimator of the covariance derived in \cite{BodnarGuptaParolya2014}. 

Using the results of Theorem \ref{th:shrinkage-recursion}, the discussion after Theorem \ref{th:Sn-oracle}, and equation \eqref{eq:hf-j}, we get a recursive procedure for the computation of the estimated shrinkage intensities expressed as
    \begin{eqnarray}\label{eq:halp_m_recursive}
        \hat{\balpha}(m) =
        \begin{pmatrix}
        \hat{\balpha}(m-1)-  \hat{\psi} \left(\hat{\balpha}(m-1)\right)\bM^{-1}_n(m-1)\tilde{\bm}_n(m-1)\\  \hat{\psi} \left(\hat{\balpha}(m-1)\right)
                  \end{pmatrix}
    \end{eqnarray}  
with
\begin{eqnarray}\label{eq:hpsi_m_recursive}
    \hat{\psi} \left(\hat{\balpha}(m-1)\right)= \frac{\hat{f}_m-\tilde{\bm}^\top_n(m-1)\hat{\balpha}(m-1)}{\frac{1}{p}\text{\rm tr} [\bS_n^{2m}]- \tilde{\bm}^\top_n(m-1)\bM^{-1}_n(m-1)\tilde{\bm}_n(m-1)}
\end{eqnarray}
and   estimated initial values $\hat{\bm}(0)=\hat{q}_1$ , $\tilde{\bm}_n(0)=\hat{q}_1$, $\bM_n(0)=1$, and   $\hat{\balpha}(0)=\hat{q}_1$. The inverse matrix $\bM^{-1}_n(m-1)$ is computed recursively as in \eqref{Minvm}. 


\paragraph{Relation to nonlinear shrinkage.}
Write the population and sample spectral decompositions as
\[
 \bSigma=\sum_{j=1}^{p}\tau_j\bv_j\bv_j^\top,
 \qquad \bS_n=\sum_{i=1}^{p}\lambda_i\bu_i\bu_i^\top,
\]
and their corresponding empirical spectral distributions as
\[
 H_n=\frac{1}p\sum_{j=1}^p\delta_{\tau_j},\qquad
 F_n=\frac{1}p\sum_{i=1}^p\delta_{\lambda_i}.
\]
Let $H_n\Rightarrow H$ and $p/n\to c\in(0,\infty)$, and denote by
$F$ the limiting sample spectral distribution of $F_n$.  Write
$m_F(z)=\int(x-z)^{-1}\,dF(x)$ and
$\breve m_F(x)=\lim_{\varepsilon\downarrow0}m_F(x+\mathrm{i}\varepsilon)$. Let $\underline F$ denote the limiting spectral distribution
of the companion sample Gram matrix $1/n\bY_n^\top\bY_n$, whose Stieltjes
transform satisfies
$m_{\underline F}(z)=c\,m_F(z)-(1-c)/z$.

For the Frobenius loss \eqref{loss-Sn}, the oracle nonlinear shrinkage
formula of \cite{ledoitpeche2011,lw12} is
\begin{equation}\label{eq:cov-explicit-oracle}
 g_{\mathrm{cov}}(x)=
 \begin{cases}
 \displaystyle\frac{x}{|1-c-cx\breve m_F(x)|^2},
       &x>0,\\[8pt]
 \displaystyle\frac{1}{(c-1)\breve m_{\underline{F}}(0)},
       &x=0,\quad c>1,
 \end{cases}
\end{equation}
where, for $c>1$, $\breve m_{\underline{F}}(0)>0$ is the unique solution of
\begin{equation}\label{eq:cov-zero-bmf0}
 \int\frac{1}{1+\breve m_{\underline{F}}(0)\tau}\,dH(\tau)=1-\frac{1}c.
\end{equation}
For $c\leq1$, the limiting distribution $F$ has no atom at zero, thus, only $x>0$ branch is active in the equality \eqref{eq:cov-explicit-oracle}.
 The corresponding nonlinear oracle
estimator is
\[
 g_{\mathrm{cov}}(\bS_n)
   =\sum_{i=1}^p g_{\mathrm{cov}}(\lambda_i)\bu_i\bu_i^\top.
\]
The oracle nonlinear shrinkage formula
\eqref{eq:cov-explicit-oracle}, originally derived in
\cite{ledoitpeche2011,lw12}, remains valid under
Assumptions \textbf{(A1)}--\textbf{(A2)}.
Indeed, the weighted trace moment results of
\cite{bodnar2025reviving}, together with the
compactness of the limiting spectral support,
establish the same limiting weighted spectral
distribution under the weaker $4+\varepsilon$
moment assumption.
In particular, if $H_n\Rightarrow H$ Theorem 4 of \cite{ledoitpeche2011} implies, for every fixed
integer $k\geq0$,
\begin{equation}\label{eq:cov-weighted-moment}
 \frac{1}p\tr(\bS_n^k\bSigma)
 =\frac{1}p\sum_{i=1}^p\sum_{j=1}^p
   \lambda_i^k\tau_j(\bu_i^\top\bv_j)^2
 \xrightarrow{a.s.}\int x^k g_{\mathrm{cov}}(x)\,dF(x).
\end{equation}

\begin{theorem}[Slowly increasing order]\label{prop:slow-order}
Suppose that Assumptions \textbf{(A1)}--\textbf{(A2)} hold,
$H_n\Rightarrow H$ and $p/n\to c\in(0,\infty)$.
Suppose, in addition, that there exist constants
$C,\gamma,B,a>0$ such that
\begin{equation}\label{eq:cov-uniform-bound}
 \sup_{0\le m\le a\log n}E_n(m)e^{-Bm}
 \le Cn^{-\gamma}
 \qquad\text{almost surely for all sufficiently large }n,
\end{equation}
where
$E_n(m)
:=
\boldsymbol{\Delta}_n(m)^\top
\bM_n(m)^{-1}\boldsymbol{\Delta}_n(m),
\qquad
\boldsymbol{\Delta}_n(m)
:=
\hat{\bm}(m)-\bm_{g,n}(m),
$
 and
\[
\bm_{g,n}(m)
:=
\left(
\frac1p\sum_{i=1}^p
\lambda_i^j g_{\mathrm{cov}}(\lambda_i)
\right)_{j=0}^m.
\]
Then, for every deterministic integer sequence
$m_n\to\infty$ with $m_n=o(\log n)$,
\begin{equation}\label{eq:LW-HOS-convergence}
 \frac{1}p
 \big\|\bS_{n;HOS}(m_n)-g_{\mathrm{cov}}(\bS_n)\big\|_F^2
 \xrightarrow{a.s.}0.
\end{equation}
\end{theorem}
\begin{proof}
Write $g=g_{\mathrm{cov}}$ for brevity. We first connect the
existing moment estimators to the oracle nonlinear shrinkage
formula. We then construct the polynomial projection of
$g(\bS_n)$, derive an exact error decomposition, and establish convergence by polynomial approximation and the assumed uniform
control of the coefficient-estimation error.

\medskip
\noindent\emph{Step 1. Connection between the finite-sample
oracle moments and $g$.}

Recall that the finite-sample optimal polynomial coefficients
and their bona fide counterparts have already been obtained as
\[
\balpha_n^*(m)=\bM_n(m)^{-1}\bm_n(m),\qquad
\hat\balpha(m)=\bM_n(m)^{-1}\hat{\bm}(m),
\]
where
\[
\bm_n(m)=\left(\frac1p\tr(\bS_n^j\bSigma)\right)_{j=0}^m,
\qquad
\bM_n(m)=\left(\frac1p\tr(\bS_n^{j+k})\right)_{j,k=0}^m.
\]
Theorem~\ref{th:Sn-oracle} and the
consistency of vector $\hat{\bold{m}}(m)$ given in \eqref{eq:hf-j} imply, for every fixed $m$,
\begin{equation}\label{eq:cov-proof-mom-est}
\hat{\bm}(m)-\bm_n(m)\xrightarrow{a.s.}0.
\end{equation}

To connect this result with $g$, recall the empirical
oracle-formula moment vector
\begin{equation}\label{eq:m_gn}
    \bm_{g,n}(m)=\left(\frac1p\sum_{i=1}^p
\lambda_i^j g(\lambda_i)\right)_{j=0}^m.
\end{equation}
Because $\bS_n=\sum_{i=1}^p\lambda_i\bu_i\bu_i^\top$,
we have, for each nonnegative integer $j$,
\[
\frac1p\tr(\bS_n^j\bSigma)
=\frac1p\sum_{i=1}^p\lambda_i^j
(\bu_i^\top\bSigma\bu_i).
\]
The weighted spectral convergence \eqref{eq:cov-weighted-moment}
therefore gives, for each fixed $j$,
\begin{equation}\label{eq:cov-proof-weighted-limit}
\frac1p\sum_{i=1}^p\lambda_i^j
(\bu_i^\top\bSigma\bu_i)
\xrightarrow{a.s.}\int x^jg(x)\,dF(x).
\end{equation}
On the other hand, the convergence of the empirical spectral
distribution, applied to $x^jg(x)$ using the regularity of the
oracle formula on the relevant sample spectra, yields
\begin{equation}\label{eq:cov-proof-oracle-limit}
\frac1p\sum_{i=1}^p\lambda_i^jg(\lambda_i)
\xrightarrow{a.s.}\int x^jg(x)\,dF(x).
\end{equation}
Subtracting \eqref{eq:cov-proof-oracle-limit} from
\eqref{eq:cov-proof-weighted-limit}, we obtain
\[
\frac1p\sum_{i=1}^p\lambda_i^j
\{\bu_i^\top\bSigma\bu_i-g(\lambda_i)\}
\xrightarrow{a.s.}0.
\]
There are only $m+1$ such components when $m$ is fixed.
Consequently,
\begin{equation}\label{eq:cov-proof-mom-oracle}
\bm_n(m)-\bm_{g,n}(m)
=\left(\frac1p\sum_{i=1}^p\lambda_i^j
\{\bu_i^\top\bSigma\bu_i-g(\lambda_i)\}
\right)_{j=0}^m\xrightarrow{a.s.}0.
\end{equation}
This is the precise connection between the finite-sample oracle
intensities of the nonlinear shrinkage estimator $\bu_i^\top\bSigma\bu_i$ and the limiting oracle
nonlinear shrinkage formula: it concerns their \emph{weighted
averages}, not convergence of each individual intensity.
Combining \eqref{eq:cov-proof-mom-est} and
\eqref{eq:cov-proof-mom-oracle}, we obtain
\begin{equation}\label{eq:cov-proof-Delta}
\begin{aligned}
\boldsymbol{\Delta}_n(m)
&=[\hat{\bm}(m)-\bm_n(m)]
+[\bm_n(m)-\bm_{g,n}(m)]
\xrightarrow{a.s.}0.
\end{aligned}
\end{equation}

We also need the limiting Gram matrix. Convergence of the
empirical sample spectral moments implies
\[
\bM_n(m)\xrightarrow{a.s.}\bM(m),\qquad
\bM(m)=\left(\int x^{j+k}\,dF(x)\right)_{j,k=0}^m.
\]
For completeness, $\bM(m)$ is positive definite. Indeed, for
any $\ba=(a_0,\ldots,a_m)^\top\ne\mathbf{0}$,
let $P_m(x)=\sum_{j=0}^ma_jx^j$. Then
\[
\ba^\top\bM(m)\ba=\int P_m(x)^2\,dF(x)>0.
\]
The strict inequality holds because a nonzero polynomial has
only finitely many roots, whereas the limiting sample spectral
distribution $F$ has a nontrivial continuous component. Thus
$\lambda_{\min}(\bM(m))>0$. Since $m$ is fixed, convergence
of the matrix entries implies convergence in operator norm;
hence $\bM_n(m)$ is nonsingular almost surely and
\begin{equation}\label{eq:cov-proof-inverse}
\bM_n(m)^{-1}\xrightarrow{a.s.}\bM(m)^{-1}.
\end{equation}

\medskip
\noindent\emph{Step 2. Polynomial projection and exact error
decomposition.}

Let $\mathcal P_m$ be the space of real polynomials of degree at
most $m$, and let $\mathbb S^p$ denote the space of real symmetric
$p\times p$ matrices. Define the linear subspace
\[
\mathcal V_{n,m}
:=\{P_m(\bS_n):P_m\in\mathcal P_m\}
=\operatorname{span}\{\bI_p,\bS_n,\ldots,\bS_n^m\}
\subseteq\mathbb S^p.
\]
The bona fide estimator belongs to $\mathcal V_{n,m}$. To
separate the error caused by restricting the degree from that
caused by estimating the polynomial coefficients, we first
find the element of $\mathcal V_{n,m}$ closest to $g(\bS_n)$.

For any $P_m(x)=\sum_{j=0}^m a_jx^j$ with coefficient vector
$\ba=(a_0,\ldots,a_m)^\top$, using the definition of $\bm_{g,n}(m)$ from \eqref{eq:m_gn}, we get in a similar manner to \eqref{eq: loss_decomp} that
\begin{equation}\label{eq:cov-proof-quadratic}
\begin{aligned}
\frac1p\|P_m(\bS_n)-g(\bS_n)\|_F^2
&=\ba^\top\bM_n(m)\ba
-2\ba^\top\bm_{g,n}(m)
+\frac1p\sum_{i=1}^pg(\lambda_i)^2.
\end{aligned}
\end{equation}

Whenever $\bM_n(m)$ is positive definite, the last expression
is a strictly convex quadratic function of $\ba$. Its
gradient is $2\bM_n(m)\ba-2\bm_{g,n}(m)$, so its unique
minimizer solves $\bM_n(m)\ba=\bm_{g,n}(m)$. Define
\[
\balpha_{g,n}(m)=\bM_n(m)^{-1}\bm_{g,n}(m),\qquad
P_{g,n,m}(x)=\sum_{j=0}^m
\{\balpha_{g,n}(m)\}_{j+1}x^j.
\]
Thus $P_{g,n,m}$ is the unique minimizing polynomial.
Note that it is not the finite-sample optimal polynomial defined earlier
in the manuscript: here we are projecting $g(\bS_n)$, not
minimizing the loss relative to $\bSigma$.
Consequently,
\[
\frac1p\sum_{i=1}^p\lambda_i^k
\{g(\lambda_i)-P_{g,n,m}(\lambda_i)\}=0,
\qquad k=0,\ldots,m.
\]
Equivalently, by the spectral decomposition of $\bS_n$,
\begin{equation}\label{eq:cov-proof-normal-eq}
\frac1p\tr\left[
\bS_n^k\{g(\bS_n)-P_{g,n,m}(\bS_n)\}
\right]=0,
\qquad k=0,\ldots,m.    
\end{equation}
These are exact finite-sample normal equations for this
projection. Under the inner product
$\langle\bA,\bB\rangle=p^{-1}\tr(\bA\bB)$ on $\mathbb S^p$, \eqref{eq:cov-proof-normal-eq} says that the residual
$g(\bS_n)-P_{g,n,m}(\bS_n)$ is orthogonal to each monomial
of $\mathcal V_{n,m}$, and therefore to the entire subspace.

This observation leads to the following identity for any polynomial $P_m(\bS_n)\in \mathcal V_{n,m}$:
\begin{equation}\label{eq:cov-proof-pythagoras}
\begin{aligned}
\frac1p\|P_m(\bS_n)-g(\bS_n)\|_F^2&=\frac1p\|(P_m(\bS_n)-P_{g,n,m}(\bS_n)) + (P_{g,n,m}(\bS_n)-g(\bS_n))\|_F^2 \\
&=\frac1p\|P_m(\bS_n)-P_{g,n,m}(\bS_n)\|_F^2+\frac1p\|P_{g,n,m}(\bS_n)-g(\bS_n)\|_F^2.
\end{aligned}
\end{equation}
The first term on the right is nonnegative, and is zero for
$P_m=P_{g,n,m}$. Hence taking the minimum of
the left- and right-hand sides of \eqref{eq:cov-proof-pythagoras} over $\mathcal P_m$ leads to
\begin{equation}\label{eq:inf}
  \frac1p\|P_{g,n,m}(\bS_n)-g(\bS_n)\|_F^2=\min_{P_m\in\mathcal P_m}\frac1p\|P_m(\bS_n)-g(\bS_n)\|_F^2.  
\end{equation}
Now recall the bona fide estimator with coefficients
$\hat\balpha(m)=\bM_n(m)^{-1}\hat{\bm}(m)$, so
\[
\hat\balpha(m)-\balpha_{g,n}(m)
=\bM_n(m)^{-1}\boldsymbol{\Delta}_n(m).
\]
Now consider the quadratic distance between bona fide and empirical oracle polynomials
\[
\begin{aligned}
&\frac1p\|\bS_{n;HOS}(m)-P_{g,n,m}(\bS_n)\|_F^2\\
&=\frac{1}{p}\text{tr}\left[\left(\left(\sum_{j=0}^m\hat\alpha_j(m)(\bS_n)^j\right)-\left(\sum_{j=0}^m\alpha_{g,n;j}(m)(\bS_n)^j\right)\right)^\top\left(\left(\sum_{j=0}^m\hat\alpha_j(m)(\bS_n)^j\right)-\left(\sum_{j=0}^m\alpha_{g,n;j}(m)(\bS_n)^j\right)\right)\right]\\
&= \frac{1}{p}\text{tr}\left[\left(\sum_{j=0}^m(\hat\alpha_j(m)-\alpha_{g,n;j}(m))(\bS_n)^j\right)^\top\left(\sum_{j=0}^m(\hat\alpha_j(m)-\alpha_{g,n;j}(m))(\bS_n)^j\right)\right]\\
&= \sum_{j=0}^m\sum_{k=0}^m
(\hat\alpha_j(m)-\alpha_{g,n;j}(m))(\hat\alpha_k(m)-\alpha_{g,n;k}(m))\underbrace{\frac1p\tr(\bS_n^{j+k})}
_{\{\bM_n(m)\}_{j+1,k+1}}\\[0.3cm]
&=(\hat\balpha(m)-\balpha_{g,n}(m))^\top
\bM_n(m)(\hat\balpha(m)-\balpha_{g,n}(m))=\boldsymbol{\Delta}_n(m)^\top
\bM_n(m)^{-1}\boldsymbol{\Delta}_n(m).
\end{aligned}
\]
At last, taking $P_m(\bS_n)=\bS_{n;HOS}(m)$ in
\eqref{eq:cov-proof-pythagoras} and using \eqref{eq:inf}, we arrive at the exact
error decomposition
\begin{equation}\label{eq:cov-error-decomposition}
\begin{aligned}
&\underbrace{\frac1p\|\bS_{n;HOS}(m)-g(\bS_n)\|_F^2}_{D_n(m)}=\underbrace{\min_{P_m\in\mathcal P_m}\frac1p\|P_m(\bS_n)-g(\bS_n)\|_F^2}_{A_n(m)}
+\underbrace{\boldsymbol{\Delta}_n(m)^\top
\bM_n(m)^{-1}\boldsymbol{\Delta}_n(m)}_{E_n(m)}.
\end{aligned}
\end{equation}
Both terms are nonnegative. Here $A_n(m)$ measures the best
polynomial approximation error at order $m$, and $E_n(m)$
measures the additional error due to estimating the coefficients.

\medskip
\noindent\emph{Step 3. Fixed-order convergence and polynomial
density in $L^2(F)$.}

For every fixed $m$, \eqref{eq:cov-proof-Delta} and
\eqref{eq:cov-proof-inverse} imply
\[
0\leq E_n(m)\leq
\frac{\|\boldsymbol{\Delta}_n(m)\|^2}{\lambda_{min}\left(\bM_n(m)\right)}\xrightarrow{a.s.}0.
\]
We next identify the limit of the approximation error. By
minimizing the quadratic form in \eqref{eq:cov-proof-quadratic}, we get
\begin{equation}\label{eq:cov-proof-An-closed}
A_n(m)=\frac1p\|P_{g,n,m}(\bS_n)-g(\bS_n)\|_F^2=\frac1p\sum_{i=1}^pg(\lambda_i)^2
-\bm_{g,n}(m)^\top\bM_n(m)^{-1}\bm_{g,n}(m).
\end{equation}
For fixed $m$, the empirical spectral convergence results
applied to $g^2$ and to the finitely many functions $x^jg(x)$
give
\[
\frac1p\sum_{i=1}^pg(\lambda_i)^2
\xrightarrow{a.s.}\int g(x)^2\,dF(x),\qquad
\bm_{g,n}(m)\xrightarrow{a.s.}
\left(\int x^jg(x)\,dF(x)\right)_{j=0}^m.
\]
Together with \eqref{eq:cov-proof-inverse}, this identifies
the limit of \eqref{eq:cov-proof-An-closed} as the minimum of
the quadratic form
\[
\int[P_m(x)-g(x)]^2\,dF(x),\qquad P_m\in\mathcal P_m.
\]
Indeed, expanding this integral for
$P_m(x)=\sum_{j=0}^ma_jx^j$ gives
\[
\ba^\top\bM(m)\ba
-2\ba^\top\left(\int x^jg(x)\,dF(x)\right)_{j=0}^m
+\int g(x)^2\,dF(x).
\]
Its unique minimizer is obtained by multiplying the moment
vector by $\bM(m)^{-1}$, and its minimum is the limit of
\eqref{eq:cov-proof-An-closed}. Thus
\begin{equation}\label{eq:cov-proof-fixed-limit}
A_n(m)\xrightarrow{a.s.}\delta_m^2,
\qquad
\delta_m^2:=\min_{P_m\in\mathcal P_m}
\int[P_m(x)-g(x)]^2\,dF(x).
\end{equation}
Combining this with $E_n(m)\to0$ shows that
\begin{equation}\label{eq:cov-proof-D-fixed}
D_n(m)\xrightarrow{a.s.}\delta_m^2
\qquad\text{for each fixed }m.
\end{equation}
We now prove that $\delta_m^2\to0$ as $m\to\infty$.
Under Assumption \textbf{(A1)}, the limiting sample
spectral distribution $F$ has compact support
\[
K=\operatorname{supp}(F)\subseteq[0,R],
\qquad
R\leq\tau_+(1+\sqrt c)^2<\infty.
\]
We first show that $g=g_{\mathrm{cov}}$ belongs to
$L^2(F)$.
Recall that Assumption \textbf{(A1)} and $\|\bu_i\|=1$ imply that
\[
\tau_-\leq\bu_i^\top\bSigma\bu_i
\leq\tau_+,\qquad i=1,\ldots,p.
\]
Consider the empirical spectral measure and the population-weighted empirical spectral measure, respectively,
\[
F_n=\frac1p\sum_{i=1}^p\delta_{\lambda_i}, \qquad \nu_n=\frac1p\sum_{i=1}^p
(\bu_i^\top\bSigma\bu_i)\delta_{\lambda_i}.
\]
For every nonnegative bounded continuous function
$\varphi$, the preceding bounds yield
\[
\begin{aligned}
\tau_-\int\varphi(x)\,dF_n(x)=\frac{\tau_-}{p}\sum_{i=1}^p
\varphi(\lambda_i)\leq\underbrace{\frac1p\sum_{i=1}^p
\varphi(\lambda_i)\bu_i^\top\bSigma\bu_i}_{=\int\varphi(x)\,d\nu_n(x)}
\leq\frac{\tau_+}{p}\sum_{i=1}^p
\varphi(\lambda_i)=\tau_+\int\varphi(x)\,dF_n(x).
\end{aligned}
\]
Equivalently, in the sense of inequalities
between finite measures,
\[
\tau_-F_n\leq\nu_n\leq\tau_+F_n.
\]

By the almost-sure convergence of the empirical
spectral distribution and the weighted spectral
convergence theorem,
\[
F_n\Rightarrow F,\qquad \nu_n\Rightarrow\nu,
\qquad
d\nu(x)=g(x)\,dF(x).
\]
Passing to the limit in the preceding inequalities
gives, for every nonnegative bounded continuous
$\varphi$,
\[
\tau_-\int\varphi\,dF
\leq\int\varphi(x)g(x)\,dF(x)
\leq\tau_+\int\varphi\,dF.
\]
Since these inequalities hold for every such
$\varphi$, they imply $\tau_-F\leq\nu\leq\tau_+F.$
In particular, for every Borel set $A$,
\[
\tau_-F(A)
\leq\int_A g(x)\,dF(x)
\leq\tau_+F(A).
\]
These inequalities imply
$
\tau_-\leq g(x)\leq\tau_+ ~~ \text{almost everywhere}.
$
Consequently, since $F$ is a probability measure,
\[
\begin{aligned}
\|g\|_{L^2(F)}^2
&=\int g(x)^2\,dF(x)\leq\tau_+^2\int dF(x)
=\tau_+^2<\infty.
\end{aligned}
\]
Thus $g\in L^2(F)$. Importantly, this conclusion
does not require $g$ to be continuous.

Now fix $\varepsilon>0$. Continuous functions on the compact
metric space $K$ are dense in $L^2(F)$, therefore there exists $h\in C(K)$ such that
\[
\|g-h\|_{L^2(F)}<\varepsilon/2.
\]
Since $K$ is a compact subset of the real line, $h$ admits a
continuous extension to $[0,R]$, for example by linear
interpolation on the connected components of $[0,R]\setminus K$.
The Weierstrass approximation theorem asserts that every
continuous real-valued function on a compact interval can be
approximated uniformly by polynomials. Applied to this
extension, it gives a polynomial $P$ for which
\[
\sup_{x\in K}|h(x)-P(x)|<\varepsilon/2.
\]
Since $F$ is a probability measure supported on $K$,
we have $\int_K dF(x)=1$. Consequently,
\[
\begin{aligned}
\|h-P\|_{L^2(F)}^2
&=\int_K |h(x)-P(x)|^2\,dF(x)\leq
\sup_{x\in K}|h(x)-P(x)|^2
\int_K dF(x)\\
&=\sup_{x\in K}|h(x)-P(x)|^2<\frac{\varepsilon^2}{4}.
\end{aligned}
\]
Taking square roots yields
$\|h-P\|_{L^2(F)}<\frac{\varepsilon}{2}.
$
Thus, uniform approximation on $K$ implies
approximation in $L^2(F)$.
 The triangle inequality
therefore gives us
\[
\|g-P\|_{L^2(F)}
\leq\|g-h\|_{L^2(F)}+\|h-P\|_{L^2(F)}
<\varepsilon.
\]
Since $\varepsilon>0$ is arbitrary, the preceding
approximation argument provides a polynomial
$P_\varepsilon$ such that
\[
\int[P_\varepsilon(x)-g(x)]^2\,dF(x)
<\varepsilon^2.
\]
Let $m_\varepsilon=\deg(P_\varepsilon)$.
Then, for every $m\geq m_\varepsilon$,
we have $P_\varepsilon\in\mathcal P_m$.
Consequently, by the definition of
$\delta_m^2$,
\[
\begin{aligned}
0\leq\delta_m^2
&=\min_{P_m\in\mathcal P_m}
\int[P_m(x)-g(x)]^2\,dF(x)\leq\int[P_\varepsilon(x)-g(x)]^2\,dF(x)
<\varepsilon^2.
\end{aligned}
\]
Thus, for every $\varepsilon>0$, there exists
$m_\varepsilon$ such that
$\delta_m^2<\varepsilon^2$ for all
$m\geq m_\varepsilon$. This proves
$\delta_m^2\to0$ as $m\to\infty$.
In particular, this argument does not require $g$ itself
to be continuous. It easily accommodates, e.g., the atom at zero when $c>1$.

\medskip
\noindent\emph{Step 4. Prescribed slowly increasing orders.}

Let $m_n\to\infty$ be any deterministic integer sequence such that
$m_n=o(\log n)$. Since $m_n/\log n\to0$, we have
$m_n\leq a\log n$ for all sufficiently large $n$. Therefore,
by \eqref{eq:cov-uniform-bound},
\[
0\leq E_n(m_n)
\leq Cn^{-\gamma}e^{Bm_n}
=\exp\{\log C-\gamma\log n+Bm_n\}
\xrightarrow{a.s.}0,
\]
because $Bm_n=o(\log n)$.

It remains to control the approximation term $A_n(m_n)$.
For every fixed integer $k\geq0$, we have $m_n\geq k$ for all
sufficiently large $n$. Since
$\mathcal P_k\subseteq\mathcal P_{m_n}$, the definition of
$A_n(m)$ in \eqref{eq:cov-error-decomposition} gives
\[
0\leq A_n(m_n)\leq A_n(k)
\]
for all sufficiently large $n$. Hence, using
\eqref{eq:cov-proof-fixed-limit},
\[
0\leq\limsup_{n\to\infty}A_n(m_n)
\leq\delta_k^2
\qquad\text{almost surely}.
\]
Since this holds for every fixed $k$ and
$\delta_k^2\to0$ by Step~3, it follows that
\[
A_n(m_n)\xrightarrow{a.s.}0.
\]
Finally, the exact decomposition
\eqref{eq:cov-error-decomposition} yields
\[
D_n(m_n)
=A_n(m_n)+E_n(m_n)
\xrightarrow{a.s.}0.
\]
That is,
\[
\frac1p
\|\bS_{n;HOS}(m_n)-g_{\mathrm{cov}}(\bS_n)\|_F^2
\xrightarrow{a.s.}0,
\]
as required in \eqref{eq:LW-HOS-convergence}.

\end{proof}
\noindent\emph{Motivation for the additional assumption.}
The uniform bound \eqref{eq:cov-uniform-bound} controls the
coefficient-estimation error as the polynomial order increases.
Indeed, by \eqref{eq:cov-error-decomposition},
\[
E_n(m)
=
\boldsymbol{\Delta}_n(m)^\top
\bM_n(m)^{-1}\boldsymbol{\Delta}_n(m),
\]
so errors in the estimated moments may be amplified by
$\bM_n(m)^{-1}$. This is particularly relevant for increasing
$m$, since the smallest eigenvalue of Hankel moment matrices may
decay exponentially with their order
(see, e.g., \cite{widom1966small}). Equivalently,
\eqref{eq:cov-uniform-bound} allows $E_n(m)$ to grow exponentially
with $m$, at a rate no faster than $e^{Bm}$, while the factor
$n^{-\gamma}$ ensures that the resulting error still vanishes for
every sequence $m_n=o(\log n)$. Thus, the additional assumption provides the
uniform-in-$m$ control that is not available from the fixed-order
consistency results alone.

\section{Higher-order nonlinear shrinkage estimation of the precision matrix}\label{sec:prec}

If $p<n$, then $\bS_n^{-1}$, the inverse of the sample covariance matrix, is the most commonly used estimator of the precision matrix $\bSigma^{-1}$. However, the situation becomes more complicated when $n<p$. In the latter case, the sample covariance matrix $\bS_n$ is singular (see \cite{srivastava2003singular}, \cite{bodnar2008properties}), and its inverse does not exist although the true population covariance matrix $\bSigma$ is a positive definite matrix. Several approaches exist in the literature to estimate the precision matrix, applicable also for $n<p$, with the   most commonly used methods summarized as
\begin{itemize}
\item The \textbf{Moore-Penrose inverse} of $\bS_n$ is the matrix $\bS_n^+$ that fulfills the following four conditions (see \cite{cook2011mean}, \cite{bodnardetteparolya2016}, \cite{imori2020mean}):
    \begin{enumerate}
    \item[] (i)~ $\bS_n^+ \bS_n\bS_n^+ =\bS_n^+$, ~~ (iii) $(\bS_n^+ \bS_n)^\top =\bS_n^+ \bS_n$,
    \item[] (ii) $\bS_n \bS_n^+\bS_n =\bS_n$, ~~ (iv) $(\bS_n \bS_n^+)^\top =\bS_n\bS_n^+ $.
\end{enumerate}
\item The \textbf{ridge inverse} of the sample covariance matrix $\bS_n$ is defined as the matrix $\bS_n^-(t)$ given by (cf.,  \cite{kubokawa2008estimation}, \cite{wang2015shrinkage})
    \[\bS_n^-(t)=(\bS_n+t\bI_p)^{-1},\]
where $t>0$ is a tuning parameter.
\item The \textbf{Moore-Penrose-ridge inverse} is expressed as (see \cite{bodnar2025reviving})
\[\bS_n^\pm(t)=(\bS_n+t\bI_p)^{-1}\bS_n(\bS_n+t\bI_p)^{-1}=(\bS_n+t\bI_p)^{-1}-t(\bS_n+t\bI_p)^{-2}.\]
\end{itemize}

Let $\bS^{\#}_n(t)$ denote the inverse or a generalized inverse of the sample covariance matrix, i.e. $\bS^{\#}_n(t) \in \{\bS_n^{-1},\bS_n^+,\bS^{-}_n(t),\bS^{\pm}_n(t)\}$. Following the approach described in Section \ref{sec:cov}, we consider the eigenvalue decomposition   $\bS^{\#}_n(t)=\bU\bLambda^{\#}\bU^\top$ where $\bLambda^{\#}=\operatorname{diag}(\lambda_1^{\#},\ldots,\lambda_p^{\#})$  is the diagonal matrix   of transformed sample eigenvalues: $\lambda_i^{\#}$ equals $1/\lambda_i$ for the ordinary inverse (when defined), $1/\lambda_i$ for $\lambda_i>0$ and zero otherwise for the Moore--Penrose inverse, $1/(\lambda_i+t)$ for the ridge inverse, or $\lambda_i/(\lambda_i+t)^2$ for the Moore--Penrose--ridge inverse. Then, for any   analytic  function $f(.)$, the $m$-order Taylor series approximation, computed at point $d_0^{\#}$, leads to
  \begin{eqnarray}\label{TS-f-iSn}
f(\bS^{\#}_n(t))&=& \bU f(\bLambda^{\#})\bU^\top\approx \bU f_m(\bLambda^{\#})\bU^\top
=\bU\operatorname{diag}(f_m(\lambda_1^{\#}),\ldots,f_m(\lambda_p^{\#}))
\bU^\top\nonumber\\
&=&\sum_{j=0}^m \frac{f^{(j)}(d_0^{\#})}{j!}(\bS^{\#}_n(t)-d_0^{\#}\bI_p)^j 
=\alpha_0^{\#}\bI_p +\sum_{j=1}^m\alpha^{\#}_j(\bS^{\#}_n(t))^j=f_m(\bS^{\#}_n(t)),
\end{eqnarray} 
where $\alpha_j^{\#}$, $j=0,1,\ldots,m$, depend on $d_0^{\#}$ and $f^{(j)}(d_0^{\#})$ for $j=0,1,\ldots,m$.

Following the discussion of Section 5 in \cite{lwQIS2020}, the shrinkage intensities $\alpha^{\#}_j$, $j=0,1,\ldots,m$ are obtained by minimizing the loss function given by 
\begin{equation}\label{loss-prec}
L^{\#}_n(\balpha^{\#},t)= \frac{1}{p}\|f_m(\bS^{\#}_n(t))\bSigma-\bI_p\|^2_F.
\end{equation}
The loss function \eqref{loss-prec} is slightly different than the one considered in the literature (see \cite{BodnarGuptaParolya2016}). This difference is motivated in \cite{lwQIS2020}, who argue that the population precision matrix $\bSigma^{-1}$ should be avoided in the definition of the loss function due to potential numerical instabilities. Rewriting \eqref{loss-prec} yields
\begin{eqnarray*}
L^{\#}_n(\balpha^{\#},t)&=& \frac{1}{p}\text{tr}\left[\left(\left(\alpha_0^{\#}\bI_p +\sum_{j=1}^m\alpha_j^{\#}(\bS^{\#}_n(t))^j\right)\bSigma-\bI_p\right)^\top\left(\left(\alpha_0^{\#}\bI_p +\sum_{j=1}^m\alpha_j^{\#}(\bS^{\#}_n(t))^j\right)\bSigma-\bI_p\right)\right]\\
&=& (\balpha^{\#})^\top \bM^{\#}(m,t) \balpha^{\#}-2\bm^{\#}(m,t)^\top \balpha^{\#} +1\\
&=&\left(\balpha^{\#}-\bM^{\#}(m,t)^{-1} \bm^{\#}(m,t)\right)^\top\bM^{\#}(m,t)\left(\balpha^{\#}-\bM^{\#}(m,t)^{-1} \bm^{\#}(m,t)\right) +L^{\#}_{n;2}(m,t),
\end{eqnarray*}
where $\balpha^{\#}=(\alpha^{\#}_0,\alpha^{\#}_1,\ldots,\alpha^{\#}_m)^\top$ and
\begin{equation}\label{L2-m-t-prec}
L^{\#}_{n;2}(m,t)=1-\bm^{\#}(m,t)^\top \bM^{\#}(m,t)^{-1} \bm^{\#}(m,t).
\end{equation}
with 
$\bm^{\#}(m,t)=
\left(
\frac{1}{p}\tr[\bSigma],\,
\frac{1}{p}\tr[\bS_n^{\#}(t)\bSigma],\,
\ldots,\,
\frac{1}{p}\tr[(\bS_n^{\#}(t))^m\bSigma]
\right)^\top
$
and
\begin{equation}\label{eq:Mmt-iSn}
\bM^{\#}(m,t)=\begin{pmatrix}
\frac{1}{p}\text{tr}[\bSigma^2] & \frac{1}{p}\text{tr}[\bS^{\#}_n(t)\bSigma^2]  & \ldots & \frac{1}{p}\text{tr}[(\bS^{\#}_n(t))^m\bSigma^2] \\
\frac{1}{p}\text{tr}[\bS^{\#}_n(t)\bSigma^2]& \frac{1}{p}\text{tr}[(\bS^{\#}_n(t))^2\bSigma^2]  & \ldots & \frac{1}{p}\text{tr}[(\bS^{\#}_n(t))^{m+1}\bSigma^2] \\
\vdots&\vdots&\ddots&\vdots\\
\frac{1}{p}\text{tr}[(\bS^{\#}_n(t))^m\bSigma^2]& \frac{1}{p}\text{tr}[(\bS^{\#}_n(t))^{m+1}\bSigma^2]  & \ldots & \frac{1}{p}\text{tr}[(\bS^{\#}_n(t))^{2m}\bSigma^2] 
\end{pmatrix}.
\end{equation}

 The matrix $\bM^{\#}(m,t)$ is a weighted Hankel Gram matrix. As
$\bSigma^2$ is positive definite, this matrix is positive definite  if and
only if $\bS_n^{\#}(t)$ has at least $m+1$ distinct eigenvalues.
All inverses below are understood to be defined only when the relevant
Gram matrix is nonsingular. This gives  the following theorem. 

\begin{theorem}\label{th:shrinkage-prec}
The vector of optimal shrinkage intensities which minimizes the loss function \eqref{loss-prec} is given by
\begin{equation}\label{alpha-opt-prec}
\balpha^{*}_n(m,t)=\bM^{\#}(m,t)^{-1}\bm^{\#}(m,t),
\end{equation}
where $t$  is a tuning parameter and its optimal value is obtained by minimizing $L^{\#}_{n;2}(m,t)$ in \eqref{L2-m-t-prec}.
\end{theorem}

  The matrix $\bM^{\#}(m,t)$ possesses similar properties as the matrix $\bM(m)$ in Section 2 and it becomes ill-conditioned for larger values of $m$. To deal with the issue, recursive formulae for the computation of optimal shrinkage intensities and the values of the loss function are derived. These formulae are later used to stabilize the numerical computation of optimal shrinkage intensities. 

Define $\tilde{\bm}^{\#}_n(m-1, t)=\left(\frac{1}{p}\text{\rm tr}[(\bS^{\#}_n(t))^m\bSigma^2],  \ldots,  \frac{1}{p}\text{\rm tr}[(\bS^{\#}_n(t))^{2m-1}\bSigma^2]\right)^\top$. Let $\bm^{\#}_n(m-1)$ be obtained from $\bm^{\#}_n(m)$ by deleting its last element and let $\bM^{\#}_n(m-1)$ be constructed from $\bM^{\#}_n(m)$ by deleting its last row and column. We have the following result

\begin{theorem}\label{th:prec_shrinkage-recursion}
      For every fixed $t$  and  $m\geq1$ such that $\bM^{\#}_n(m,t)$ is positive definite, the following identities hold:
   \begin{eqnarray}
       L^{\#}_{n;2}(m-1,t) - L^{\#}_{n;2}(m,t)= \left(\psi \left(\balpha^*_n(m-1, t)\right) \right)^2 \xi_{n,m}(t) \ge 0
   \end{eqnarray}
    and 
      \begin{eqnarray}
        \balpha^*_n(m, t) =
        \begin{pmatrix}
        \balpha^*_n(m-1, t)-  \psi \left(\balpha^*_n(m-1, t)\right)\bM^{\#}_n(m-1, t)^{-1}\tilde{\bm}^{\#}_n(m-1,t)\\  \psi \left(\balpha^*_n(m-1, t)\right)
                  \end{pmatrix}
    \end{eqnarray}   
with
\begin{equation}\label{xi_t}
\xi_{n,m}(t)= \frac{1}{p}\text{\rm tr}[(\bS^{\#}_n(t))^{2m}\bSigma^2] - \tilde{\bm}^{\#\;\top}_n(m-1, t)\bM^{\#}_n(m-1, t)^{-1}\tilde{\bm}^{\#}_n(m-1, t) = \frac{|\bM^{\#}_n(m, t)|}{|\bM^{\#}_n(m-1, t)|}
\end{equation}
and
\begin{eqnarray}
    \psi \left(\balpha^*_n(m-1, t)\right)= \frac{\frac{1}{p}\text{\rm tr}[(\bS^{\#}_n(t))^m\bSigma]-\tilde{\bm}^{\#\;\top}_n(m-1, t)\balpha^*_n(m-1, t)}{\xi_{n,m}(t)}\,.
\end{eqnarray}
The initial values are given by $\bm^{\#}_n(0, t)=\frac{1}{p}\text{\rm tr}(\bSigma)$,   $\tilde{\bm}^{\#}_n(0,t)=\frac{1}{p}\text{\rm tr}[(\bS^{\#}_n(t))\bSigma^2]$, $\bM^{\#}_n(0, t)=\frac{1}{p}\text{\rm tr}[\bSigma^2]$, $ L^{\#}_{n;2}(0, t)=1-\frac{\left( \frac{1}{p}\text{\rm tr}(\bSigma)\right)^2}{\frac{1}{p}\text{\rm tr}[\bSigma^2]}$, and $\balpha^*_n(0, t)=\frac{\frac{1}{p}\text{\rm tr}(\bSigma)}{\frac{1}{p}\text{tr}[\bSigma^2]}$. 
\end{theorem}

The proof of Theorem \ref{th:prec_shrinkage-recursion} follows along the lines of the proof of Theorem \ref{th:shrinkage-recursion}. The findings of Theorem \ref{th:prec_shrinkage-recursion}, in particular, show that the loss of an optimal shrinkage estimator is upper bounded by $ L^{\#}_{n;2}(0, t)=1-\frac{\left( \frac{1}{p}\text{\rm tr}(\bSigma)\right)^2}{\frac{1}{p}\text{\rm tr}[\bSigma^2]}$ for all $t>0$ and $m=1,2,\ldots$, which is zero when $\bSigma=\sigma^2 \bI_p$ for some $\sigma^2>0$. The quantity 
$$\left(\psi \left(\balpha^*_n(m-1, t)\right) \right)^2 \xi_{n,m}(t)=(\alpha^*_{n;m+1}(m, t))^2\xi_{n,m}(t)$$ 
with $\alpha^*_{n;m+1}(m, t)$ being the $(m+1)$-th element of the vector $\balpha^*_n(m, t)$ determines the absolute decrease in the loss function when the $m$-th order Taylor series approximation is used with respect to the loss computed for the case of the $(m-1)$-th order approximation. Furthermore, if the optimal value of the tuning parameter $t$ for the $(m-1)$-th order approximation is determined, say by $t^*_{m-1}$, then the smallest value of the loss $L^{\#}_{n;2}(m,t)$ is upper bounded by $L^{\#}_{n;2}(m,t^*_{m-1}) \le L^{\#}_{n;2}(m-1,t^*_{m-1})$. 




In contrast to the results presented in Section 2, both $\bm^{\#}(m,t)$ and $\bM^{\#}(m,t)$ depend on the unknown covariance matrix. To derive a completely data-driven vector of optimal shrinkage intensities which asymptotically behaves similarly to $\balpha^{*}_n(m,t)$, we proceed in two steps. First, we derive a consistent estimator of $\balpha^{*}_n(m,t)$ in the high-dimensional setting and then estimate the limits consistently. The results for the ordinary inverse $\bS_n^{-1}$ and for the three considered pseudo-inverses are presented below in Sections \ref{sec:prec-ord} and \ref{sec:prec-gi}, respectively.

\subsection{Case $p<n$}\label{sec:prec-ord}
 We set $\bS^{\#}_n(t) =\bS^{-1}_n$ and, consequently, make use of the notations $\balpha_n(m)$, $\bm_n(m)=(m_{n;j}(m))_{j=0,\ldots,m}$, $\bM_n(m)=(M_{n;j,r}(m))_{j,r=0,\ldots,m}$, and $L_{n;2}(m)$ to reflect the fact that the ordinary inverse of the sample covariance matrix is used.  The inverse-based statements also require that $\bS_n$ is nonsingular; for example, this holds almost surely under an absolutely continuous sampling distribution and $p<n$. Furthermore, it is noted that the tuning parameter $t$ is not present when $\bS_n^{-1}$ is employed. 

In the following, we will need the following lemma, which is a special case of Corollary S.2.1 in \cite{bodnar2025reviving-S}.

\begin{lemma}\label{lem:prec-ord}
Let $\bY_n$ fulfill the stochastic representation \eqref{obs}. Then, under Assumptions \textbf{(A1)}-\textbf{(A2)} for any  $j=1, 2, \ldots$ and $l \in\{1,2\}$, it holds that
\begin{equation}\label{eq:tr-sjl}
\left|\frac{1}{p}\emph{tr}( \bS_n^{-j}\bSigma^l)-s_{j,l}\right| \stackrel{a.s.}{\rightarrow} 0\quad\text{for} \quad p/n \rightarrow c \in (0, 1) 
\quad \text{as} \quad n \rightarrow \infty
\end{equation}
where 
\begin{equation}\label{eq:sjl}
s_{1,1}=\frac{1}{1-c_n},\,
s_{1,2}=\frac{1}{1-c_n}\frac{1}{p}\emph{tr}\left[\bSigma\right],\,s_{j,l}=
\frac{(-1)^{j}}{(j)!} 
\sum_{k=1}^{j} (-1)^{k} k! \tilde{d}_{k-l} 
 B_{j,k}\left(\tilde{w}^{(1)},\ldots,\tilde{w}^{(j-k+1)}\right),
\end{equation}
with
\begin{eqnarray}\label{eq:td}
&&\tilde{d}_k=\frac{1}{p}\emph{tr}\left[\bSigma^{-k}\right], \quad k=-1,0,1,2,\ldots,
\\
&&\tilde{w}^{(1)}=\frac{1}{1-c_n},\tilde{w}^{(j)}= j \sum_{k=1}^{j-1} \frac{(-1)^{k} k!}{(1-c_n)^{k+1}} B_{j-1,k}\left(w^{(1)},\ldots,w^{(j-k)}\right), \quad j=2,3,\ldots, \label{eq:tilde-w}\\
&&w^{(1)}=\frac{c_n}{1-c_n}\tilde{d}_1, w^{(j)}= -c_n \sum_{k=1}^j (-1)^{k} k! \tilde{d}_k B_{j,k}\left(\tilde{w}^{(1)},\ldots,\tilde{w}^{(j-k+1)}\right)\quad j=2,3,\ldots,.\label{eq:wpr}
\end{eqnarray}
\end{lemma}

The application of Lemma \ref{lem:prec-ord} leads to the expression of the asymptotic deterministic equivalent of the optimal shrinkage intensities $\balpha_n(m)$ and of $L_{n;2}(m)$, presented in Theorem \ref{th:inv}.

\begin{theorem}\label{th:inv}
Let $\bY_n$ fulfill the stochastic representation \eqref{obs}. Then, under Assumptions \textbf{(A1)}-\textbf{(A2)} for any $m=1, 2, \ldots$, it holds that  
\begin{equation}\label{th:balp-inv}
\left\|\balpha_n(m)-\balpha_{pr}(m)\right\| \stackrel{a.s.}{\rightarrow} 0 
\quad \text{with} \quad \balpha_{pr}(m)=\bM_{pr}(m)^{-1} \bm_{pr}(m)
\end{equation}
and
\begin{equation}\label{th:L2-inv}
|L_{n;2}(m)-L_{pr;2}(m)| \stackrel{a.s.}{\rightarrow} 0
\quad \text{with} \quad L_{pr;2}(m)=1-\bm_{pr}(m)^\top \bM_{pr}(m)^{-1} \bm_{pr}(m)
\end{equation}
for $p/n \rightarrow c \in (0,1)$ as $n \rightarrow \infty$,
where 
\begin{equation}\label{eq:Mm-iSn}
\bm_{pr}(m)=
\begin{pmatrix}
q_1\\
s_{1,1}\\
\vdots\\
s_{m,1}\end{pmatrix},
\quad 
\bM_{pr}(m)=\begin{pmatrix}
q_2 & s_{1,2}  & \ldots & s_{m,2} \\
s_{1,2}& s_{2,2}  & \ldots & s_{m+1,2} \\
\vdots&\vdots&\ddots&\vdots\\
s_{m,2}& s_{m+1,2} & \ldots & s_{2m,2} 
\end{pmatrix}.
\end{equation}
\end{theorem}

 In the next subsection, we derive consistent estimators for $\balpha_{pr}(m)$ and $L_{pr;2}(m)$, and present data-driven approaches for the computation of the higher-order nonlinear shrinkage estimator of the precision matrix when $p<n$.

\subsubsection{Bona fide shrinkage estimator}\label{sec:srinkage-prec-BF}

Using Corollary S.2.3 in \cite{bodnar2025reviving-S}, we get consistent estimators of $w^{(j)}$, $j=1, 2,\ldots$, expressed as 
\begin{eqnarray}\label{hw0-all}
\hat{w}^{(j)}&=& (-1)^{j-1} j! c_n \frac{1}{p}\text{tr}\left[ \bS_n^{-j}\right].
\end{eqnarray}
Consequently, consistent estimators for $\tilde{w}^{(j)}$, $j=1, 2,\ldots$, are given by $\hat{\tilde{w}}^{(1)}=\tilde{w}^{(1)}=\frac{1}{1-c_n}$
and
\begin{equation}\label{eq:hat-tilde-w}
\hat{\tilde{w}}^{(j)}= j \sum_{k=1}^{j-1} \frac{(-1)^{k} k!}{(1-c_n)^{k+1}} B_{j-1,k}\left(\hat{w}^{(1)},\ldots,\hat{w}^{(j-k)}\right), j=2,3,\ldots . 
\end{equation}

The application of \eqref{eq:wpr} and \eqref{eq:hat-tilde-w} yields recursive formulae of consistent estimators for $\tilde{d}_j$, $j=1,2,\ldots$, expressed as
\begin{eqnarray}\label{eq:hat-tdk}
\hat{\tilde{d}}_{-1} &=&  \hat{q}_1, \quad \hat{\tilde{d}}_{0}=1, \nonumber\\
\hat{\tilde{d}}_j&=&\frac{\hat{w}^{(j)}+c_n \sum_{k=1}^{j-1} (-1)^{k} k! \hat{\tilde{d}}_k B_{j,k}\left(\hat{\tilde{w}}^{(1)},\ldots,\hat{\tilde{w}}^{(j-k+1)}\right)}{c_n (-1)^{j+1} j! B_{j,j}\left(\hat{\tilde{w}}^{(1)}\right)}\nonumber \\
&=&(1-c_n)^j\frac{1}{p}\text{tr}\left[ \bS_n^{-j}\right]-(1-c_n)^j\sum_{k=1}^{j-1} (-1)^{k+j} \frac{k!}{j!} \hat{\tilde{d}}_k B_{j,k}\left(\hat{\tilde{w}}^{(1)},\ldots,\hat{\tilde{w}}^{(j-k+1)}\right)\,,
\end{eqnarray}
where we have used the fact that $B_{j,j}\left(\hat{\tilde{w}}^{(1)}\right)= (1-c_n)^{-j}$.
The application of the consistent estimators for $q_1$ and $q_2$ presented in \eqref{eq:hq-j} yields the bona fide consistent estimators of the optimal shrinkage intensities and the limiting value of the loss function, which are summarized in Theorem \ref{th:prec-BF}.

\begin{theorem}\label{th:prec-BF}
Let $\bY_n$ fulfill the stochastic representation \eqref{obs}. Then, under Assumptions \textbf{(A1)}-\textbf{(A2)} for any $m=1, 2, \ldots$, it holds that  
\begin{equation}\label{th:balp-inv-BF}
\left\|\hat{\balpha}_{pr}(m)-\balpha_{pr}(m)\right\| \stackrel{a.s.}{\rightarrow} 0 
\quad \text{with} \quad \hat{\balpha}_{pr}(m)=\hat{\bM}_{pr}(m)^{-1} \hat{\bm}_{pr}(m)
\end{equation}
and
\begin{equation}\label{th:L2-prec-BF}
|\hat{L}_{pr;2}(m)-L_{pr;2}(m)| \stackrel{a.s.}{\rightarrow} 0
\quad \text{with} \quad \hat{L}_{pr;2}(m)=1-\hat{\bm}_{pr}(m)^\top \hat{\bM}_{pr}(m)^{-1} \hat{\bm}_{pr}(m)
\end{equation}
for $p/n \rightarrow c \in (0,1)$ as $n \rightarrow \infty$,
where 
\begin{equation}\label{eq:hMm-iSn}
\hat{\bm}_{pr}(m)=
\begin{pmatrix}
\hat{q}_1\\
\hat{s}_{1,1}\\
\vdots\\
\hat{s}_{m,1}\end{pmatrix},
\quad 
\hat{\bM}_{pr}(m)=\begin{pmatrix}
\hat{q}_2 & \hat{s}_{1,2}  & \ldots & \hat{s}_{m,2} \\
\hat{s}_{1,2}& \hat{s}_{2,2}  & \ldots & \hat{s}_{m+1,2} \\
\vdots&\vdots&\ddots&\vdots\\
\hat{s}_{m,2}& \hat{s}_{m+1,2} & \ldots & \hat{s}_{2m,2} 
\end{pmatrix},
\end{equation}
\begin{equation}\label{eq:hsjl}
\hat{s}_{1,1}=\frac{1}{1-c_n},\,
\hat{s}_{1,2}=\frac{1}{1-c_n}\hat{q}_1,\,\hat{s}_{j,l}=
\frac{(-1)^{j}}{(j)!} 
\sum_{k=1}^{j} (-1)^{k} k! \hat{\tilde{d}}_{k-l} 
 B_{j,k}\left(\hat{\tilde{w}}^{(1)},\ldots,\hat{\tilde{w}}^{(j-k+1)}\right),
\end{equation}
with $\hat{\tilde{w}}^{(j)}$ and $\hat{\tilde{d}}_{j}$ are given in \eqref{eq:hat-tilde-w} and \eqref{eq:hat-tdk}, respectively. 
\end{theorem}

 The results of Theorem \ref{th:prec-BF} lead to the  bona fide  higher-order nonlinear shrinkage estimator of the precision matrix expressed as
\begin{equation}\label{eq:BF-prec}
\hat{\bPi}_{n;MP}(m)=\hat{\alpha}_{pr;0}(m)\bI_p +\sum_{j=1}^m\hat{\alpha}_{pr;j}(m)\bS_n^{-j}, \quad \hat{\balpha}_{pr}(m)=(\hat{\alpha}_{pr;0}(m),\hat{\alpha}_{pr;1}(m),\ldots, \hat{\alpha}_{pr;m}(m))^\top.
\end{equation}
The notation MP is used in the definition of $\hat{\bPi}_{n;MP}$ to reflect that the Moore-Penrose inverse becomes the ordinary inverse when $p<n$. Setting $m=1$ in \eqref{eq:BF-prec}, we get the linear shrinkage estimator of the precision matrix introduced in \cite{BodnarGuptaParolya2016}. 

Similarly to the data-driven recursive procedure introduced for the computation of the nonlinear shrinkage estimator of the covariance matrix in Section \ref{sec:bona_fide_cov}, a recursive procedure is designed for the precision matrix. We have
  \begin{eqnarray}\label{eq:halp_m_recursive_pr}
        \hat{\balpha}_{pr}(m) =
        \begin{pmatrix}
        \hat{\balpha}_{pr}(m-1)-  \hat{\psi}_{pr}\left(\hat{\balpha}_{pr}(m-1)\right)\hat{\bM}^{-1}_{pr}(m-1)\hat{\tilde{\bm}}_{pr}(m-1)\\  \hat{\psi}_{pr} \left(\hat{\balpha}_{pr}(m-1)\right)
                  \end{pmatrix}
    \end{eqnarray}   
with $\hat{\tilde{\bm}}_{pr}(m-1)=\left(\hat{s}_{m,2} ,\ldots,\hat{s}_{2m-1,2} \right)^\top$ and
\begin{eqnarray}\label{eq:hpsi_m_recursive_pr}
    \hat{\psi}_{pr} \left(\hat{\balpha}_{pr}(m-1)\right)= \frac{\hat{s}_{m,1}- \hat{\tilde{\bm}}^\top_{pr}(m-1)\hat{\balpha}_{pr}(m-1)}{\hat{s}_{2m,2} - \hat{\tilde{\bm}}_{pr}^\top(m-1)\hat{\bM}_{pr}^{-1}(m-1)\hat{\tilde{\bm}}_{pr}(m-1)}
\end{eqnarray}
and initial values $\hat{\bm}_{pr}(0)=\hat{q}_1$, $\hat{\tilde{\bm}}_{pr}(0)=\hat{s}_{1,2}$, $\hat{\bM}_{pr}(0)=\hat{q}_2$, $ \hat{L}_{pr;2}(0)=1-\frac{\hat{q}_1^2}{\hat{q}_2}$, and $\hat{\balpha}_{pr}(0)=\frac{\hat{q}_1}{\hat{q}_2}$. The inverse matrix $\hat{\bM}^{-1}_{pr}(m)$ is computed recursively by
\begin{eqnarray}\label{Minvm_pr}
\hat{\bM}^{-1}_{pr}(m) = 
\begin{pmatrix}
\hat{\bM}^{-1}_{pr}(m-1)+ \frac{\hat{\bM}^{-1}_{pr}(m-1)\hat{\tilde{\bm}}_{pr}(m-1)\hat{\tilde{\bm}}_{pr}^\top(m-1)\hat{\bM}^{-1}_{pr}(m-1)}{\hat{\xi}_{pr,m}}  & -\frac{\hat{\bM}^{-1}_{pr}(m-1)\hat{\tilde{\bm}}_{pr}(m-1)}{\hat{\xi}_{pr,m}} \\
-\frac{\hat{\tilde{\bm}}_{pr}^\top(m-1)\hat{\bM}^{-1}_{pr}(m-1)}{\hat{\xi}_{pr,m}} &   \frac{1}{\hat{\xi}_{pr,m}}
\end{pmatrix}\,,
\end{eqnarray}
where $\hat{\xi}_{pr,m}=\hat{s}_{2m,2} - \hat{\tilde{\bm}}_{pr}^\top(m-1)\hat{\bM}_{pr}^{-1}(m-1)\hat{\tilde{\bm}}_{pr}(m-1)$.


\subsection{Case $n<p$}\label{sec:prec-gi}

In this section, we present the results for the three considered generalized inverses: (i) the Moore-Penrose inverse $\bS^{+}_n$, (ii) the ridge inverse $\bS^{-}_n(t)$, and (iii) the Moore-Penrose-ridge inverse $\bS^{\pm}_n(t)$. In the following, we will adopt the notation for the optimal shrinkage intensities $\balpha^{\#}_n(m,t)$, the vector $\bm^{\#}(m,t)$, the matrix $\bM^{\#}(m,t)$, and the loss $L^{\#}_{n;2}(m,t)$ to indicate which generalized inverse is used in the construction of the nonlinear shrinkage estimator. 

The results, when the Moore-Penrose inverse and the ridge inverse are employed, were previously derived in \cite{bodnar2025higher}.  We first summarize these findings in Sections \ref{sec:prec-gi-MP} and \ref{sec:prec-gi-ridge} and then present the corresponding recursive procedures for efficient computation of the shrinkage intensities. Finally, Section \ref{sec:prec-gi-MPr} presents both the bona-fide non-linear shrinkage estimator of the precision matrix in the case of $\bS^{\pm}_n(t)$ and the procedure for the recursive computation of the shrinkage intensities.

\subsubsection{  Bona fide estimation under the Moore-Penrose inverse}\label{sec:prec-gi-MP}
Following Section 2.1 in \cite{bodnar2025higher} the bona fide nonlinear higher-order shrinkage estimator of the precision matrix under the Moore-Penrose inverse is given by 
\begin{eqnarray}\label{eq:BF-prec-MP}
&&\hat{\bPi}_{n;MP}(m)=\hat{\alpha}^+_{0}(m)\bI_p +\sum_{j=1}^m\hat{\alpha}^+_{j}(m)(\bS^+_n)^{j},\nonumber\\
 &&\hat{\balpha}^{+}(m)=(\hat{\alpha}^{+}_{0}(m),\hat{\alpha}^{+}_{1}(m),\ldots, \hat{\alpha}^{+}_{m}(m))^\top=\hat{\bM}^+(m)^{-1} \hat{\bm}^+(m),    
\end{eqnarray}
where \begin{equation}\label{eq:hatm-hatM-MP}
\hat{\bm}^+(m)=
\begin{pmatrix}
\hat{q}_1\\
\hat{s}^{+}_{1,1}\\
\vdots\\
\hat{s}^{+}_{m,1}
\end{pmatrix}
\quad \text{and}\quad
\hat{\bM}^+(m)=\begin{pmatrix}
\hat{q}_2 & \hat{s}^{+}_{1,2}  & \ldots & \hat{s}^{+}_{m,2} \\
\hat{s}^{+}_{1,2}& \hat{s}^{+}_{2,2}  & \ldots & \hat{s}^{+}_{m+1,2} \\
\vdots&\vdots&\ddots&\vdots\\
\hat{s}^{+}_{m,2}& \hat{s}^{+}_{m+1,2} & \ldots & \hat{s}^{+}_{2m,2}
\end{pmatrix},
\end{equation}
with
\begin{eqnarray*}\label{eq:hsj-MP}
    \hat{s}^{+}_{j,l}&=& \sum_{k=1}^j \frac{(-1)^{j+k+1} k!}{j!}\hat{d}^{+}_{k,l}
    B_{j,k}\left(\hat{v}^{(1)},...,\hat{v}^{(j-k+1)}\right),\\
\label{eq:hdj-MP}
\hat{d}^{+}_{k,1}&=&\frac{1}{c_n\hat{v}^{k+1}}-\frac{\hat{h}_{k+1}}{c_n}, 
\hat{d}^+_{0,2}=\frac{1}{\hat{v}}\left(\hat{q}_1-\frac{1}{c_n \hat{v}}\right),~~\hat{d}^{+}_{k,2}=\frac{1}{\hat{v}}(\hat{d}^{+}_{k-1,2}-\hat{d}^{+}_{k,1}), \, k=1,2,\ldots,
\\
\label{hv0-all}
\hat{v}^{(j)}&=& (-1)^{j} j! c_n \frac{1}{p}\text{tr}\left[ (\bS_n^+)^{j+1}\right], \quad \text{with the notation} ~~ \hat{v}=\hat{v}^{(0)}, 
\\\label{hk_j}
\hat{h}_{2}&=&-\frac{1}{\hat{v}^{(1)}}, \,\hat{h}_{j+1}=\frac{\hat{v}^{(j)}+\hat{v}^{(1)}\sum_{k=2}^{j-1} (-1)^{k} k! \hat{h}_{k+1}
 B_{j,k}\left(\hat{v}^{(1)},\ldots,\hat{v}^{(j-k+1)}\right)}{[\hat{v}^{(1)}]^{j+1}(-1)^{j+1} j!}
\,  j=2,3,\ldots, m.
\end{eqnarray*}

 The shrinkage intensities are recursively computed by
\begin{eqnarray}\label{eq:halp_m_recursive_MP}
        \hat{\balpha}^+(m) =
        \begin{pmatrix}
        \hat{\balpha}^+(m-1)-  \hat{\psi}^+\left(\hat{\balpha}^+(m-1)\right)\hat{\bM}^{+}(m-1)^{-1}\hat{\tilde{\bm}}^+(m-1)\\  \hat{\psi}^+ \left(\hat{\balpha}^+(m-1)\right)
                  \end{pmatrix}
    \end{eqnarray}  
with $\hat{\tilde{\bm}}^+(m-1)=\left(\hat{s}^+_{m,2} ,\ldots,\hat{s}^+_{2m-1,2} \right)^\top$ and
\begin{eqnarray}\label{eq:hpsi_m_recursive_MP}
    \hat{\psi}^+ \left(\hat{\balpha}^+(m-1)\right)= \frac{\hat{s}^+_{m,1}- \hat{\tilde{\bm}}^+(m-1)^\top\hat{\balpha}^+(m-1)}{\hat{s}^+_{2m,2} - \hat{\tilde{\bm}}^+(m-1)^\top\hat{\bM}^+(m-1)^{-1}\hat{\tilde{\bm}}^+(m-1)}
\end{eqnarray}
and initial values $\hat{\bm}^+(0)=\hat{q}_1$, $\hat{\tilde{\bm}}^+(0)=\hat{s}^+_{1,2}$, $\hat{\bM}^+(0)=\hat{q}_2$, $ \hat{L}^+_{2}(0)=1-\frac{\hat{q}_1^2}{\hat{q}_2}$, and $\hat{\balpha}^+(0)=\frac{\hat{q}_1}{\hat{q}_2}$. The inverse matrix $\hat{\bM}^+(m)^{-1}$ is computed recursively by
\begin{eqnarray*}
\hat{\bM}^+(m)^{-1} = 
\begin{pmatrix}
\hat{\bM}^{+}(m-1)^{-1}+ \frac{\hat{\bM}^{+}(m-1)^{-1}\hat{\tilde{\bm}}^+(m-1)\hat{\tilde{\bm}}^+(m-1)^\top\hat{\bM}^{+}(m-1)^{-1}}{\hat{\xi}^+_{m}}  & -\frac{\hat{\bM}^{+}(m-1)^{-1}\hat{\tilde{\bm}}^+(m-1)}{\hat{\xi}^+_{m}} \\
-\frac{\hat{\tilde{\bm}}^+(m-1)^\top\hat{\bM}^{+}(m-1)^{-1}}{\hat{\xi}^+_{m}} &   \frac{1}{\hat{\xi}^+_{m}}
\end{pmatrix}\,,
\end{eqnarray*}
where $\hat{\xi}^+_{m}=\hat{s}^+_{2m,2} - \hat{\tilde{\bm}}^+(m-1)^\top\hat{\bM}^{+}(m-1)   	^{-1}\hat{\tilde{\bm}}^+(m-1)$.


\subsubsection{Bona fide estimation under the ridge inverse}\label{sec:prec-gi-ridge}
In the case of the ridge inverse, the bona fide nonlinear high-order shrinkage estimator is derived in \cite{bodnar2025higher}. For any $t>0$ it is expressed as
\begin{equation}\label{eq:BF-prec-r}
\hat{\bPi}_{n;r}(m,t)=\hat{\alpha}^-_{0}(m,t)\bI_p +\sum_{j=1}^m\hat{\alpha}^-_{j}(m,t)(\bS^-_n(t))^{j}, 
\end{equation}
with $\hat{\balpha}^{-}(m,t)=(\hat{\alpha}^{-}_{0}(m,t),\hat{\alpha}^{-}_{1}(m,t),\ldots, \hat{\alpha}^{-}_{m}(m,t))^\top= \hat{\bM}^-(m,t)^{-1} \hat{\bm}^-(m,t)$ where
  \begin{eqnarray*}\label{eq:hatm-hatM-ridge}
\hat{\bm}^-(m,t)&=&
\begin{pmatrix}
\hat{q}_1\\
\hat{s}^-_{1,1}(t)\\
\vdots\\
\hat{s}^-_{m,1}(t)
\end{pmatrix}\, \quad
\hat{\bM}^-(m,t)=\begin{pmatrix}
\hat{q}_2 & \hat{s}^-_{1,2}(t)  & \ldots & \hat{s}^-_{m,2}(t) \\
\hat{s}^-_{1,2}(t)& \hat{s}^-_{2,2}(t)  & \ldots & \hat{s}^-_{m+1,2} (t)\\
\vdots&\vdots&\ddots&\vdots\\
\hat{s}^-_{m,2}(t)&\hat{s}^-_{m+1,2}(t) & \ldots & \hat{s}^-_{2m,2}(t)
\end{pmatrix},\\
\hat{s}^-_{j+1,r}\left(t\right)&=&  
 \sum_{l=1}^j t^{-(j-l)-1} \sum_{k=1}^l \frac{(-1)^{l+k} k!}{l!}\hat{d}_{k,r}(t)B_{l,k}\left(\hat{v}^{(1)}(t),\ldots,\hat{v}^{(l-k+1)}(t)\right)+t^{-j-1} \hat{d}_{0,r}(t), \\
 \hat{d}_{0,1}(t)&=&\frac{1}{c_n\hat{v}(t)}-\frac{t}{c_n},~~\hat{d}_{k,1}(t)=\frac{1}{c_n[\hat{v}(t)]^{k+1}}-\frac{\hat{h}_{k+1}(t)}{c_n}, \quad k=1,2,...,  \\
\hat{d}_{0,2}(t)&=&\frac{1}{\hat{v}(t)}\left(\hat{q}_1-\hat{d}_{0,1}(t)\right),~~\hat{d}_{k,2}(t)=\frac{1}{\hat{v}(t)}(\hat{d}_{k-1,2}(t)-\hat{d}_{k,1}(t)), \quad k=1,2,...,  \\
\label{hvt-all}
\hat{v}^{(j)}(t)&=& (-1)^{j} j! c_n \left(\frac{1}{p}\text{tr}\left[ (\bS_n^{-}(t))^{j+1}\right] -t^{-(j+1)} \frac{c_n-1}{c_n}\right),\\
\label{hk_j-t}
\hat{h}_{2}(t)&=&-\frac{1}{\hat{v}^{(1)}(t)}, \hat{h}_{j+1}(t)=\frac{\hat{v}^{(j)}(t)+\hat{v}^{(1)}(t)\sum_{k=2}^{j-1} (-1)^{k} k! \hat{h}_{k+1}(t)
 B_{j,k}\left(\hat{v}^{(1)}(t),...,\hat{v}^{(j-k+1)}(t)\right)}{[\hat{v}^{(1)}(t)]^{j+1}(-1)^{j+1} j!}
\end{eqnarray*} 
for $j=2,3,\ldots, m$. The optimal values of $t$ and $m$ are obtained by minimizing
  \begin{equation*}\label{th7_hL2-ridge}
\hat{L}_2^{-}(m,t)=1-\hat{\bm}^-(m,t)^\top\hat{\bM}^-(m,t)^{-1} \hat{\bm}^-(m,t).
\end{equation*} 

Finally, we note that $s^-_{j+1,r}\left(t\right)$ can be recursively computed by
\begin{eqnarray}\label{eq:hsj-rec}
\hat{s}^-_{j+1,r}\left(t \right)&=& \frac{1}{t}\hat{s}^-_{j,r}\left(t\right)+\frac{1}{t} \sum_{k=1}^j \frac{(-1)^{j+k} k!}{j!}\hat{d}_{k,r}(t) B_{j,k}\left(\hat{v}^{(1)}(t),\ldots,\hat{v}^{(j-k+1)}(t)\right),\nonumber
\end{eqnarray}
for $j=1,2,\ldots$ with $\hat{s}^-_{1,r}\left(t\right)=t^{-1}\hat{d}_{0,r}\left(t\right)$.

 The shrinkage intensities are recursively computed by
\begin{eqnarray}\label{eq:halp_m_recursive_r}
        \hat{\balpha}^-(m,t) =
        \begin{pmatrix}
        \hat{\balpha}^-(m-1,t)-  \hat{\psi}^-\left(\hat{\balpha}^-(m-1,t)\right)\hat{\bM}^{-}(m-1,t)^{-1}\hat{\tilde{\bm}}^-(m-1,t)\\  \hat{\psi}^- \left(\hat{\balpha}^-(m-1,t)\right)
                  \end{pmatrix}
    \end{eqnarray}  
with $\hat{\tilde{\bm}}^-(m-1,t)=\left(\hat{s}^-_{m,2}(t),\ldots,\hat{s}^-_{2m-1,2}(t) \right)^\top$ and
\begin{eqnarray}\label{eq:hpsi_m_recursive_r}
    \hat{\psi}^- \left(\hat{\balpha}^-(m-1,t)\right)= \frac{\hat{s}^-_{m,1}(t)- \hat{\tilde{\bm}}^-(m-1,t)^\top\hat{\balpha}^-(m-1,t)}{\hat{s}^-_{2m,2}(t) - \hat{\tilde{\bm}}^-(m-1,t)^\top\hat{\bM}^-(m-1,t)^{-1}\hat{\tilde{\bm}}^-(m-1,t)}
\end{eqnarray}
and initial values $\hat{\bm}^-(0,t)=\hat{q}_1$, $\hat{\tilde{\bm}}^-(0,t)=\hat{s}^-_{1,2}(t)$, $\hat{\bM}^-(0,t)=\hat{q}_2$, $ \hat{L}^-_{2}(0,t)=1-\frac{\hat{q}_1^2}{\hat{q}_2}$, and $\hat{\balpha}^-(0,t)=\frac{\hat{q}_1}{\hat{q}_2}$. The inverse matrix $\hat{\bM}^-(m,t)^{-1}$ is computed recursively by
\begin{eqnarray*}
\hat{\bM}^-(m,t)^{-1} = 
\begin{pmatrix}
\hat{\bM}^{-}(m-1,t)^{-1}+ \frac{\hat{\bM}^{-}(m-1,t)^{-1}\hat{\tilde{\bm}}^-(m-1,t)\hat{\tilde{\bm}}^-(m-1,t)^\top\hat{\bM}^{-}(m-1,t)^{-1}}{\hat{\xi}^-_{m}(t)}  & -\frac{\hat{\bM}^{-}(m-1,t)^{-1}\hat{\tilde{\bm}}^-(m-1,t)}{\hat{\xi}^-_{m}(t)} \\
-\frac{\hat{\tilde{\bm}}^-(m-1,t)^\top\hat{\bM}^{-}(m-1,t)^{-1}}{\hat{\xi}^-_{m}(t)} &   \frac{1}{\hat{\xi}^-_{m}(t)}
\end{pmatrix}\,,
\end{eqnarray*}
where $\hat{\xi}^-_{m}(t)=\hat{s}^-_{2m,2}(t) - \hat{\tilde{\bm}}^-(m-1,t)^\top\hat{\bM}^{-}(m-1,t)   	^{-1}\hat{\tilde{\bm}}^-(m-1,t)$.



\subsubsection{  Bona  fide estimation under the Moore-Penrose-ridge inverse}\label{sec:prec-gi-MPr}
Using results of Section \ref{sec:prec-gi-ridge} and Theorem 2.3 in \cite{bodnar2025reviving}, we get the bona fide nonlinear higher-order shrinkage estimator of the precision matrix under the Moore-Penrose-ridge inverse, which for any $t>0$ is expressed as
\begin{equation}\label{eq:BF-prec-MPr}
\hat{\bPi}_{n;MPr}(m,t)=\hat{\alpha}^\pm_{0}(m,t)\bI_p +\sum_{j=1}^m\hat{\alpha}^\pm_{j}(m,t)(\bS^\pm_n(t))^{j},
\end{equation}
where
$\hat{\balpha}^{\pm}(m,t)=(\hat{\alpha}^{\pm}_0(m,t),\hat{\alpha}^{\pm}_{1}(m,t),\ldots, \hat{\alpha}^{\pm}_{m}(m,t))^\top= \hat{\bM}^\pm(m,t)^{-1} \hat{\bm}^\pm(m,t)$ with
  \begin{eqnarray*}\label{eq:hatm-hatM-MPridge}
\hat{\bm}^\pm(m,t)&=&
\begin{pmatrix}
\hat{q}_1\\
\hat{s}^\pm_{1,1}(t)\\
\vdots\\
\hat{s}^\pm_{m,1}(t)
\end{pmatrix}, \quad
\hat{\bM}^\pm(m,t)=\begin{pmatrix}
\hat{q}_2 & \hat{s}^\pm_{1,2}(t)  & \ldots & \hat{s}^\pm_{m,2}(t) \\
\hat{s}^\pm_{1,2}(t)& \hat{s}^\pm_{2,2}(t)  & \ldots & \hat{s}^\pm_{m+1,2} (t)\\
\vdots&\vdots&\ddots&\vdots\\
\hat{s}^\pm_{m,2}(t)&\hat{s}^\pm_{m+1,2}(t) & \ldots & \hat{s}^\pm_{2m,2}(t)
\end{pmatrix},\\
\hat{s}^\pm_{j,r}\left(t\right)&=&\sum\limits_{k=0}^j (-t)^{k}\binom{j}{k} \hat{s}^-_{j+k,r}\left(t\right),
\end{eqnarray*} 
for $j=1,\ldots,2m$ and $r\in\{1,2\}$.

 The shrinkage intensities are recursively computed by
  \begin{eqnarray}\label{eq:halp_m_recursive_MPr}
  \hat{\balpha}^\pm(m,t) =
    \begin{pmatrix}
  \hat{\balpha}^{\pm}(m-1,t)-  \hat{\psi}^\pm\left(\hat{\balpha}^\pm(m-1,t)\right)\hat{\bM}^{\pm}(m-1,t)^{-1}\hat{\tilde{\bm}}^\pm(m-1,t)\\  \hat{\psi}^\pm \left(\hat{\balpha}^\pm(m-1,t)\right)
  \end{pmatrix}
  \end{eqnarray}  
  with $\hat{\tilde{\bm}}^\pm(m-1,t)=\left(\hat{s}^\pm_{m,2}(t),\ldots,\hat{s}^\pm_{2m-1,2}(t) \right)^\top$ and
  \begin{eqnarray}\label{eq:hpsi_m_recursive_MPr}
  \hat{\psi}^\pm \left(\hat{\balpha}^\pm(m-1,t)\right)= \frac{\hat{s}^\pm_{m,1}(t)- \hat{\tilde{\bm}}^\pm(m-1,t)^\top\hat{\balpha}^\pm(m-1,t)}{\hat{s}^\pm_{2m,2}(t) - \hat{\tilde{\bm}}^\pm(m-1,t)^\top\hat{\bM}^\pm(m-1,t)^{-1}\hat{\tilde{\bm}}^\pm(m-1,t)}
  \end{eqnarray}
  and initial values $\hat{\bm}^\pm(0,t)=\hat{q}_1$, $\hat{\tilde{\bm}}^\pm(0,t)=\hat{s}^\pm_{1,2}(t)$, $\hat{\bM}^\pm(0,t)=\hat{q}_2$, $ \hat{L}^\pm_{2}(0,t)=1-\frac{\hat{q}_1^2}{\hat{q}_2}$, and $\hat{\balpha}^\pm(0,t)=\frac{\hat{q}_1}{\hat{q}_2}$. The inverse matrix $\hat{\bM}^\pm(m,t)^{-1}$ is computed recursively by
  {\small
  \begin{eqnarray*}
  \hat{\bM}^\pm(m,t)^{-1} = 
    \begin{pmatrix}
  \hat{\bM}^{\pm}(m-1,t)^{-1}+ \frac{\hat{\bM}^{\pm}(m-1,t)^{-1}\hat{\tilde{\bm}}^\pm(m-1,t)\hat{\tilde{\bm}}^\pm(m-1,t)^\top\hat{\bM}^{\pm}(m-1,t)^{-1}}{\hat{\xi}^\pm_{m}(t)}  & -\frac{\hat{\bM}^{\pm}(m-1,t)^{-1}\hat{\tilde{\bm}}^\pm(m-1,t)}{\hat{\xi}^\pm_{m}(t)} \\
  -\frac{\hat{\tilde{\bm}}^\pm(m-1,t)^\top\hat{\bM}^{\pm}(m-1,t)^{-1}}{\hat{\xi}^\pm_{m}(t)} &   \frac{1}{\hat{\xi}^\pm_{m}(t)}
  \end{pmatrix}\,,
  \end{eqnarray*}
  }
  where $\hat{\xi}^\pm_{m}(t)=\hat{s}^\pm_{2m,2}(t) - \hat{\tilde{\bm}}^\pm(m-1,t)^\top\hat{\bM}^{\pm}(m-1,t)   	^{-1}\hat{\tilde{\bm}}^\pm(m-1,t)$.



\paragraph{Relation to nonlinear precision shrinkage.}
For the loss \eqref{loss-prec}, the finite-sample optimal rotation-equivariant
precision shrinkage intensity associated with the sample eigenvector $\bu_i$ is
\begin{equation}\label{eq:precision-finite-oracle}
 d_{i,\mathrm{pr}}^*=
 \frac{\bu_i^\top\bSigma\bu_i}{\bu_i^\top\bSigma^2\bu_i}
 =\frac{\sum_{j=1}^p\tau_j(\bu_i^\top\bv_j)^2}
 {\sum_{j=1}^p\tau_j^2(\bu_i^\top\bv_j)^2}.
\end{equation}
If sample eigenvalues coincide, a function of $\bS_n$ must assign a
common value to their eigenspace. The corresponding oracle intensity is
the ratio of the sums of the numerator and denominator in
\eqref{eq:precision-finite-oracle} over that eigenspace.

The oracle nonlinear shrinkage formula under \eqref{loss-prec} follows
from the eigenvector-overlap results of
\cite{ledoitpeche2011,ledoit2021shrinkage} and their extensions under
Assumptions \textbf{(A1)}--\textbf{(A2)} in \cite{bodnar2025reviving}.
Using the notation of Section \ref{sec:cov}, for $x>0$ in the continuous
part of the support of $F$, define
\begin{equation}\label{eq:precision-overlap-kernel}
 \theta(x,\tau)=\frac{cx\tau}
 {|\tau[1-c-cx\breve m_F(x)]-x|^2},\qquad
 a_\ell(x)=\int\tau^\ell\theta(x,\tau)\,dH(\tau),\quad\ell=1,2.
\end{equation}
For $c>1$, at the zero-eigenvalue atom put
\begin{equation}\label{eq:precision-null-kernel}
 \theta(0,\tau)=\frac{1}{(1-1/c)(1+\breve m_{\underline F}(0)\tau)},
\end{equation}
where $\breve m_{\underline F}(0)$ is defined by
\eqref{eq:cov-zero-bmf0}, and use the same integral to define
$a_\ell(0)$. The oracle nonlinear shrinkage formula is
\begin{equation}\label{eq:precision-explicit-g}
 g_{\mathrm{pr}}(x)=\frac{a_1(x)}{a_2(x)}
 =\frac{\int\tau\theta(x,\tau)\,dH(\tau)}
 {\int\tau^2\theta(x,\tau)\,dH(\tau)}.
\end{equation}
It is the reciprocal of the limiting inverse-quadratic covariance
shrinker of \cite{ledoit2021shrinkage}. Assumption \textbf{(A1)} implies
$1/\tau_+\le g_{\mathrm{pr}}(x)\le1/\tau_-$.
At $c=1$, the value at zero may be assigned arbitrarily within
these bounds, since $F$ has no atom at zero.

For fixed $t>0$, the ridge transformation $T^-(x)=(x+t)^{-1}$ is
injective, and the oracle nonlinear shrinkage formula in the ridge
spectrum is
\begin{equation}\label{eq:precision-ridge-oracle}
 g^-(y)=g_{\mathrm{pr}}(y^{-1}-t).
\end{equation}
For the ordinary and Moore--Penrose inverses,
$g^\#(y)=g_{\mathrm{pr}}(y^{-1})$ for positive transformed eigenvalues;
for $c>1$, the Moore--Penrose zero-eigenvalue atom has
$g^+(0)=g_{\mathrm{pr}}(0)$.

For the ordinary, Moore--Penrose and ridge inverses,
we use the unified notation
\[
\hat{\bPi}_n^\#(m,t)
=\sum_{j=0}^m
\hat{\alpha}_j^\#(m,t)
\bigl(\bS_n^\#(t)\bigr)^j,
\qquad
\hat{\balpha}^\#(m,t)
=\hat{\bM}^\#(m,t)^{-1}\hat{\bm}^\#(m,t).
\]
This notation represents the bona fide precision
estimators defined in
\eqref{eq:BF-prec}, \eqref{eq:BF-prec-MP}
and \eqref{eq:BF-prec-r}, respectively.
The argument $t$ is omitted for the
unregularized inverses.

\begin{theorem}[Slowly increasing order for precision matrices]
\label{prop:slow-order-precision}
Suppose that Assumptions \textbf{(A1)}--\textbf{(A2)} hold,
$H_n\Rightarrow H$ and $p/n\to c\in(0,\infty)$.
Consider the ridge inverse with fixed $t>0$, the ordinary inverse
when $0<c<1$, or the Moore--Penrose inverse when $c>1$.

Suppose, in addition, that there exist constants
$C,\gamma,B,a>0$ such that
\begin{equation}\label{eq:prec-uniform-bound}
 \sup_{0\le m\le \lfloor a\log n\rfloor}
 e^{-Bm}E_n^\#(m,t)
 \le Cn^{-\gamma}
 \qquad\text{almost surely for all sufficiently large }n,
\end{equation}
where
$E_n^\#(m,t)
:=
\boldsymbol{\Delta}_n^\#(m,t)^\top
\bM_n^\#(m,t)
\boldsymbol{\Delta}_n^\#(m,t)$
with
\[
\boldsymbol{\Delta}_n^\#(m,t)
:=
\hat{\balpha}^\#(m,t)
-\balpha_{g,n}^\#(m,t),
\qquad
\balpha_{g,n}^\#(m,t)
:=
\bM_n^\#(m,t)^{-1}\bm_{g,n}^\#(m,t).
\]

Then, for every deterministic integer sequence
$m_n\to\infty$ with $m_n=o(\log n)$,
\begin{equation}\label{eq:prec-slow-order}
 \frac1p\big\|\hat{\bPi}_n^\#(m_n,t)
 -g^\#(\bS_n^\#(t))\big\|_F^2
 \xrightarrow{a.s.}0,
\end{equation}
where $t$ is omitted for the unregularized inverses.
\end{theorem}

\begin{proof}
The proof follows the same projection and approximation
arguments as Theorem \ref{prop:slow-order}.
We therefore focus on the differences arising from
the precision loss, the estimation of the weighted
Gram matrix and the spectral transformations.

Write $x_i^\#=T^\#(\lambda_i)$ and
$w_i=\bu_i^\top\bSigma^2\bu_i$. Define for $j,k=0,\ldots,m$
{
\[
\bM_n^\#(m,t)=\frac1p\sum_{i=1}^p(x_i^\#)^{j+k}w_i,
~
\bm_n^\#(m,t)=\frac1p\sum_{i=1}^p(x_i^\#)^j\bu_i^\top\bSigma\bu_i,
~
\bm_{g,n}^\#(m,t)=\frac1p\sum_{i=1}^p(x_i^\#)^jg^\#(x_i^\#)w_i.
\]
}
Here $\bM_n^\#(m,t)$ is the population-weighted
Gram matrix $\bM^\#(m,t)$ from
\eqref{eq:Mmt-iSn}, whereas its bona fide
estimator is denoted by $\hat{\bM}^\#(m,t)$.

The essential distinction from covariance estimation
is that both $\bM_n^\#(m,t)$ and
$\bm_n^\#(m,t)$ involve the unknown population
covariance matrix. Their consistent estimators enter
the bona fide coefficient vector through
\[
\hat{\balpha}^\#(m,t)
=\hat{\bM}^\#(m,t)^{-1}\hat{\bm}^\#(m,t).
\]

For every fixed $m$, the established consistency
results for these moment estimators give (see, \cite{bodnar2025higher})
\[
\hat{\bM}^\#(m,t)-\bM_n^\#(m,t)
\xrightarrow{a.s.}\bzero,
\qquad
\hat{\bm}^\#(m,t)-\bm_n^\#(m,t)
\xrightarrow{a.s.}\bzero.
\]
Furthermore, the weighted spectral convergence
results imply
\[
\bm_n^\#(m,t)-\bm_{g,n}^\#(m,t)
\xrightarrow{a.s.}\bzero.
\]
Indeed, for each fixed $j$, the two quantities
\[
\frac1p\sum_{i=1}^p
(x_i^\#)^j\bu_i^\top\bSigma\bu_i
\quad\text{and}\quad
\frac1p\sum_{i=1}^p
(x_i^\#)^jg^\#(x_i^\#)
\bu_i^\top\bSigma^2\bu_i
\]
have the same limiting weighted spectral integral.

This identification holds for the three inverses
considered here. The ordinary and ridge
transformations are injective on their relevant
spectral supports. The Moore--Penrose
transformation is injective on the positive
spectrum, with its zero-eigenvalue atom
treated separately. Consequently, the limiting
precision oracle formula satisfies
\[
d\nu_1^\#(x)=g^\#(x)\,d\nu_2^\#(x),
\]
where $\nu_\ell^\#$ denotes the limiting
transformed spectral measure weighted by
$\bSigma^\ell$, $\ell=1,2$.

For fixed $m$, the population-weighted Gram
matrix converges almost surely to
\[
\bM^\#(m,t)
=\left(\int x^{j+k}\,d\nu_2^\#(x)
\right)_{j,k=0}^m.
\]
This matrix is positive definite by arguments similar to those in Theorem \ref{prop:slow-order},
and the
preceding moment convergences imply
\[
\hat{\balpha}^\#(m,t)
-\balpha_{g,n}^\#(m,t)
\xrightarrow{a.s.}\bzero,
\]
where
$
\balpha_{g,n}^\#(m,t)
=\bM_n^\#(m,t)^{-1}\bm_{g,n}^\#(m,t).
$
Let $\mathcal P_m$ denote the polynomials of
degree at most $m$, and define
\[
P_{g,n,m}^\#(x)
=\sum_{j=0}^m
\{\balpha_{g,n}^\#(m,t)\}_{j+1}x^j.
\]
Unlike the covariance case, the appropriate
inner product on symmetric matrices is
\[
\langle\bA,\bB\rangle_{\bSigma}
=\frac1p\tr(\bA\bSigma^2\bB).
\]

As in Theorem \ref{prop:slow-order},
the definition of $\balpha_{g,n}^\#(m,t)$
gives the exact normal equations
\[
\frac1p\tr\left[
(\bS_n^\#(t))^k\bSigma^2
\{g^\#(\bS_n^\#(t))
-P_{g,n,m}^\#(\bS_n^\#(t))\}
\right]=0,
\quad k=0,\ldots,m.
\]
Thus $P_{g,n,m}^\#(\bS_n^\#(t))$ is the
orthogonal projection of
$g^\#(\bS_n^\#(t))$ onto the corresponding
polynomial subspace under
$\langle\cdot,\cdot\rangle_{\bSigma}$.

Applying the Pythagorean identity exactly
as in the covariance proof gives
\begin{equation}\label{eq:precision-error-decomposition}
\begin{aligned}
&\underbrace{
\frac1p\|
[\hat{\bPi}_n^\#(m,t)
-g^\#(\bS_n^\#(t))]\bSigma
\|_F^2
}_{D_n^\#(m,t)}\\
&=
\underbrace{
\min_{P_m\in\mathcal P_m}
\frac1p\sum_{i=1}^p
w_i[P_m(x_i^\#)-g^\#(x_i^\#)]^2
}_{A_n^\#(m,t)}
+
\underbrace{
\boldsymbol{\Delta}_n^\#(m,t)^\top
\bM_n^\#(m,t)
\boldsymbol{\Delta}_n^\#(m,t)
}_{E_n^\#(m,t)},
\end{aligned}
\end{equation}
where $\boldsymbol{\Delta}_n^\#(m,t)$ is as defined
in the statement of the theorem.
Here the estimation term differs from its
covariance counterpart: it involves the
population-weighted Gram matrix and accounts
for estimation errors in both the moment
vector and the Gram matrix.

For every fixed $m$, the coefficient
convergence established above and the
convergence of $\bM_n^\#(m,t)$ imply
$E_n^\#(m,t)\xrightarrow{a.s.}0.
$
Likewise, weighted spectral convergence and
the same quadratic minimization argument
used in Theorem \ref{prop:slow-order} yield
\[
A_n^\#(m,t)\xrightarrow{a.s.}
\delta_{m,\#}^2,
\]
where
$
\delta_{m,\#}^2
=\min_{P_m\in\mathcal P_m}
\int[P_m(x)-g^\#(x)]^2\,d\nu_2^\#(x).
$

In the stated regimes, $\nu_2^\#$ is a
finite measure with compact support.
Indeed, the ordinary and Moore--Penrose
inverses are considered only when their
positive sample spectra are asymptotically
bounded away from zero, while the ridge
transformation is bounded for every fixed
$t>0$. Moreover, Assumption \textbf{(A1)}
implies
\[
\frac1{\tau_+}\leq g^\#(x)
\leq\frac1{\tau_-}
\qquad \text{almost everywhere}.
\]
Thus $g^\#\in L^2(\nu_2^\#)$.
By density of continuous functions in
$L^2(\nu_2^\#)$ and the Weierstrass
approximation theorem, polynomials are
dense in this space. Consequently,
\[
\delta_{m,\#}^2\longrightarrow0
\qquad(m\to\infty).
\]

We have therefore established, for every
fixed $m$,
\[
D_n^\#(m,t)\xrightarrow{a.s.}\delta_{m,\#}^2,
\qquad
\delta_{m,\#}^2\longrightarrow0.
\]

Now let $m_n\to\infty$ be any deterministic integer
sequence such that $m_n=o(\log n)$. Since
$m_n/\log n\to0$, we have
$m_n\leq a\log n$ for all sufficiently large $n$.
Moreover, by the definition of $E_n^\#(m,t)$ and
\eqref{eq:prec-uniform-bound}, both
$\hat{\bM}^\#(m,t)$ and $\bM_n^\#(m,t)$ are
nonsingular for every integer
$0\leq m\leq\lfloor a\log n\rfloor$ for all
sufficiently large $n$, almost surely. Hence
\eqref{eq:precision-error-decomposition} applies
at $m=m_n$.
By \eqref{eq:prec-uniform-bound},
\[
\begin{aligned}
0\leq E_n^\#(m_n,t)
&\leq Cn^{-\gamma}e^{Bm_n}=\exp\{\log C-\gamma\log n+Bm_n\}
\xrightarrow{a.s.}0,
\end{aligned}
\]
because $Bm_n=o(\log n)$.

It remains to control the approximation term
$A_n^\#(m_n,t)$. 
For every fixed integer $k\geq0$, we have
$m_n\geq k$ for all sufficiently large $n$.
Since $\mathcal P_k\subseteq\mathcal P_{m_n}$,
\[
0\leq A_n^\#(m_n,t)\leq A_n^\#(k,t)
\]
for all sufficiently large $n$. Therefore,
\[
0\leq
\limsup_{n\to\infty}A_n^\#(m_n,t)
\leq\delta_{k,\#}^2.
\]
Since this holds for every $k\in\mathbb N_0$ and
$\delta_{k,\#}^2\to0$, it follows that
$A_n^\#(m_n,t)\xrightarrow{a.s.}0.$
Consequently, by
\eqref{eq:precision-error-decomposition},
$D_n^\#(m_n,t)
=A_n^\#(m_n,t)+E_n^\#(m_n,t)
\xrightarrow{a.s.}0.$
Finally, Assumption \textbf{(A1)} implies
for every matrix $\bB$,
\[
\|\bB\|_F
=\|(\bB\bSigma)\bSigma^{-1}\|_F
\leq\tau_-^{-1}\|\bB\bSigma\|_F.
\]
Taking
$\bB=\hat{\bPi}_n^\#(m_n,t)
-g^\#(\bS_n^\#(t))$, we obtain
$
\frac1p\|
\hat{\bPi}_n^\#(m_n,t)
-g^\#(\bS_n^\#(t))
\|_F^2\leq\tau_-^{-2}
D_n^\#(m_n,t)
\xrightarrow{a.s.}0,
$
which proves \eqref{eq:prec-slow-order}.
\end{proof}

\begin{remark}[Moore--Penrose--ridge inverse]
The Moore--Penrose--ridge inverse is not covered by
Theorem \ref{prop:slow-order-precision}.
Its spectral transformation
$T^\pm(x)=x/(x+t)^2$ is generally non-injective,
since $T^\pm(x_1)=T^\pm(x_2)$ for distinct positive
$x_1,x_2$ whenever $x_1x_2=t^2$.
Although this non-injectivity doesn't need to lead to coincident
transformed eigenvalues at finite sample sizes, it becomes
relevant in the large-dimensional limit, where different
parts of the sample spectrum may be mapped to the same
transformed spectral values.
Consequently, the corresponding oracle nonlinear shrinkage
formula cannot, in general, be obtained by a direct
transformation of $g_{\mathrm{pr}}$.
Its identification requires a separate analysis of the
limiting weighted spectral distributions under the
non-injective transformation.
An extension of Theorem \ref{prop:slow-order-precision}
to the Moore--Penrose--ridge inverse is therefore left
for future work.
\end{remark}

\noindent\emph{Motivation for the additional assumption.}
The uniform bound \eqref{eq:prec-uniform-bound} controls the
coefficient-estimation error as the polynomial order increases.
In contrast to the covariance case, the precision coefficients
depend on an estimated weighted Gram matrix,
$\hat{\balpha}^\#(m,t)
=
\hat{\bM}^\#(m,t)^{-1}\hat{\bm}^\#(m,t),$
whereas the corresponding empirical oracle coefficients involve
$\bM_n^\#(m,t)^{-1}$. Hence estimation errors in both the moment
vector and the weighted Gram matrix may be amplified when these
matrices become ill-conditioned at higher polynomial orders.
The bound \eqref{eq:prec-uniform-bound} allows the resulting
coefficient-estimation error $E_n^\#(m,t)$ to grow exponentially
with $m$, at a rate no faster than $e^{Bm}$, while the factor
$n^{-\gamma}$ ensures that this error still vanishes for every
sequence $m_n=o(\log n)$. 



\section{Summary}\label{sec:sum}

We developed a unified framework for higher-order nonlinear
shrinkage estimation of large-dimensional covariance and
precision matrices. The proposed polynomial estimators minimize
the corresponding quadratic losses, with optimal coefficients
computed recursively through Schur complements. Fully data-driven
estimators are constructed using consistent high-dimen\-sional
moment estimators based on partial exponential Bell polynomials.
For precision estimation, the framework accommodates ordinary,
Moore--Penrose, ridge and Moore--Penrose--ridge inverses.

We established that suitably slowly increasing polynomial
orders yield convergence to the corresponding oracle nonlinear
shrinkage formulas. These results hold for covariance estimation
and for precision estimation using ordinary, Moore--Penrose
and ridge inverses in their respective admissible regimes.
Extending the convergence theory to the Moore--Penrose--ridge
construction remains an open problem due to its non-injective
spectral transformation.

The simulations in Appendix~\ref{sec:sim} indicate that
low polynomial orders capture most of the finite-sample
improvements. The proposed covariance estimators perform
competitively with established nonlinear shrinkage methods,
while direct higher-order precision estimation offers
substantial advantages over inverting covariance shrinkage
estimators in the considered settings. Future research may
address data-driven selection of polynomial orders and
regularization parameters, numerical stability at higher
orders and the remaining theoretical questions for the
Moore--Penrose--ridge construction.

\section*{Acknowledgement}
Taras Bodnar was partly supported by the Swedish Research Council (VR) via the grant 2025-04704 {\it ''Reviving generalized inverses: High-dimensional statistical analysis with insufficient data''}.

\clearpage
\appendix
\numberwithin{equation}{section}
\setcounter{equation}{0}
\renewcommand{\thefigure}{\thesection.\arabic{figure}}
\renewcommand{\theHfigure}{app.\Alph{section}.\arabic{figure}}
\setcounter{figure}{0}
\section{Finite-sample performance}\label{sec:sim}
We examine the finite-sample performance of the proposed higher-order
covariance and precision matrix estimators and compare them with established
nonlinear shrinkage procedures. In particular, we assess the extent to which
low-degree polynomial estimators approach the corresponding finite-sample
rotation-equivariant oracles and whether their loss-based construction offers
an advantage over the widely used estimators of Ledoit and Wolf. The numerical
study covers the nonsingular regime $p<n$, the transition $p\approx n$ and the
singular regime $p>n$. We first examine the dependence on polynomial order
and subsequently use the same order in comparisons across dimensional ratios.

\paragraph{Computational workflow.}
Figure~\ref{fig:simplified_flowchart} summarizes the computational steps of the
higher-order shrinkage estimators, including the recursive update of
the inverse moment matrix.

\tikzstyle{block} = [
    rectangle, draw=black, text=black, align=center
]
\tikzstyle{arr} = [-stealth, draw=black]

\begin{figure}[H]
\color{black}
\centering
\resizebox{0.98\linewidth}{!}{%
\begin{tikzpicture}[node distance=0.8cm]

\node[block] (dataset) {Dataset $\bY_n$};

\node[block, below=of dataset] (covS)
    {Sample covariance matrix $\bS_n$};

\node[block, text width=6.1cm, font=\small,
      below=of covS] (comptS)
    {Computation of the appropriate $\widehat s_{i,j}$
     for covariance or precision estimation};

\node[block, below=of comptS, xshift=5cm] (compt_hm)
    {Compute $\hat\bm$};

\node[block, below=of comptS, xshift=-2cm] (init_invM)
    {Initialize $\hat\bM(0)^{-1}\leftarrow1/\hat M_{00}$};

\node[block, below=of init_invM] (compt_corrterm)
    {Compute cross-moment vector};

\node[block, left=of compt_corrterm] (compt_xi)
    {Compute Schur complement $\xi_{n,m}$};

\node[block, below=of compt_corrterm] (update_invM)
    {Update $\hat\bM^{-1}$ by the Schur-complement formula};

\node[below=of update_invM] (incr_m) {};

\node[block, below=of incr_m] (compute_alpha)
    {Compute $\hat\balpha\leftarrow\hat\bM^{-1}\hat\bm$};

\path[draw, arr] (dataset) -- (covS);
\path[draw, arr] (covS) -- (comptS);
\path[draw, arr] (comptS) -- (init_invM);
\path[draw, arr] (comptS.184) -- (compt_xi);
\path[draw, arr] (init_invM) -- (compt_xi);
\path[draw, arr] (init_invM) -- (compt_corrterm);
\path[draw, arr] (compt_xi) -- (update_invM);
\path[draw, arr] (compt_corrterm) -- (update_invM);
\path[draw, arr] (update_invM) -- (compute_alpha);

\node[right=of incr_m.center, xshift=4cm] (empty_1) {};
\node[right=of compt_corrterm.center, xshift=4cm] (empty_2) {};

\path[draw, arr, thick]
    (incr_m.center) -- (empty_1.center)
    node[pos=0.6, below]
    {if $m<m_{target}$, $m\leftarrow m+1$}
    -- (empty_2.center) -- (compt_corrterm.east);

\path[draw, arr] (comptS.320) -- (compt_hm);

\node[right=of compute_alpha.center, xshift=6.1cm]
    (empty_3) {};

\path[draw, arr] (compt_hm.south) -- (empty_3.center)
    -- (compute_alpha.east);

\end{tikzpicture}%
}
\caption{\textnormal{Simplified flowchart of the iterative
higher-order estimation procedure.}}
\label{fig:simplified_flowchart}
\end{figure}
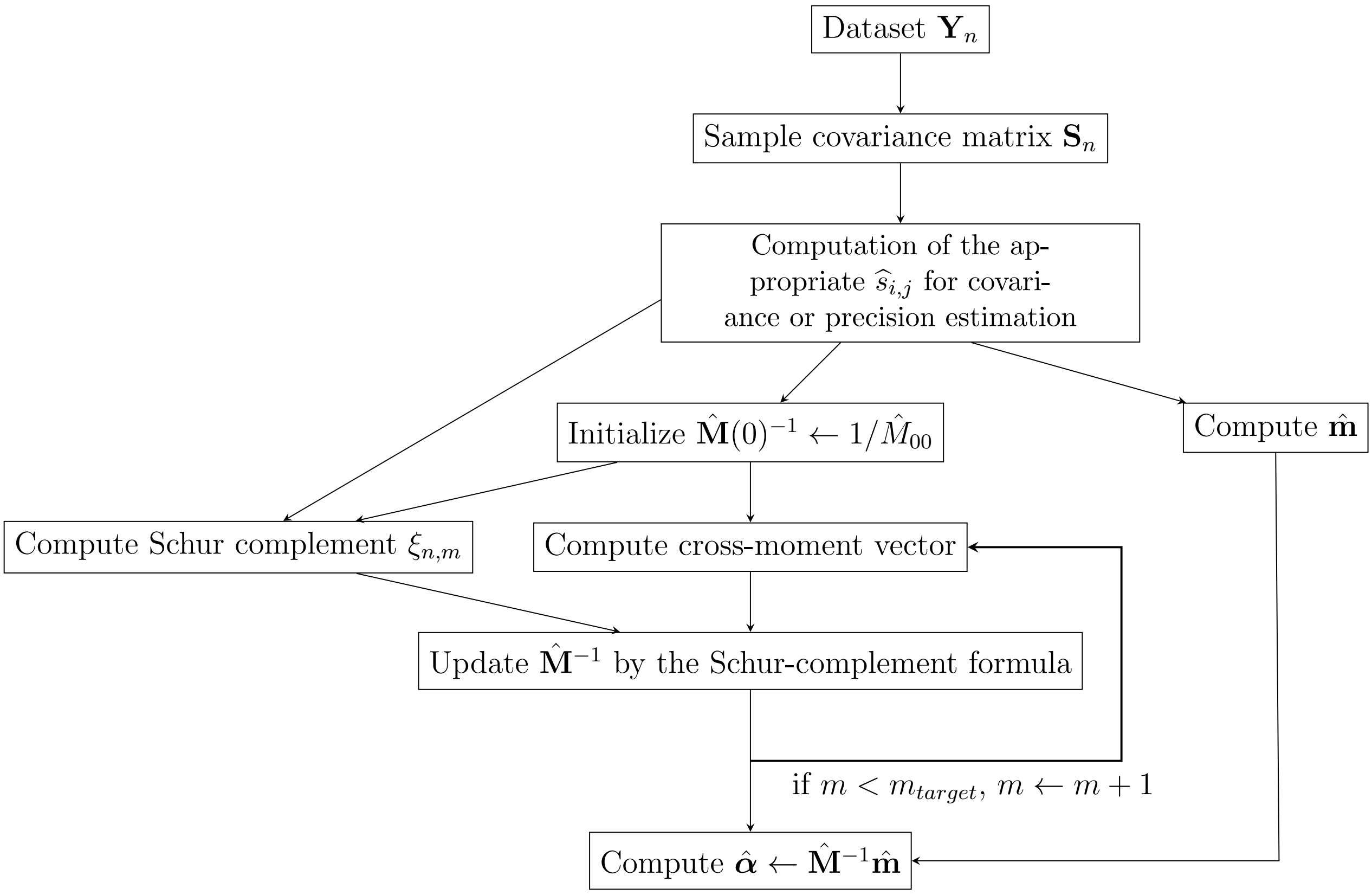

\subsection{Simulation design and competing estimators}
\label{sec:sim-benchmark}

The observations have mean zero and covariance matrix
$\bSigma=\bV\operatorname{diag}(\tau_1,\ldots,\tau_p)\bV^\top$,
where $\bV$ is a randomly generated orthogonal matrix (Haar distributed). The
population spectrum consists of $\lfloor0.2p\rfloor$ eigenvalues
of size $1$, $\lfloor0.4p\rfloor$ of size $3$ and the remaining
eigenvalues of size $10$. The entries of the standardized data
matrix are either independent standard normal random variables or
independent Student $t$ random variables with five degrees of freedom,
rescaled by $\sqrt{3/5}$ to obtain unit variance. Hence the two
designs have the same covariance matrix but different tail behavior.

We take $n=100$ and
\[
 c_n=\frac pn\in\{0.1,0.2,0.5,0.8,1,1.1,1.5,2,5,8,10\},
\]
so that $p$ ranges from $10$ to $1000$. The performance measures are the normalized losses
\[
 L_{\mathrm{cov}}(\hat\bSigma)=\frac1p\|\hat\bSigma-\bSigma\|_F^2,
 \qquad
 L_{\mathrm{pr}}(\hat\bPi)=\frac1p\|\hat\bPi\bSigma-\bI_p\|_F^2.
\]
We summarize the results by the median loss over 100 independent replications, with smaller
values indicating better performance. The median is especially informative
near $c_n=1$, where some unregularized precision estimators can yield
exceptionally large losses.

\paragraph{Covariance estimators.}
For reference, write
$\bS_n=\bU\operatorname{diag}(\lambda_1,\ldots,\lambda_p)\bU^\top$.
The proposed bona fide polynomial estimator of order $m$ is
$\bS_{n;HOS}(m)=\sum_{j=0}^m\hat\alpha_j(m)\bS_n^j$;
its oracle polynomial counterpart uses the coefficients minimizing
$L_{\mathrm{cov}}$ for the realized sample eigenvectors.
We compare these estimators with the sample covariance matrix $\bS_n$,
the finite-sample rotation-equivariant covariance oracle
\cite{ledoitpeche2011,lw12,ledoit2021shrinkage},
\begin{equation}\label{or1_sh_cov_mat}
 \hat\bSigma_{\mathrm{NLoracle}}
 =\sum_{i=1}^p d_i^{\mathrm{or}}\bu_i\bu_i^\top,
 \qquad d_i^{\mathrm{or}}=\bu_i^\top\bSigma\bu_i,
\end{equation}
QIS of \cite{lwQIS2020} and analytical nonlinear shrinkage of
\cite{lw20}. The oracle is infeasible because its intensities depend on $\bSigma$.
It supplies the finite-sample lower benchmark for rotation-equivariant
covariance estimation under Frobenius loss.

Both Ledoit--Wolf competitors preserve the sample eigenvectors and
replace the sample eigenvalues by positive, data-driven shrinkage
intensities:
\begin{equation}\label{eq:sim-LW-cov}
 \hat\bSigma_{\mathrm{QIS}}
 =\sum_{i=1}^p\hat d_i^{\mathrm{QIS}}\bu_i\bu_i^\top,
 \qquad
 \hat\bSigma_{\mathrm{ANL}}
 =\sum_{i=1}^p\hat d_i^{\mathrm{ANL}}\bu_i\bu_i^\top.
\end{equation}
The analytical nonlinear shrinkage intensities are obtained by
substituting a nonparametric estimate of the boundary Stieltjes
transform into the oracle nonlinear shrinkage formula:
\begin{equation}\label{eq:sim-ANL-formula}
 \hat d_i^{\mathrm{ANL}}=
 \begin{cases}
 \displaystyle\frac{\lambda_i}
 {|1-\bar c_n-\bar c_n\lambda_i\widehat{\breve m}_F(\lambda_i)|^2},
 &\lambda_i>0,\\[6pt]
 \displaystyle\frac{1}
 {(\bar c_n-1)\widehat{\breve m}_{\underline F}(0)},
 &\lambda_i=0,\quad\bar c_n>1,
 \end{cases}
\end{equation}
where $\bar c_n=p/(n-1)$ is the degrees-of-freedom-adjusted ratio
for centered observations. The density and its Hilbert transform are
estimated analytically by the kernel procedure of \cite{lw20}; this
is the practical \texttt{analyticalNL} estimator, not the oracle
formula evaluated at population quantities.

For completeness, QIS applies a quadratic correction to the
\emph{inverse} nonzero sample eigenvalues. Let
$r=\min(p,n-1)$ and $v_i=1/\lambda_{+,i}$,
$i=1,\ldots,r$, where the $\lambda_{+,i}$ are the positive sample
eigenvalues, and set
\[
 h_n=\min(\bar c_n^2,\bar c_n^{-2})^{0.35}p^{-0.35},\qquad
 \hat\theta_i=\frac1r\sum_{j=1}^r
 \frac{v_j(v_j-v_i)}{(v_j-v_i)^2+h_n^2v_j^2},\qquad
 \hat{\mathcal H}_i=\frac1r\sum_{j=1}^r
 \frac{h_nv_j^2}{(v_j-v_i)^2+h_n^2v_j^2}.
\]
Writing $\hat A_i^2=\hat\theta_i^2+\hat{\mathcal H}_i^2$,
the preliminary QIS intensities for positive sample eigenvalues are
\begin{equation}\label{eq:sim-QIS-formula}
 \delta_i^{\mathrm{QIS}}=
 \begin{cases}
 \displaystyle\frac{1}{v_i[(1-\bar c_n)^2
 +2\bar c_n(1-\bar c_n)\hat\theta_i
 +\bar c_n^2\hat A_i^2]},&p\le n-1,\\[6pt]
 \displaystyle\frac{1}{v_i\hat A_i^2},&p>n-1.
 \end{cases}
\end{equation}
When $p>n-1$, the $p-r$ zero sample eigenvalues are assigned
$\delta_0^{\mathrm{QIS}}=
[(\bar c_n-1)r^{-1}\sum_{j=1}^rv_j]^{-1}$.
The intensities are finally rescaled to preserve the sample trace,
$\hat d_i^{\mathrm{QIS}}=
\delta_i^{\mathrm{QIS}}\tr(\bS_n)/\sum_{j=1}^p\delta_j^{\mathrm{QIS}}$,
with $\delta_0^{\mathrm{QIS}}$ repeated at the zero eigenvalues.
These expressions summarize the construction in \cite{lwQIS2020};
the reported experiments use the corresponding implementations in
the \texttt{UniversalShrink} package of \cite{UniversalShrink}.

\paragraph{Precision estimators.}
The polynomial precision estimators have the form
$\hat\bPi_n^\#(m,t)=\sum_{j=0}^m\hat\alpha_j^\#(m,t)
(\bS_n^\#(t))^j$, with three generating matrices,
\begin{equation}\label{eq:sim-prec-transforms}
 \bS_n^+=\sum_{\lambda_i>0}\lambda_i^{-1}\bu_i\bu_i^\top,
 \qquad
 \bS_n^-(t)=(\bS_n+t\bI_p)^{-1},
 \qquad
 \bS_n^\pm(t)=(\bS_n+t\bI_p)^{-1}\bS_n(\bS_n+t\bI_p)^{-1}.
\end{equation}
They are denoted \texttt{High\_MP}, \texttt{High\_Ridge}
and \texttt{High\_MPR} in the dimension-ratio figures.
For each construction, we also consider an oracle polynomial estimator,
whose coefficients minimize $L_{\mathrm{pr}}$ within the corresponding
polynomial family. Unlike the bona fide coefficients, these oracle
coefficients depend on the population covariance matrix.

The benchmarks are the unregularized Moore--Penrose inverse, the
finite-sample rotation-equivariant precision oracle and the inverses
of the QIS and analytical nonlinear covariance estimators:
\begin{equation}\label{eq:sim-prec-benchmarks}
\begin{aligned}
\hat\bPi_{\mathrm{MP}}&=\bS_n^+,\qquad
\hat\bPi_{\mathrm{NLoracle}}
=\sum_{i=1}^p
\frac{\bu_i^\top\bSigma\bu_i}
{\bu_i^\top\bSigma^2\bu_i}
\bu_i\bu_i^\top,\\
\hat\bPi_{\mathrm{invQIS}}&=\hat\bSigma_{\mathrm{QIS}}^{-1},
\qquad
\hat\bPi_{\mathrm{invANL}}
=\hat\bSigma_{\mathrm{ANL}}^{-1}.
\end{aligned}
\end{equation}
The estimator $\hat\bPi_{\mathrm{NLoracle}}$ is precisely the
finite-sample oracle minimizing \eqref{loss-prec} over rotation-equivariant
estimators, with the intensities in \eqref{eq:precision-finite-oracle}.
It is infeasible because it depends on $\bSigma$ and provides the appropriate
lower benchmark for precision loss. In contrast, $\hat\bPi_{\mathrm{invQIS}}$
and $\hat\bPi_{\mathrm{invANL}}$ are bona fide procedures obtained by
inverting the corresponding Ledoit--Wolf covariance estimators. Those
inverted estimators are useful, well-established benchmarks, although their
covariance shrinkage intensities are not selected by directly minimizing
$L_{\mathrm{pr}}$.

\subsection{Results of the simulation study}\label{sec:sim-res}

\paragraph{Selection of the polynomial order.}
We first examine how the losses depend on the polynomial degree. This
separates the improvement obtained by enlarging the polynomial space from
the additional error caused by estimating its coefficients. For every
realization, the loss of an oracle polynomial estimator is nonincreasing
in $m$, because the underlying polynomial spaces are nested. The loss
of the bona fide estimator doesn't need to be monotone.

\begin{figure}[H]
 \centering
 \includegraphics[width=0.93\linewidth]{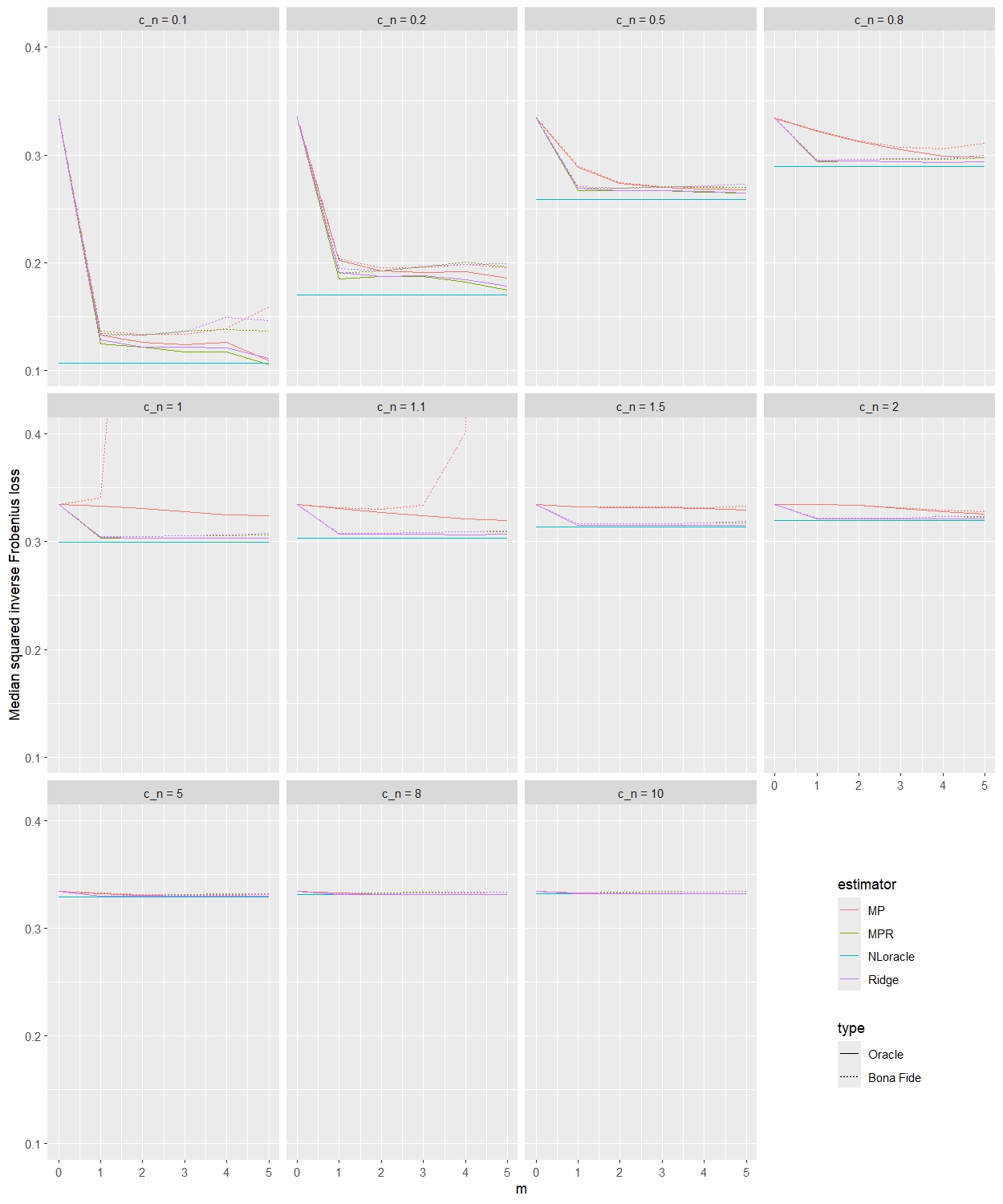}
 \caption{Median normalized precision loss against polynomial
 order $m$ under Gaussian innovations for the Moore--Penrose, ridge and
 Moore--Penrose--ridge constructions. Solid and dotted lines represent
 oracle and bona fide polynomial coefficients, respectively. The
 \texttt{NLoracle} reference is the finite-sample precision-loss oracle.}
 \label{fig:Median_inv_Frob2_loss_prec_m}
\end{figure}

Figure~\ref{fig:Median_inv_Frob2_loss_prec_m} displays the precision loss
for polynomial orders $m=0,\ldots,5$ and all eleven dimensional ratios
under Gaussian innovations. Solid lines correspond to oracle polynomial
coefficients and dotted lines to their bona fide counterparts. The horizontal
\texttt{NLoracle} line in each panel represents the finite-sample
rotation-equivariant precision oracle in \eqref{eq:sim-prec-benchmarks}; it
is not an inverse covariance oracle.
For $c_n=0.1$ and $0.2$, the improvement between the constant and
linear polynomials is particularly large. A quadratic polynomial produces
a further, generally smaller reduction, while gains at subsequent orders
are limited and need not carry over to the bona fide estimators. At
$c_n=0.5$ and $0.8$, the regularized losses stabilize even sooner. These
panels show that most of the useful approximation is achieved by the
first one or two nonconstant polynomial terms. The differences between
oracle and bona fide polynomial curves become more visible at the larger
orders, reflecting the cost of estimating additional moments and potential numerical instabilities for larger values of $m$.

The vicinity of $c_n=1$ reveals an important distinction among the
inverse constructions. The bona fide Moore--Penrose polynomial estimator
can deteriorate sharply as $m$ increases, most visibly in the panels
$c_n=1$ and $1.1$, whereas its oracle polynomial counterpart remains
nonincreasing. The instability is therefore associated with estimation
and conditioning rather than a lack of approximation flexibility.
In contrast, the ridge and Moore--Penrose--ridge constructions have
much more stable bona fide curves. In the strongly singular cases
$c_n=5,8$ and $10$, all the curves are almost flat after the first
one or two orders; increasing $m$ offers little additional improvement
at the displayed accuracy. The comparison with the finite-sample precision oracle also indicates
how much room remains for further improvement beyond the polynomial
approximations.

\begin{figure}[H]
 \centering
 \includegraphics[width=\linewidth]{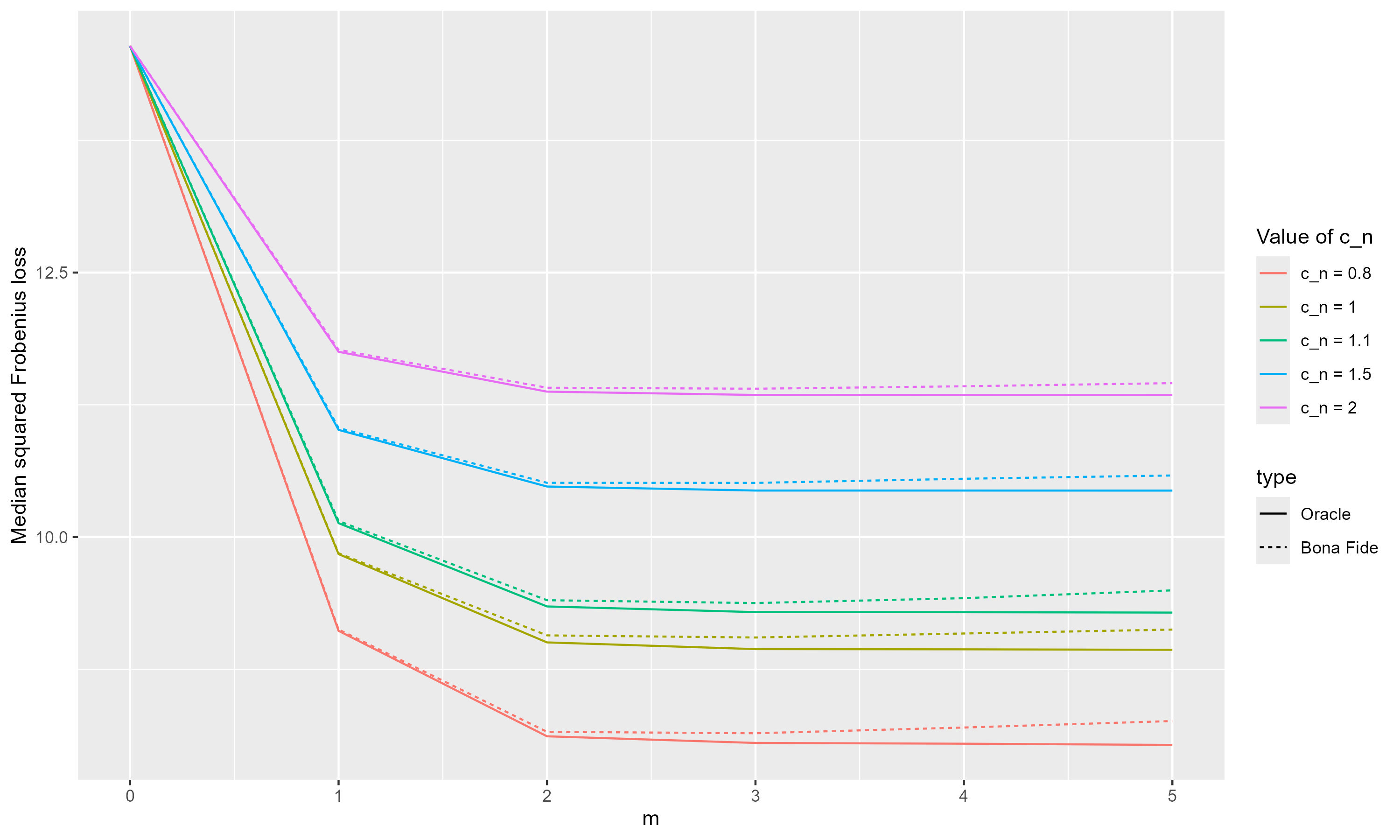}
 \caption{Median normalized covariance Frobenius loss as a
 function of polynomial order $m$ under Gaussian innovations. Solid
 and dotted lines indicate oracle and bona fide coefficients for each
 displayed dimensional ratio.}
 \label{fig:Median_Frob2_loss_cov_m}
\end{figure}

The covariance results in Figure~\ref{fig:Median_Frob2_loss_cov_m}
reinforce this conclusion. The figure compares oracle and bona fide
polynomial estimators for the ratios $c_n=0.8,1,1.1,1.5$ and $2$.
Moving from a constant to a linear polynomial yields a substantial
reduction in covariance loss throughout the displayed range. The quadratic
term produces another visible improvement, but the curves are nearly
horizontal thereafter. This plateau is apparent both below and above the
singularity threshold. In some panels the loss of the bona fide estimator
increases slightly at higher orders, despite the nonincreasing oracle
polynomial loss. Thus, the limited benefit of further polynomial terms
is accompanied by a potential increase in moment-estimation error and potential numerical issues.

Taken together, the two order experiments indicate that $m=2$ captures
most of the observed finite-sample improvement in this design. Although
$m=1$ is already close to the best observed performance for several
regularized precision estimators, a quadratic polynomial provides a
simple common specification for both covariance and precision estimation.
We therefore fix $m=2$ in the remaining comparisons with established
shrinkage estimators, rather than selecting a different order for each
ratio or innovation distribution. This is a parsimonious choice motivated
by the order plots, not a claim that the quadratic order is uniformly
optimal.

\begin{figure}[H]
 \centering
 \includegraphics[width=0.82\linewidth]{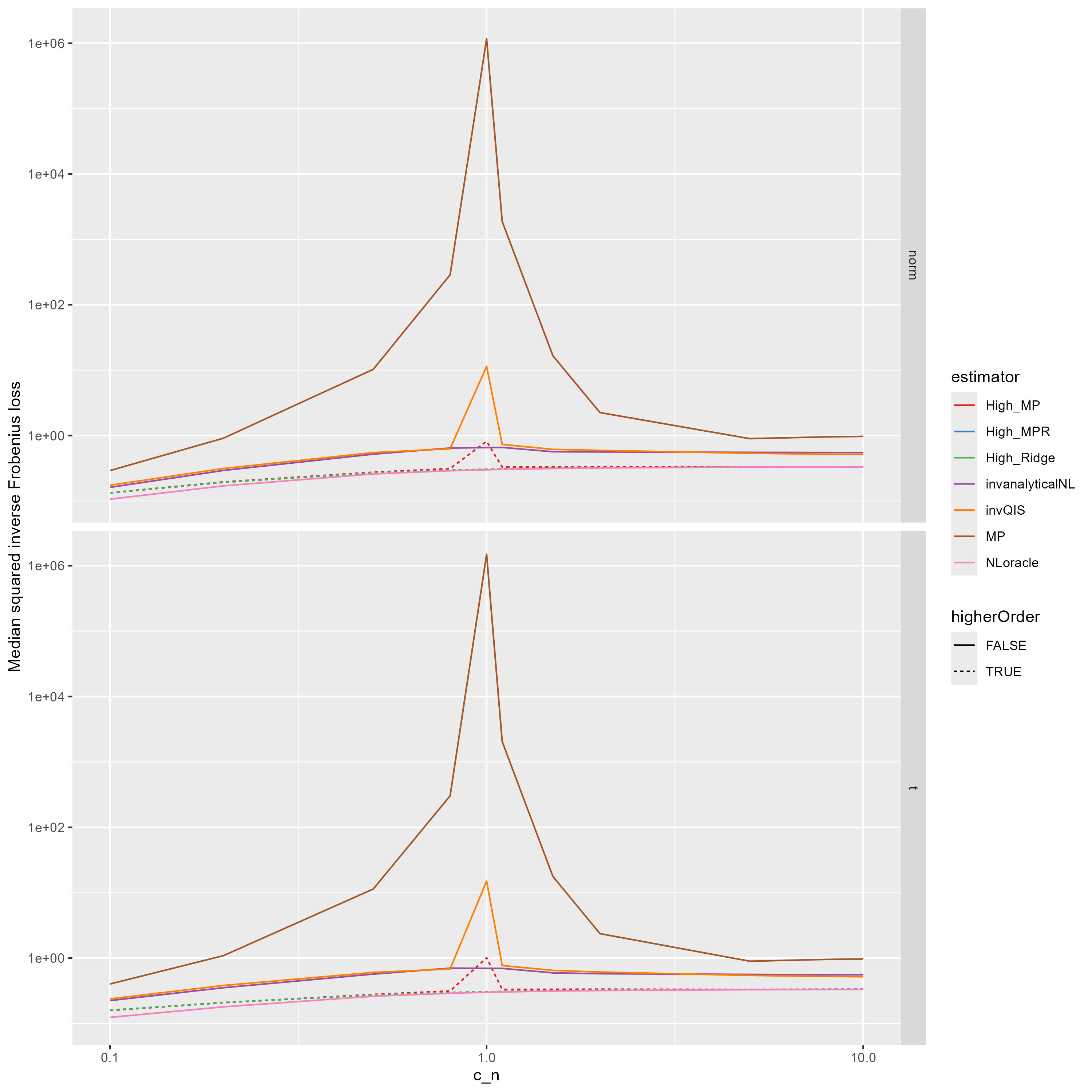}
 \caption{Median normalized precision loss versus $c_n$
 for Gaussian (upper panel) and standardized Student $t_5$ (lower panel)
 innovations. The higher-order Moore--Penrose, ridge and
 Moore--Penrose--ridge estimators have polynomial order $m=2$.
 \texttt{NLoracle} is the finite-sample precision-loss oracle;
 \texttt{invQIS} and \texttt{invanalyticalNL} are inverses of the
 corresponding bona fide covariance estimators.}
 \label{fig:Median_inv_Frob2_loss_prec}
\end{figure}

\paragraph{Precision estimation: comparison with nonlinear shrinkage benchmarks.}
Figure~\ref{fig:Median_inv_Frob2_loss_prec} compares the bona fide
second-order precision estimators with the unregularized Moore--Penrose
inverse, the finite-sample precision oracle and the inverses of QIS and
analytical nonlinear shrinkage. The logarithmic axes make it possible to
display both the stable shrinkage procedures and the much larger losses
of the unregularized inverse near $c_n=1$.
In the nonsingular regime $c_n<1$, inverse QIS and inverse analytical
nonlinear shrinkage reduce the loss considerably relative to the raw
inverse of the sample covariance matrix. The proposed regularized
polynomial estimators achieve still smaller median losses throughout
this range. The difference is already visible at $c_n=0.1$ and $0.2$
and remains pronounced at $c_n=0.5$ and $0.8$. The ridge and
Moore--Penrose--ridge curves are close to one another and much nearer
to the finite-sample precision oracle than either inverse Ledoit--Wolf
benchmark. The higher-order Moore--Penrose method can also be
competitive when the sample covariance is well conditioned, but its
behavior becomes less favorable as the dimensional ratio approaches one.

Near $c_n=1$, the ordering is especially informative. The raw
Moore--Penrose inverse exhibits a very large peak, as small positive
sample eigenvalues are inverted. The inverse QIS estimator also
deteriorates sharply, while inverse analytical nonlinear shrinkage
remains substantially above the leading regularized polynomial
estimators. The higher-order Moore--Penrose estimator itself develops
a local peak. By contrast, higher-order ridge and Moore--Penrose--ridge
shrinkage remain comparatively stable and close to the finite-sample
precision oracle. Their favorable behavior cannot be attributed merely
to avoiding the raw inverse: in this region they also substantially
outperform the two established inverse nonlinear-shrinkage benchmarks.
Regularizing the generating matrix controls the influence of small
sample eigenvalues, while the polynomial coefficients are estimated
specifically for the precision loss.

\begin{figure}[H]
 \centering
 \includegraphics[width=0.69\linewidth]{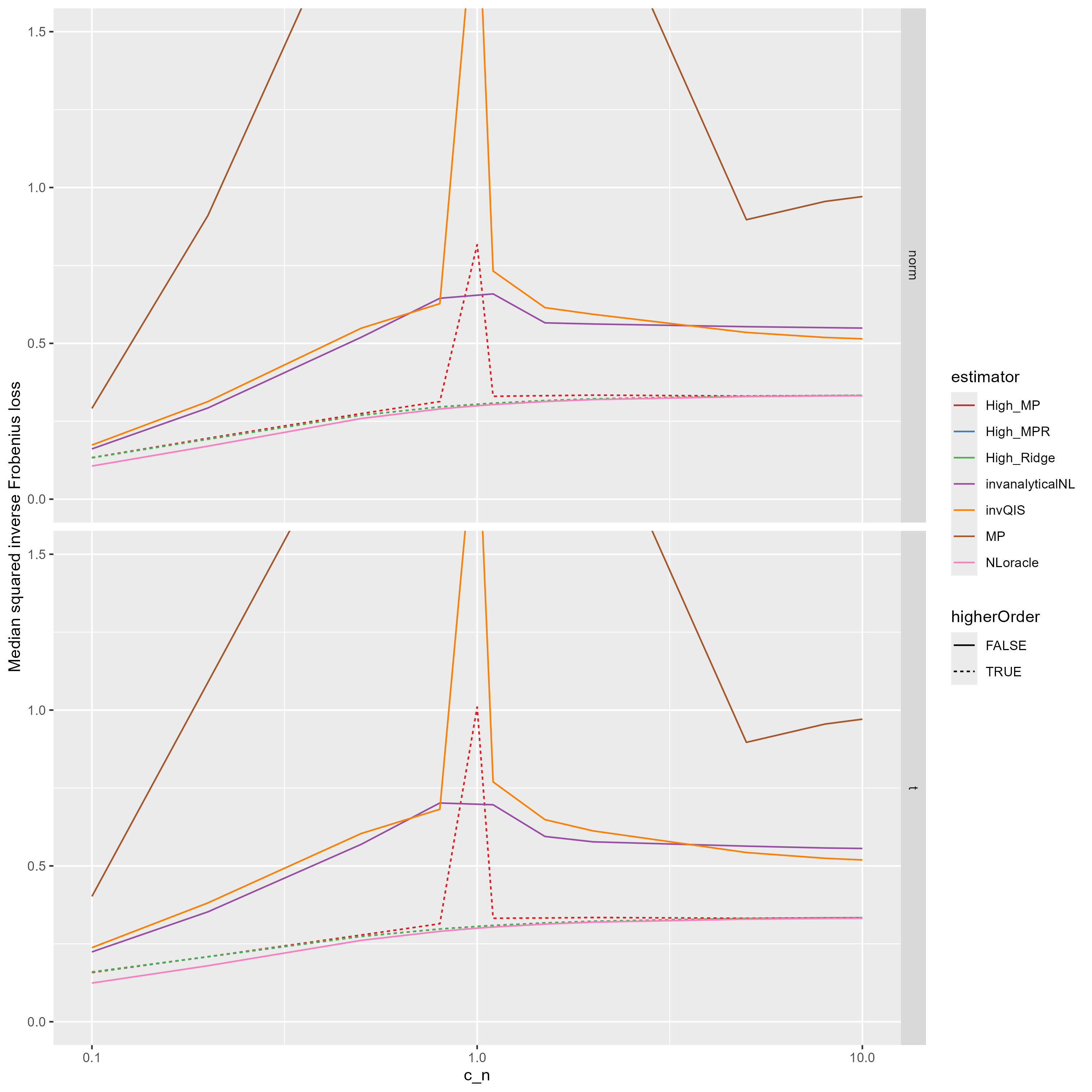}
 \caption{Magnified version of the precision comparison in
 Figure~\ref{fig:Median_inv_Frob2_loss_prec}, with a restricted linear
 loss scale. Curves outside the displayed vertical range are clipped;
 the higher-order estimators have $m=2$.}
 \label{fig:Median_inv_Frob2_loss_prec_zoom}
\end{figure}

The expanded view in Figure~\ref{fig:Median_inv_Frob2_loss_prec_zoom}
resolves the differences among the feasible procedures that are obscured
by the extreme losses on the logarithmic plot.
The separation from the Ledoit--Wolf inverse benchmarks is now clearer.
For $c_n<1$, the two regularized higher-order estimators lie below both
inverse QIS and inverse analytical nonlinear shrinkage. The same
ordering persists for $c_n>1$, including $c_n=1.5$ and $2$, although
the raw Moore--Penrose and inverse QIS losses near one extend beyond
the vertical range. As $c_n$ increases to $5,8$ and $10$, the ridge
and Moore--Penrose--ridge curves almost coincide; their losses
nevertheless remain distinctly below those of the two inverse
covariance-shrinkage estimators. The advantage of direct precision-loss
optimization therefore persists even when the dimension is many times
the sample size. The Gaussian and Student $t_5$ panels exhibit similar
rankings, suggesting that this qualitative conclusion is not confined
to normal innovations.

\begin{figure}[H]
 \centering
 \includegraphics[width=0.82\linewidth]{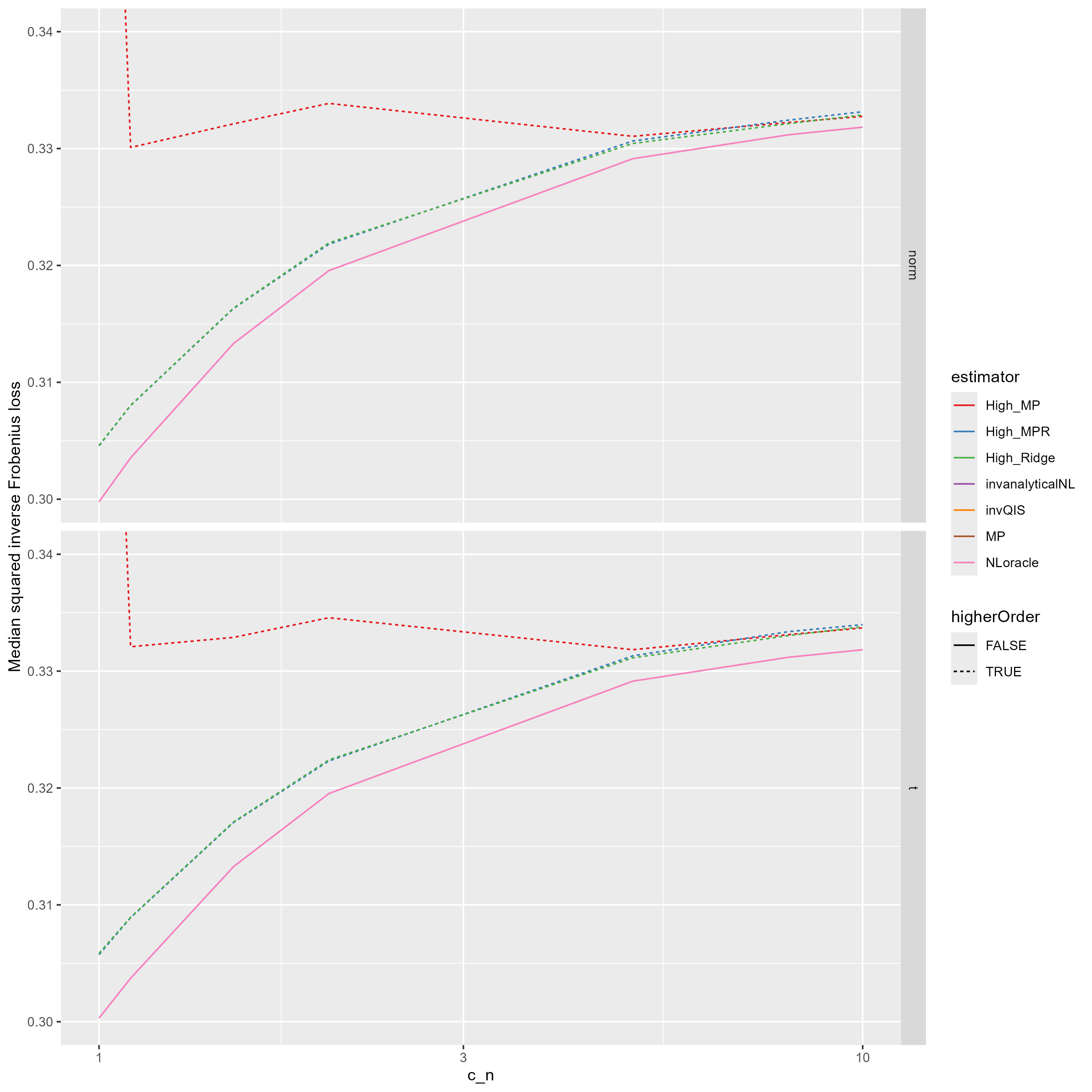}
 \caption{Further magnification of median precision loss for
 $1\le c_n\le10$. The restricted vertical scale highlights differences
 among the $m=2$ ridge and Moore--Penrose--ridge estimators and the
 finite-sample precision-loss oracle; methods with higher losses are
 outside the plotted range.}
 \label{fig:Median_inv_Frob2_loss_prec_zoom2}
\end{figure}

Figure~\ref{fig:Median_inv_Frob2_loss_prec_zoom2} further isolates the
leading precision estimators in the singular regime. It permits a more
detailed comparison with the finite-sample oracle, rather than only
with the feasible Ledoit--Wolf benchmarks.
The second-order ridge and Moore--Penrose--ridge curves track the
finite-sample oracle closely around $c_n=1$ and $1.1$, while the
higher-order Moore--Penrose construction is less stable. At
$c_n=1.5$ and $2$, the distinction between the two regularized
methods is small, and it becomes practically negligible at $c_n=5,8$
and $10$. This does not mean that all nonlinear precision estimators
are equivalent in the highly singular regime: as the broader
comparisons demonstrate, the inverses of QIS and analytical nonlinear
shrinkage retain substantially larger losses. Rather, it suggests
that the choice between the two regularized polynomial generating
matrices is of secondary importance for this particular design once
a low polynomial order has been chosen.

\begin{figure}[H]
 \centering
 \includegraphics[width=0.82\linewidth]{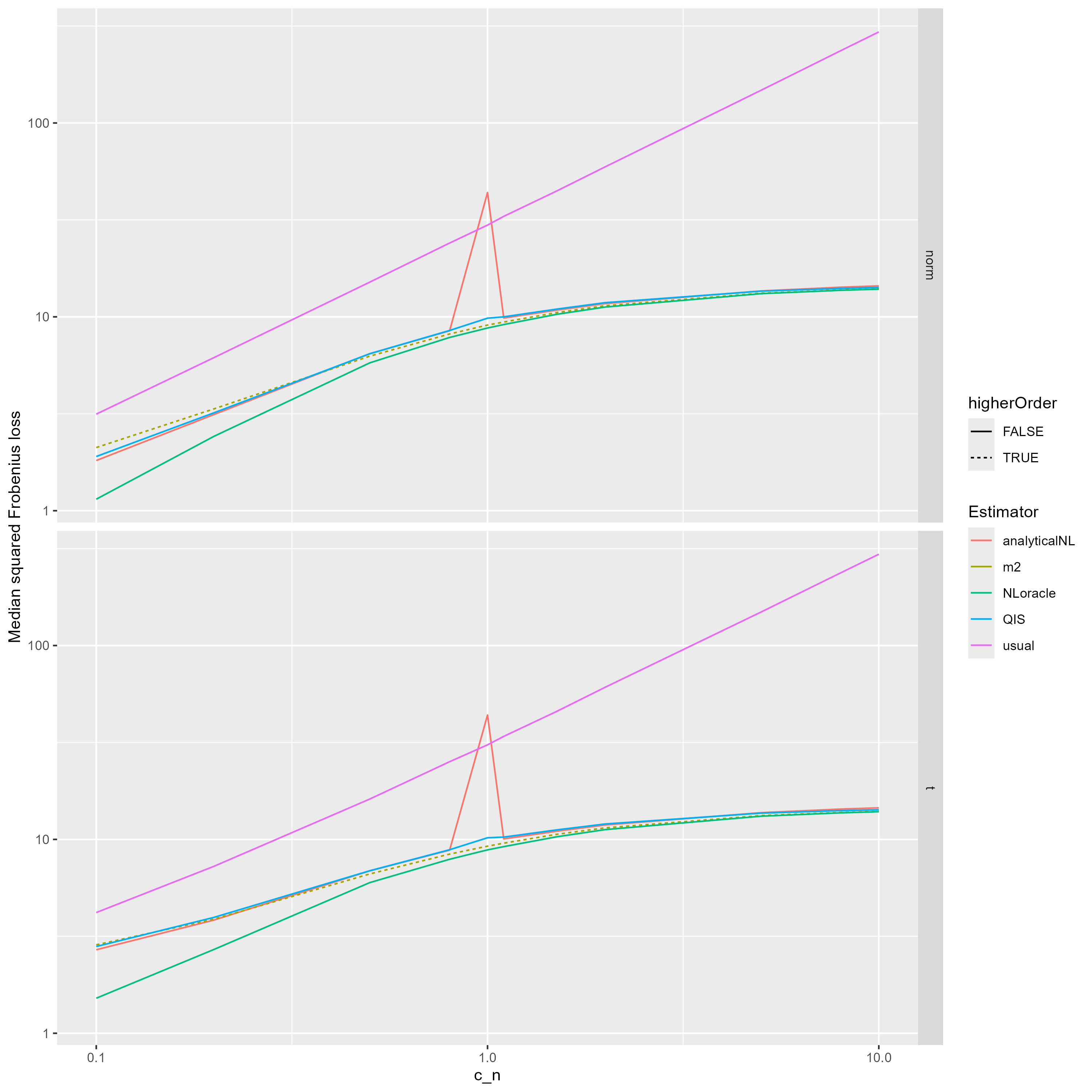}
 \caption{Median normalized covariance Frobenius loss against
 $c_n$ for Gaussian (upper panel) and standardized Student $t_5$
 (lower panel) innovations. The comparison includes the order-$2$
 bona fide polynomial estimator, QIS, analytical nonlinear shrinkage,
 the sample covariance estimator and the finite-sample covariance
 oracle. Both axes are logarithmic.}
 \label{fig:Median_Frob2_loss_cov_all}
\end{figure}

\paragraph{Covariance estimation: comparison with nonlinear shrinkage benchmarks.}
Figure~\ref{fig:Median_Frob2_loss_cov_all} compares the second-order
bona fide polynomial covariance estimator with QIS, analytical
nonlinear shrinkage, the usual sample covariance matrix and the
finite-sample oracle.
These comparisons concern a fixed sample size, \(n=100\), and should not be interpreted as an asymptotic ranking.
For $c_n<1$, all three bona fide shrinkage estimators reduce the
covariance loss relative to the sample covariance matrix and approach
the finite-sample oracle much more closely. The rankings among them
are less decisive than in precision estimation. At $c_n=0.1$ and
$0.2$, analytical nonlinear shrinkage has a slight advantage over the
quadratic polynomial estimator, with QIS showing comparable performance.
As $c_n$ increases to $0.5$ and $0.8$, the polynomial estimator becomes
at least competitive with both Ledoit--Wolf methods and exhibits a
small advantage over QIS in the displayed curves. Thus, the covariance
results do not support uniform dominance of polynomial shrinkage, but
they do show that low-order polynomial estimation can match more
elaborate nonlinear spectral procedures over a broad nonsingular range. Thus the covariance results suggest a competitive and particularly stable alternative to established nonlinear shrinkage, rather than a large uniform improvement over QIS and analytical nonlinear shrinkage.

The most striking covariance difference occurs at $c_n=1$. The
analytical nonlinear shrinkage implementation exhibits a localized
loss peak, whereas the polynomial estimator and QIS remain stable.
Indeed, in the plotted experiment the analytical estimator is less
accurate even than the usual sample covariance at this ratio.
The covariance Frobenius loss does not entail inversion, so this
behavior is not an inevitable singularity of the estimation problem.
It should be interpreted as a feature of the particular finite-sample
analytical implementation used here, rather than as a failure of the
limiting oracle nonlinear shrinkage formula. The polynomial estimator
has a clear practical advantage over analytical nonlinear shrinkage
at this transition, while its difference from QIS is considerably
smaller.

For $c_n>1$, the usual sample covariance matrix suffers increasingly
large losses as the dimension grows, whereas all three nonlinear
shrinkage procedures remain much closer to the finite-sample oracle.
For $c_n=1.1,1.5$ and $2$, the second-order polynomial estimator is
generally at least as accurate as QIS and analytical nonlinear
shrinkage, with modest but visible improvements at some ratios. The
relative differences diminish in the strongly singular regime
$c_n=5,8$ and $10$, where the three bona fide nonlinear covariance
estimators produce nearly coincident curves. These findings present
the polynomial estimator as a stable and computationally parsimonious
competitor to established nonlinear covariance shrinkage, rather
than a method that dominates it uniformly by a large margin.

The two innovation distributions lead to the same main conclusions,
although the Student $t_5$ design can exhibit slightly larger losses.
Across the figures, the key distinction is between covariance and
precision estimation: for covariance, the polynomial estimator is
highly competitive with QIS and analytical nonlinear shrinkage and
has a marked advantage at the near-singularity transition for the analytical
implementation; for precision, the regularized polynomial estimators
achieve much larger and more persistent improvements over the inverses
of the two Ledoit--Wolf covariance estimators. The polynomial order
experiments further indicate that these gains do not require a high
degree: in this study, the quadratic specification provides a useful
balance between improved approximation and the error associated with
estimating additional moments.
{\small
  \bibliography{ref}

@article{sarr2009estimation,
  title={Estimation of the precision matrix of multivariate Kotz type model},
  author={Sarr, Amadou and Gupta, Arjun K},
  journal={Journal of Multivariate Analysis},
  volume={100},
  number={4},
  pages={742--752},
  year={2009},
  publisher={Elsevier}
}

@article{bodnar2023dynamic,
  title={Dynamic shrinkage estimation of the high-dimensional minimum-variance portfolio},
  author={Bodnar, Taras and Parolya, Nestor and Thors{\'e}n, Erik},
  journal={IEEE Transactions on Signal Processing},
  volume={71},
  pages={1334--1349},
  year={2023},
  publisher={IEEE}
}

@article{haff1980empirical,
  title={Empirical Bayes estimation of the multivariate normal covariance matrix},
  author={Haff, Leonard R},
  journal={The Annals of Statistics},
  volume={8},
  number={3},
  pages={586--597},
  year={1980},
  publisher={Institute of Mathematical Statistics}
}

@article{haff1979estimation,
  title={Estimation of the inverse covariance matrix: Random mixtures of the inverse Wishart matrix and the identity},
  author={Haff, LR},
  journal={The Annals of Statistics},
  pages={1264--1276},
  year={1979},
  publisher={JSTOR}
}

@article{yang1994estimation,
  title={Estimation of a covariance matrix using the reference prior},
  author={Yang, Ruoyong and Berger, James O},
  journal={The annals of Statistics},
  pages={1195--1211},
  year={1994},
  publisher={JSTOR}
}

@article{dey1988simultaneous,
  title={Simultaneous estimation of eigenvalues},
  author={Dey, Dipak K},
  journal={Annals of the Institute of Statistical Mathematics},
  volume={40},
  number={1},
  pages={137--147},
  year={1988},
  publisher={Springer}
}

@article{krishnamoorthy1989improved,
  title={Improved minimax estimation of a normal precision matrix},
  author={Krishnamoorthy, K and Gupta, AK},
  journal={Canadian Journal of Statistics},
  volume={17},
  number={1},
  pages={91--102},
  year={1989},
  publisher={Wiley Online Library}
}

@article{gupta1995improved,
  title={Improved estimation of generalized variance and precision},
  author={Gupta, AK and Ofori-Nyarko, S},
  journal={Statistics},
  volume={26},
  number={2},
  pages={99--109},
  year={1995},
  publisher={Taylor \& Francis}
}

@Manual{UniversalShrink,
    title = {UniversalShrink: Estimation of Covariance Matrices and Functions Thereof by Shrinkage},
    author = {Alexis Derumigny and Nestor Parolya and Taras Bodnar},
    year = {2026},
    note = {R package version 0.0.1. \url{https://github.com/AlexisDerumigny/UniversalShrink}},
  }

@article{widom1966small,
  title={Small eigenvalues of large {H}ankel matrices},
  author={Widom, Harold and Wilf, Herbert},
  journal={Proceedings of the American Mathematical Society},
  volume={17},
  number={2},
  pages={338--344},
  year={1966},
  publisher={JSTOR}
}

@article{bodnar2024two,
  title={Two is better than one: Regularized shrinkage of large minimum variance portfolios},
  author={Bodnar, Taras and Parolya, Nestor and Thors{\'e}n, Erik},
  journal={Journal of Machine Learning Research},
  volume={25},
  number={173},
  pages={1--32},
  year={2024}
}

@article{bodnar2025reviving,
  title={Reviving pseudo-inverses: Asymptotic properties of large dimensional {M}oore-{P}enrose and ridge-type inverses with applications},
  author={Bodnar, Taras and Parolya, Nestor},
  journal={The Annals of Statistics},
  volume={54},
  number={2},
  pages={1053--1079},
  year={2026},
  publisher={Institute of Mathematical Statistics}
}

@misc{bodnar2025reviving-S,
  title={Supplement to ``{R}eviving pseudo-inverses: Asymptotic properties of large dimensional {M}oore-{P}enrose and ridge-type inverses with applications''},
  author={Bodnar, Taras and Parolya, Nestor},
  note={DOI: 10.1214/25AOS2602SUPP},
  year={2026}
}

@article{bodnar2025higher,
  title={Higher-order nonlinear shrinkage estimator of large-dimensional precision matrix},
  author={Bodnar, Taras and Parolya, Nestor},
  journal={Theory of Probability and Mathematical Statistics},
  volume={113},
  number={},
  pages={23-38},
  year={2025}
}

@article{silverstein_choi_1995,
  title={Analysis of the limiting spectral distribution of large dimensional random matrices},
  author={Silverstein, Jack W and Choi, Sang-Il},
  journal={Journal of Multivariate Analysis},
  volume={54},
  number={2},
  pages={295--309},
  year={1995},
  publisher={Elsevier}
}

@article{di2008unifying,
  title={A unifying framework for k-statistics, polykays and their multivariate generalizations},
  author={Di Nardo, Elvira and Guarino, Giuseppe and Senato, Domenico},
  journal={Bernoulli},
  volume={14},
  pages={ 440--468},
  year={2008},
  publisher={Institute of Mathematical Statistics}
}

@article{ledoit2021shrinkage,
  title={Shrinkage estimation of large covariance matrices: Keep it simple, statistician?},
  author={Ledoit, Olivier and Wolf, Michael},
  journal={Journal of Multivariate Analysis},
  volume={186},
  pages={104796},
  year={2021},
  publisher={Elsevier}
}

@book{ben2003generalized,
  title={Generalized Inverses: Theory and Applications},
  author={Ben-Israel, Adi and Greville, Thomas NE},
  year={2003},
  publisher={Springer Science \& Business Media}
}

@book{yao_zheng_bai_2015,
  title={Sample Covariance Matrices and High-Dimensional Data Analysis},
  author={Yao, Jianfeng and Zheng, Shurong and Bai, ZD},
  year={2015},
  publisher={Cambridge University Press Cambridge}
}

@article{bodnardetteparolya2016,
title = "Spectral analysis of the {M}oore-{P}enrose inverse of a large dimensional sample covariance matrix",
journal = "Journal of Multivariate Analysis",
volume = "148",
pages = "160 - 172",
year = "2016",
author = {Taras Bodnar and Holger Dette and Nestor Parolya}
}

@article{ledoitpeche2011,
  title={Eigenvectors of some large sample covariance matrix ensembles},
  author={Ledoit, Olivier and P{\'e}ch{\'e}, Sandrine},
  journal={Probability Theory and Related Fields},
  volume={151},
  number={1-2},
  pages={233--264},
  year={2011},
  publisher={Springer}
}

@article{lwQIS2020,
author = {Olivier Ledoit and Michael Wolf},
title = {{Quadratic shrinkage for large covariance matrices}},
volume = {28},
journal = {Bernoulli},
number = {3},
publisher = {Bernoulli Society for Mathematical Statistics and Probability},
pages = {1519 -- 1547},
year = {2022}
}

@article{KrishGupta1989,
 author = {K. Krishnamoorthy and A. K. Gupta},
 journal = {The Canadian Journal of Statistics / La Revue Canadienne de Statistique},
 number = {1},
 pages = {91--102},
 publisher = {[Statistical Society of Canada, Wiley]},
 title = {Improved Minimax Estimation of a Normal Precision Matrix},
 urldate = {2023-03-04},
 volume = {17},
 year = {1989}
}

@article{haff1979,
title = {An identity for the {W}ishart distribution with applications},
journal = {Journal of Multivariate Analysis},
volume = {9},
number = {4},
pages = {531-544},
year = {1979},
issn = {0047-259X},
doi = {https://doi.org/10.1016/0047-259X(79)90056-3},
url = {https://www.sciencedirect.com/science/article/pii/0047259X79900563},
author = {L.R Haff}
}

@article{cook2011mean,
  title={On the mean and variance of the generalized inverse of a singular {W}ishart matrix},
  author={Cook, R Dennis and Forzani, Liliana},
  journal={Electronic Journal of Statistics},
  volume={5},
  pages={146--158},
  year={2011},
  publisher={Institute of Mathematical Statistics and Bernoulli Society}
}

@article{bodnar2008properties,
  title={Properties of the singular, inverse and generalized inverse partitioned {W}ishart distributions},
  author={Bodnar, Taras and Okhrin, Yarema},
  journal={Journal of Multivariate Analysis},
  volume={99},
  number={10},
  pages={2389--2405},
  year={2008},
  publisher={Elsevier}
}

@article{bell1927partition,
  title={Partition polynomials},
  author={Bell, Eric Temple},
  journal={Annals of Mathematics},
  volume={29},
  number={1/4},
  pages={38--46},
  year={1927-1928},
  publisher={JSTOR}
}

@article{bell1934exponential,
  title={Exponential polynomials},
  author={Bell, Eric Temple},
  journal={Annals of Mathematics},
  volume={35},
  number={2},
  pages={258--277},
  year={1934},
  publisher={JSTOR}
}

@article{srivastava2003singular,
  title={Singular {W}ishart and multivariate beta distributions},
  author={Srivastava, Muni S},
  journal={The Annals of Statistics},
  volume={31},
  number={5},
  pages={1537--1560},
  year={2003},
  publisher={Institute of Mathematical Statistics}
}

@article{imori2020mean,
  title={On the mean and dispersion of the {M}oore-{P}enrose generalized inverse of a {W}ishart matrix},
  author={Imori, Shinpei and von Rosen, Dietrich},
  journal={The Electronic Journal of Linear Algebra},
  volume={36},
  pages={124--133},
  year={2020}
}

@article{lw20,
author = {Olivier Ledoit and Michael Wolf},
title = {{Analytical nonlinear shrinkage of large-dimensional covariance matrices}},
volume = {48},
journal = {The Annals of Statistics},
number = {5},
publisher = {Institute of Mathematical Statistics},
pages = {3043 -- 3065},
year = {2020},
doi = {10.1214/19-AOS1921},
URL = {https://doi.org/10.1214/19-AOS1921}
}

@article{lw12,
  author =   "Ledoit, O. and Wolf, M.",
  title =    "Nonlinear shrinkage estimation of large-dimensional covariance matrices",
  journal =  "Annals of Statistics",
  year =     2012,
  volume =  40,
  pages =    "1024-1060",
}

@article{wang2015shrinkage,
  title={Shrinkage estimation of large dimensional precision matrix using random matrix theory},
  author={Wang, Cheng and Pan, Guangming and Tong, Tiejun and Zhu, Lixing},
  journal={Statistica Sinica},
  volume={25},
  pages={993--1008},
  year={2015},
  publisher={JSTOR}
}

@article{kubokawa2008estimation,
  title={Estimation of the precision matrix of a singular {W}ishart distribution and its application in high-dimensional data},
  author={Kubokawa, Tatsuya and Srivastava, Muni S},
  journal={Journal of Multivariate Analysis},
  volume={99},
  number={9},
  pages={1906--1928},
  year={2008},
  publisher={Elsevier}
}

@article{bodnarokhrinparolya2023,
	title={Optimal shrinkage{-}based portfolio selection in high dimensions},
    author = {Bodnar, Taras and Okhrin, Yarema and Parolya, Nestor},
 	journal = {Journal of Business \& Economic Statistics},
	pages={140--156},
	year={2023},
	volume={41},
	number={1}
}

@article{bodnar2021recent,
  title={Recent advances in shrinkage-based high-dimensional inference},
  author={Bodnar, Olha and Bodnar, Taras and Parolya, Nestor},
  journal={Journal of Multivariate Analysis},
  pages={104826},
  year={2021},
  publisher={Elsevier}
}

@book{bai2010spectral,
	title={Spectral Analysis of Large Dimensional Random Matrices},
	author={Bai, Zhidong and Silverstein, Jack W},
	year={2010},
	publisher={Springer}
}

@article{bodnar2020tests,
  title={Statistical Inference for the Expected Utility Portfolio in High Dimensions},
  author={Bodnar, Taras and Dmytriv, Solomiia and Okhrin, Yarema and Parolya, Nestor and Schmid, Wolfgang},
  journal={IEEE Transactions on Signal Processing},
  volume={69},
  pages={1-14},
  year={2021},
  number={},
  publisher={IEEE}
}

@article{bodnar2018estimation,
  title={Estimation of the global minimum variance portfolio in high dimensions},
  author={Bodnar, Taras and Parolya, Nestor and Schmid, Wolfgang},
  journal={European Journal of Operational Research},
  volume={266},
  number={1},
  pages={371--390},
  year={2018},
  publisher={Elsevier}
}

@article{BodnarGuptaParolya2016,
  title={Direct shrinkage estimation of large dimensional precision matrix},
  author={Bodnar, Taras and Gupta, Arjun K and Parolya, Nestor},
    journal={Journal of Multivariate Analysis},
  volume={146},
  pages={223--236},
  year={2016},
  publisher={Elsevier}
}

@article{BodnarGuptaParolya2014,
  title={On the strong convergence of the optimal linear shrinkage estimator for large dimensional covariance matrix},
  author={Bodnar, Taras and Gupta, Arjun K and Parolya, Nestor},
  journal={Journal of Multivariate Analysis},
  volume={132},
  pages={215--228},
  year={2014},
  publisher={Elsevier}
}

@article{lw2004,
	Author = {Ledoit, O. and Wolf, M.},
	Journal = {Journal of Multivariate Analysis},
	Pages = {365-411},
	Title = {A well-conditioned estimator for large-dimensional covariance matrices},
	Volume = 88,
	Year = 2004}

@article{BodnarDmytriv2019,
	title={Tests for the weights of the global minimum variance portfolio in a high-dimensional setting},
	author={Bodnar, Taras and Dmytriv, Solomiia and Parolya, Nestor and Schmid, Wolfang},
	year={2019},
	journal={IEEE Transactions on Signal Processing},
	volume={67},
	number={17},
	pages={4479-4493}
}

@book{muirhead1990,
	Author = {Muirhead, Robb},
	Publisher = {New York: Wiley},
	Title = {Aspects of Multivariate Statistical Theory},
	Year = {1982}}
}
\end{document}